\documentclass[11pt,letterpaper,reqno]{amsart}
\usepackage[a4paper,margin=27mm]{geometry}
\usepackage{amsmath,amssymb,amsthm,mathrsfs,mathtools}
\usepackage[T1,OT1]{fontenc}
\usepackage{microtype,cite}
\usepackage[unicode,hidelinks]{hyperref}
\hypersetup{pdftitle={Sharp L\textasciicircum p bounds for spectral clusters on compact manifolds with boundary},
 pdfauthor={Xitao Gao, Cheng Zhang, Junyong Zhang},
 pdfsubject={Sharp spectral projection estimates for Dirichlet and Neumann problems}}
\DeclareRobustCommand{\Thmref}[1]{\mbox{\hyperref[#1]{Theorem~\ref*{#1}}}}
\DeclareRobustCommand{\Lemref}[1]{\mbox{\hyperref[#1]{Lemma~\ref*{#1}}}}
\DeclareRobustCommand{\Propref}[1]{\mbox{\hyperref[#1]{Proposition~\ref*{#1}}}}
\numberwithin{equation}{section}
\allowdisplaybreaks[2]
\newtheorem{theorem}{Theorem}[section]
\newtheorem{proposition}[theorem]{Proposition}
\newtheorem{lemma}[theorem]{Lemma}
\newcommand{\R}{\mathbb R}
\newcommand{\Z}{\mathbb Z}
\newcommand{\one}{\mathbf 1}
\DeclareMathOperator{\Ai}{Ai}
\DeclareMathOperator{\supp}{supp}
\DeclareMathOperator{\diag}{diag}
\DeclareMathOperator{\Dom}{Dom}
\newcommand{\la}{\langle}
\newcommand{\ra}{\rangle}
\newcommand{\HH}{\mathcal H}
\newcommand{\LL}{\mathcal L}
\newcommand{\bb}{\mathfrak w}
\newcommand{\fl}{\mathsf X}

\newcommand{\emailtext}[1]{{\fontencoding{T1}\fontfamily{lmtt}\selectfont
  \href{mailto:#1}{#1}}}

\begin{document}
\title[Spectral Clusters on Manifolds with Boundary]{Sharp $L^p$ bounds for spectral clusters\\
on compact manifolds with boundary}

\author[X. Gao]{Xitao Gao}
\address{Xitao Gao, Department of Mathematics, Beijing Institute of Technology, Beijing 100081, \mbox{People's Republic of China}}
\email{\emailtext{xitao\_gao@bit.edu.cn}}

\author[C. Zhang]{Cheng Zhang}
\address{Cheng Zhang, Yau Mathematical Sciences Center, Tsinghua University, Beijing 100084, \mbox{People's Republic of China}}
\email{\emailtext{czhang98@tsinghua.edu.cn}}

\author[J. Zhang]{Junyong Zhang}
\address{Junyong Zhang, Department of Mathematics, Beijing Institute of Technology, Beijing 100081, \mbox{People's Republic of China}}
\email{\emailtext{zhang\_junyong@bit.edu.cn}}
\date{}
\subjclass[2020]{Primary 35P20, 58J50. Secondary 35S30, 42B37}
\keywords{Spectral projection, eigenfunction, glancing ray, Airy function}
\begin{abstract}
We prove the Smith--Sogge conjecture on sharp $L^2\to L^p$ bounds,
$2\le p\le\infty$, for Dirichlet and Neumann unit spectral clusters
on smooth compact Riemannian manifolds of dimension $n\ge3$ with boundary.
We deduce sharp square function estimates and local Strichartz estimates
without loss of derivatives for the wave equation.
\end{abstract}
\maketitle

\section{Introduction}

Let $(M,g)$ be a smooth compact Riemannian manifold of dimension
$n\ge2$ with smooth boundary, and let $dV$ be a smooth positive density.
On $L^2(M,dV)$ let $\mathscr L$ be the nonnegative self-adjoint operator
associated with the quadratic form
\[
 \int_M |\nabla_g u|_g^2\,dV
\]
on $H^1_0(M)$ (Dirichlet) or $H^1(M)$ (Neumann).
In local coordinates,
\[
 \mathscr L=-\rho^{-1}\partial_i(\rho g^{ij}\partial_j),\qquad
 dV=\rho\,dx,\qquad (g^{ij})=(g_{ij})^{-1}.
\]
Thus $\mathscr L=-\Delta_g$ when $dV=dV_g$.
For $\lambda\ge1$ let
\begin{equation}\label{projector}
 \Pi_\lambda=\one_{[\lambda,\lambda+1]}(\sqrt{\mathscr L}).
\end{equation}

On closed manifolds, Sogge \cite{Sogge} proved that for $2\le p\le\infty$,
\begin{equation}\label{closed}
 \|\Pi_\lambda f\|_p\lesssim\lambda^{\sigma(p)}\|f\|_2,\qquad
 \sigma(p)=\max\Big\{
 \frac{n-1}{2}\Big(\frac12-\frac1p\Big),\,
 \frac{n-1}{2}-\frac np\Big\}.
\end{equation}
On the sphere, highest weight and zonal harmonics show that both
powers in \eqref{closed} are sharp \cite[Chapter~5]{SoggeFIO}.
For the Dirichlet Laplacian with strictly geodesically concave boundary,
Grieser \cite[Theorem~1]{GrTh} proved \eqref{closed} in dimension two
and Smith and Sogge \cite[Theorem~4.1]{SSconcave} in higher dimensions.

Boundary concentration can increase the first power in \eqref{closed}.
On the disk, Rayleigh's whispering gallery modes \cite{Rayleigh,SS}
concentrate in a boundary layer of width $\lambda^{-2/3}$
\cite[Chapter~5]{GrTh}. In higher dimensions, modes can also concentrate
along a boundary geodesic on the scale $\lambda^{-1/2}$ in each of
the $n-2$ transverse tangential directions \cite{SS,BSS}.
If a unit-length tube $E$ of these widths contains a fixed fraction of
the $L^2$ mass of $u=\Pi_\lambda f$, H\"older's inequality gives
\begin{equation}\label{tube}
 |E|\approx\lambda^{-2/3-(n-2)/2},\qquad
 \|u\|_p\gtrsim |E|^{1/p-1/2}\|u\|_2 .
\end{equation}

Grieser \cite[Theorem~1 and Section~5]{Grieser} proved the sharp
$L^\infty$ bound for Dirichlet and Neumann eigenfunctions.
For unit spectral clusters, Sogge \cite[Theorem~1.1]{SoggeB} proved the Dirichlet
bound and Xu \cite[Theorem~2.1.1]{XuTh} the Neumann bound (see also
\cite{Xu}). Both follow by reflection from Smith's estimate for
Lipschitz coefficients \cite[(5)]{Smith}.

\subsection{The conjecture and the main result}
For $n\ge2$ and $2\le p\le\infty$, let
\begin{equation}\label{critical}
 \delta(p)=\max\Big\{
 \Big(\frac{n-2}{2}+\frac23\Big)\Big(\frac12-\frac1p\Big),\,
 \frac{n-1}{2}-\frac np\Big\},\qquad
 q=\frac{6n+4}{3n-4}.
\end{equation}
The two exponents in \eqref{critical} correspond to boundary
concentration as in \eqref{tube} and to point concentration,
respectively. They agree at $p=q$.

The Smith--Sogge conjecture \cite[(1.8)--(1.9)]{SS} asserts that
for either Dirichlet or Neumann boundary conditions and every
$f\in L^2(M,dV)$,
\begin{equation}\label{main}
 \|\Pi_\lambda f\|_p\lesssim\lambda^{\delta(p)}\|f\|_2,
 \qquad \lambda\ge1,\quad 2\le p\le\infty.
\end{equation}
The implicit constant depends only on $p$, the geometry, the density
and the boundary condition.

In dimension two, \eqref{critical} gives $q=8$. In 2007 Smith and Sogge
proved \eqref{main} for the full range $2\le p\le\infty$ in this
case \cite[(1.4)--(1.5)]{SS}. In higher dimensions, their square function
estimate for the wave equation \cite[Theorem~7.1]{SS} implies \eqref{main} for
\[
 \begin{cases}
  5\le p\le\infty,&n=3,\\
  4\le p\le\infty,&n\ge4.
 \end{cases}
\]
In both cases $q$ lies strictly below this range.

Our main result settles the Smith--Sogge conjecture.

\begin{theorem}\label{wholewindow}
For $n\ge3$, \eqref{main} holds for both Dirichlet and Neumann boundary conditions.
\end{theorem}

If $\mathscr L e_\lambda=\lambda^2 e_\lambda$ with $\lambda\ge1$, then
$\Pi_\lambda e_\lambda=e_\lambda$ by \eqref{projector}, so \eqref{main}
gives the sharp eigenfunction estimate
\[
 \|e_\lambda\|_p\lesssim\lambda^{\delta(p)}\|e_\lambda\|_2,
 \qquad 2\le p\le\infty.
\]

For the relation between spectral cluster bounds and resolvent
estimates on manifolds with boundary, see
\cite[Theorem~2.16 and Remark~2.17]{Cuenin}. As applications of \Thmref{wholewindow}, we derive sharp square
function estimates and local Strichartz estimates.

Let $n\ge3$. On $I=[-1,1]$ consider the wave equation with either
boundary condition,
\begin{equation}\label{wave}
 (\partial_t^2+\mathscr L)u=0,\qquad
 u(0)=f_0,\qquad \partial_tu(0)=f_1 .
\end{equation}
We take the time norms on $I$ and the space norms on $M$.
For $s\in\R$ let $H_{\mathscr L}^s$ be the completion of finite
eigenfunction sums in the norm
\[
 \|f\|_{H_{\mathscr L}^s}=\|(1+\mathscr L)^{s/2}f\|_2 .
\]

\begin{theorem}[Square function estimate]\label{sqfun}
For $2\le p\le\infty$ the solution of \eqref{wave} satisfies
\begin{equation}\label{squarewave}
 \|u\|_{L_x^p L_t^2}
 \lesssim \|f_0\|_{H_{\mathscr L}^{\delta(p)}}
          +\|f_1\|_{H_{\mathscr L}^{\delta(p)-1}} .
\end{equation}
\end{theorem}

Both Sobolev exponents in \eqref{squarewave} are sharp for
$2\le p\le\infty$ under either boundary condition.
\Thmref{sqfun} extends the square function estimate of Smith and Sogge
\cite[Theorem~7.1]{SS} to the full range of $p$.

\begin{theorem}[Strichartz estimate]\label{strichartz}
Let $2\le p<\infty$ and $q\le r\le\infty$, with $q$ as in
\eqref{critical}. If
\begin{equation}\label{wavepairs}
 \frac1r\le\frac{3n-4}{6}\Big(\frac12-\frac1p\Big),
\end{equation}
then the solution of \eqref{wave} satisfies
\begin{equation}\label{strwave}
 \|u\|_{L_t^r L_x^p}
 \lesssim \|f_0\|_{H_{\mathscr L}^s}+\|f_1\|_{H_{\mathscr L}^{s-1}},
 \qquad s=n\Big(\frac12-\frac1p\Big)-\frac1r .
\end{equation}
\end{theorem}

On smooth bounded domains in $\R^3$, Burq, Lebeau and Planchon
\cite[Section~2]{BLP} and Burq and Planchon \cite[Section~2]{BP}
deduced Dirichlet and Neumann Strichartz estimates, respectively,
from spectral cluster bounds.
For each finite $r$ in its range, \Thmref{strichartz} extends the
estimates of Blair, Smith and Sogge \cite[Theorem~1.1]{BSSwave}
to smaller spatial exponents $p$.
For strictly convex boundaries, see \cite[Theorem~1.5]{ILLP}
(Dirichlet) and \cite[Theorem~1.4]{IS} (Neumann).

\begin{proof}[Proof of Theorems~\ref{sqfun} and~\ref{strichartz}]
Let $P=\sqrt{\mathscr L}$ in this proof. By density we may take
finite eigenfunction sums as data. The solution of \eqref{wave} is
\[
 u(t)=\cos(tP)f_0+P^{-1}\sin(tP)f_1 ,
\]
where the sine quotient equals $t$ at zero. The spectrum below one
is finite and $P^{-1}$ gains one derivative on the remaining spectrum.
By time reversal it suffices to estimate $e^{itP}f$.

Choose $\chi\in\mathcal S(\R)$ with $|\chi|\ge1$ on $I$ and
$\supp\widehat\chi\subset(-1/2,1/2)$. For each $\tau$ the multiplier
$\widehat\chi(\tau-P)$ localizes to $[\tau-1/2,\tau+1/2]$. For
$2\le p\le\infty$ and $\beta\ge0$, Plancherel's theorem in $t$,
Minkowski's inequality, \eqref{main} and the spectral theorem give
\begin{equation}\label{timesob}
 \begin{aligned}
 \|\chi(t)e^{itP}f\|_{L_x^p H_t^\beta(\R)}
 &\lesssim\Big(\int_\R\la\tau\ra^{2\beta}
           \|\widehat\chi(\tau-P)f\|_p^2\,d\tau\Big)^{1/2}\\
 &\lesssim\Big(\int_\R\la\tau\ra^{2(\beta+\delta(p))}
           \|\widehat\chi(\tau-P)f\|_2^2\,d\tau\Big)^{1/2}
 \lesssim\|f\|_{H_{\mathscr L}^{\beta+\delta(p)}} .
 \end{aligned}
\end{equation}
Taking $\beta=0$ in \eqref{timesob} gives \eqref{squarewave}. For $p=q$ take
$\beta=1/2-1/q$. By \eqref{critical} and Sobolev embedding in time, \eqref{timesob} gives
\begin{equation}\label{diagwave}
 \|e^{itP}f\|_{L^q(I\times M)}
 \lesssim\|f\|_{H_{\mathscr L}^{1/2+1/(3n+2)}} .
\end{equation}
Complex interpolation of \eqref{diagwave} with the $L_t^\infty L_x^2$
bound from unitarity gives \eqref{strwave} on the line of equality
in \eqref{wavepairs}, since
\[
 \frac1r=\frac{\theta}{q},\qquad
 \frac1p=\frac{1-\theta}{2}+\frac{\theta}{q},\qquad
 s=\theta\Big(\frac12+\frac1{3n+2}\Big),\qquad 0\le\theta\le1 .
\]
If \eqref{wavepairs} is strict, let $p_0<p$ give equality at the same $r$.
By Sobolev embedding the form of $1+\mathscr L$ controls $\|v\|_{2n/(n-2)}^2$.
Applying \cite[Theorems~1 and~3]{Varopoulos} to the symmetric
submarkovian semigroup $e^{-t(1+\mathscr L)}$, $t>0$, gives
\[
 \|v\|_p\lesssim\|(1+\mathscr L)^{\alpha/2}v\|_{p_0},
 \qquad \alpha=n\Big(\frac1{p_0}-\frac1p\Big).
\]
Apply this to $u(t)$ and use \eqref{strwave} at $p_0$ for
$(1+\mathscr L)^{\alpha/2}u$.
\end{proof}

\subsection*{Sharpness}
On $[0,1]\times S^{n-1}$ with coordinates $(r,\omega)$ and measure $dr\,dS$, let
\[
 \mathscr L=-\partial_r^2+(1+r)(-\Delta_{S^{n-1}}).
\]
For each integer $m\ge1$, let $Y_m$ be the $L^2$-normalized highest
weight harmonic proportional to $(\omega_1+i\omega_2)^m$ on $S^{n-1}$,
with eigenvalue $\tau_m^2=m(m+n-2)$ for $-\Delta_{S^{n-1}}$.
Let $(E_m,u_m)$ be the first eigenpair of the normal problem
\[
 -u_m''(r)+\tau_m^2r u_m(r)=E_m u_m(r),\qquad
 0<r<1,\qquad \|u_m\|_{L^2(0,1)}=1,
\]
with $u_m(0)=u_m(1)=0$ or $u_m'(0)=u_m'(1)=0$.
Testing the Rayleigh quotient with $\phi(m^{2/3}r)$ for fixed
$0\ne\phi\in C_c^\infty(0,1)$ gives
\[
 \tau_m^2\int_0^1 r|u_m(r)|^2\,dr\le E_m\lesssim m^{4/3}.
\]
Thus $u_mY_m$ has frequency $\sqrt{\tau_m^2+E_m}\approx m$, and at
least half its $L^2$ mass lies in $r\le Cm^{-2/3}$ for large $C$.
Since $Y_m$ concentrates within $Cm^{-1/2}$ of a great circle
(and has constant modulus for $n=2$), \eqref{tube} gives the first
power in \eqref{critical}.

The degree $m$ zonal harmonic centered at the north pole attains the
second power in \eqref{closed} \cite[Chapter~5]{SoggeFIO}. Its parity
$(-1)^m$ across the equator gives the same lower bound on the hemisphere
for Dirichlet data when $m$ is odd and Neumann data when $m$ is even.

\subsection{Organization}
Section~\ref{reduction} deduces \Thmref{wholewindow} from a boundary
decomposition and a local $L^q$ estimate for returning rays.
Section~\ref{twoproofs} proves both using Lemmas~\ref{physprice}--\ref{neglem}
and \Propref{bandprop}.
Section~\ref{local} establishes the tangential and normal estimates.
Section~\ref{budget} bounds the $L^2$ mass in boundary boxes and
treats rays accelerating into the interior. Section~\ref{normal} uses Airy modes to reduce the estimate for a single
normal energy band to two Fourier integral estimates.
Section~\ref{kernel} proves the short-time estimate by Poisson summation.
Section~\ref{tree} treats longer intervals by bilinear estimates.

\subsection*{Notation}
Fix $n\ge3$. Let $k=n-2$, $D=3n+2=3k+8$ and $1/q+1/q'=1$.
By~\eqref{critical},
\begin{equation}\label{indices}
 \frac12-\frac1q=\frac3D,\qquad
 \frac2q=\frac{3k+2}{D},\qquad \delta(q)=\frac12-\frac2D .
\end{equation}
Write $X\lesssim Y$ if $X\le CY$ independently of frequency,
and $X\approx Y$ if $X\lesssim Y\lesssim X$.
We write $X\ll Y$ or $Y\gg X$ when $X/Y$ is sufficiently small.
Let $\one_I$ denote the indicator of $I$. We use $dV$ on $M$ and counting
measure on discrete indices. Inner products are linear in the first entry.
We write
\[
 \begin{gathered}
  \|f\|_p=\|f\|_{L^p},\qquad \|T\|_{p\to q}=\|T\|_{L^p\to L^q},\\
  [P,B]=PB-BP,\qquad \la z\ra=(1+|z|^2)^{1/2}.
 \end{gathered}
\]
Let $\mathbf e_j$ be the $j$th coordinate vector, $D_y=-i\nabla_y$
and $\mathcal F_y$ the unitary Fourier transform in $y$.
Write $\Dom B$ for the domain of $B$ and $B^*$ for its adjoint.
For a normed space $X$, $O_X(a)$ denotes a term of norm at most $Ca$.
For scalar profiles $a$ and Sobolev norms at scale $\Lambda>0$ we use
\begin{equation}\label{profile}
 a(v)=\int e^{itv}\widehat a(t)\,dt,\qquad
 \|f\|_{H^j_\Lambda}=\|\la D_y/\Lambda\ra^j f\|_2 .
\end{equation}
For $y,y'\in\R^m$ and $\omega>0$ let $K_a$ have kernel
\begin{equation}\label{kerneldef}
 K_a(y,y')=(2\pi)^{-m}\int_{\R^m} e^{i(y-y')\cdot\zeta}
                          a(y,y',\zeta/\omega)\,d\zeta .
\end{equation}
For left, right and Weyl quantization, evaluate the symbol at $y$,
$y'$ and $(y+y')/2$, respectively. Write $a^w$ for Weyl quantization
and $\sigma_B$ for the symbol of $B$. A cutoff to a set is a smooth
function equal to one near that set. A bound $a=O(B)$ with derivatives
at scale $\delta$ means
\[
 |\partial^\alpha a|\lesssim_\alpha B\,\delta^{-|\alpha|}
 \qquad\text{for every multi-index }\alpha .
\]
Constants are independent of scales and chart centers unless indicated
by a subscript.

\subsection*{Acknowledgments}
The authors are partially supported by the National Key R\&D Program of China
(Grant No.~2024YFA1015300) and by NSFC Grants 12371097 and 12626206.

\section{Proof of \Thmref{wholewindow}}\label{reduction}

We reduce \eqref{main} to $p=q$ and use the $L^2$ mass in each family
of boundary boxes to sum the local $L^q$ estimates.

\subsection{The critical exponent}\label{criticalreduction}
Let $u=\Pi_\lambda f$. The spectral theorem and the quadratic form
of $\mathscr L$ give, by \eqref{projector},
\begin{equation}\label{windowbound}
 \|u\|_2\le\|f\|_2,\qquad
 \|(\mathscr L-\lambda^2)u\|_2\le(2\lambda+1)\|u\|_2,\qquad
 \|\nabla u\|_2\lesssim\lambda\|u\|_2.
\end{equation}
As in \cite[p.~149]{SS}, reflect the metric and density evenly
across the boundary. The coefficients on the double are Lipschitz.
Odd reflection for Dirichlet data and even reflection for Neumann
data preserve the spectral localization in \eqref{projector}.
Thus Smith's estimate \cite[(5)]{Smith} gives
\[
 \|u\|_\infty\lesssim\lambda^{(n-1)/2}\|u\|_2.
\]
The two exponents in \eqref{critical} are affine in $1/p$ and agree
at $p=q$. By \eqref{windowbound}, interpolation with the bounds at
$p=2$ and $p=\infty$ reduces \eqref{main} to
\begin{equation}\label{target}
 \|u\|_q\lesssim\lambda^{\delta(q)}\|u\|_2 .
\end{equation}
For bounded $\lambda$ this follows by equivalence of norms on a fixed
finite-dimensional spectral subspace. Henceforth $\lambda$ is large.

\subsection{Boundary scales and the normal variable}
In boundary normal coordinates $(y_o,r)$ with $r$ increasing inwards,
let $p_{\rm tan}$ be the tangential principal symbol of
$\lambda^{-2}\mathscr L$ at covector $\lambda\eta$ and let
$p_\partial=p_{\rm tan}|_{r=0}$. Taylor's formula gives
\begin{equation}\label{boundarysymbol}
 p_{\rm tan}(y_o,r,\eta)=p_\partial(y_o,\eta)+rF_0(y_o,\eta)+r^2G_o(y_o,r,\eta),
 \qquad F_0=\partial_r p_{\rm tan}|_{r=0} .
\end{equation}
Here $G_o$ is smooth. By Hamilton's equations the derivative of the
normal momentum at $r=0$ is $-F_0$. To choose a scale even where
$F_0$ vanishes, we measure its variation along the Hamilton flow
of $p_\partial$. Let
\begin{equation}\label{jets}
 H_a=\partial_\eta a\cdot\partial_{y_o}-\partial_{y_o} a\cdot\partial_\eta,
 \qquad F_j=H_{p_\partial}^jF_0\quad(j\ge1).
\end{equation}
We use the same convention in other canonical coordinates.
For $0<b\le1$ on a fixed compact covector set, Taylor's formula along the flow gives
\[
 \int_0^b F_0\circ\exp(tH_{p_\partial})\,dt
 =bF_0+\sum_{j=1}^{D-2}\frac{b^{j+1}}{(j+1)!}F_j+O(b^D).
\]
We measure the terms after $bF_0$ separately to avoid cancellation.
For dyadic $b,A>0$ with $b\le1$ let
\begin{equation}\label{sizes}
 \begin{gathered}
 G_b=\Big(b^{2D}+\sum_{j=1}^{D-2} b^{2j+2}F_j^2\Big)^{1/2},\qquad
 S=A^{1/D},\qquad \Delta=A/b,\\
 \Lambda=b\lambda,\qquad \Omega=\Lambda A^2 .
 \end{gathered}
\end{equation}
A signed box is a region in phase space over a boundary cube of
side $b$ on which
$F_0$ has fixed sign and
\begin{equation}\label{jet}
 G_b\approx A,\qquad |F_0|\approx\Delta,\qquad \Omega S^{1/4}\ge C_* .
\end{equation}
Here $C_*$ is a sufficiently large constant. We call the box positive
if $F_0>0$ and negative if $F_0<0$. On an unsigned box we require
only $|F_0|\lesssim\Delta$ in place of the sign and size conditions
on $F_0$.
Since $b^D\le G_b\lesssim b^2$, \eqref{sizes} and \eqref{jet} give
\begin{equation}\label{scaleconseq}
 b^D\lesssim A\lesssim b^2,\quad b\lesssim S\lesssim1,\quad
 b^{-1}\lesssim\Omega^{2D},\quad A^{-1}\lesssim\Omega^{4D}.
\end{equation}

Over time $b$ a normal velocity of size $A$ gives a displacement of
size $bA$. On a signed box the linear term has size
$(bA)|F_0|\approx A^2$ by \eqref{sizes}--\eqref{jet}.
Index the boundary cubes by $i$ and denote their centers by $y_i$. Let
\begin{equation}\label{boxvars}
 y_o=y_i+by,\qquad r=bAz,\qquad \mathfrak p=D_z/\Omega=D_r/(\lambda A) .
\end{equation}
By \eqref{sizes} and \eqref{boxvars}, tangential and normal frequencies
of sizes $\lambda$ and $\lambda A$ become frequencies of sizes
$\Lambda$ and $\Omega$ in $y$ and $z$, respectively.
In \eqref{kerneldef} use $\omega=\lambda$ before \eqref{boxvars}
and $\omega=\Lambda$ afterwards unless specified.

Let $P_\partial$ be the divergence-form operator in coordinate measure
with principal symbol
$p_\partial$ and derivatives $D_{y_o}/\lambda$. Let $P_0$ be its
rescaling in \eqref{boxvars}, extended elliptically to a fixed large
torus, and $p_0$ its principal symbol. Dividing the spectral equation
by the normal energy scale $A^2$ leads to
\begin{equation}\label{wallop}
 D_0=(1-P_0)/A^2,\qquad \fl=H_{p_0}.
\end{equation}
With $\tilde r=r/b=Az$, the coefficients in \eqref{boundarysymbol}
become
\begin{equation}\label{boxjets}
 F(y,\eta)=b F_0(y_i+by,\eta)/A,\qquad
 G(y,\eta,\tilde r)=b^2G_o(y_i+by,b\tilde r,\eta)
\end{equation}
on an enlargement of the box. Extend both smoothly, with $F$ constant
and $G$ zero for large covectors. Preserve $F\ge c>0$ on positive
boxes and $F\le-c$ on negative boxes.

Odd or even reflection replaces $z$ by $|z|$ in the potential.
Let $\chi_{\rm col}$ be an even cutoff equal to one near zero and
supported in a small collar. With Weyl quantization in $y$ as in
\eqref{kerneldef}, define the model operator in the normal variable by
\begin{equation}\label{signednormal}
 C(z)=F^w+|z|\chi_{\rm col}(z)G^w(A|z|),\qquad
 N=\mathfrak p^2+|z|C(z).
\end{equation}
After division by $A^2$ the reflected principal part at energy one
is $N-D_0$. We measure the residual in the norm
\begin{equation}\label{unitgraph}
 \|f\|_{1,N}=\|f\|_2+\|\mathfrak p f\|_2+\Omega\|(N-D_0)f\|_2 .
\end{equation}
In the local estimates of Sections~\ref{reduction} and~\ref{twoproofs},
take $f\in\Dom\mathfrak p^2\cap\Dom D_0$ supported in a fixed closed
collar inside $\{\chi_{\rm col}=1\}$. Require $f$ to be odd in $z$
for Dirichlet data and even for Neumann data.

Let $\Theta_i$ be a tangential cutoff with left symbol one near
the box and supported where \eqref{boxjets} holds, with margins
$\gtrsim A$. Choose the cutoff and extensions with bounded
derivatives under products of
\begin{equation}\label{retainwords}
             A\partial_{y_j},\qquad A\partial_{\eta_j},\qquad \fl .
\end{equation}

Write $\Theta=\Theta_i$ on a single box and take norms in $(y,z)$.
When several boxes occur, $N_i$ denotes the corresponding operator
\eqref{signednormal}.

\subsection{Two propositions}
By \eqref{boxvars} and \eqref{indices}, undoing the $L^2$-isometric
dilation multiplies the $L^q$ norm by $(b^n A)^{-3/D}$. Only positive
boxes require a separate estimate for rays returning to the boundary.
For wave propagation near the boundary, see \cite{BSSwave} in general
and \cite{ILP,ILLP} for strictly convex domains.

\begin{proposition}\label{decomp}
If $u\in\operatorname{Ran}\Pi_\lambda$ and $\|u\|_2=1$, then
\begin{equation}\label{globalboxes}
 \|u\|_q\lesssim\lambda^{\delta(q)}+
 \sum_{b,A}(b^n A)^{-3/D}\sqrt{\frac bS}\,
 \sup_{\|f\|_{1,N}\le1}\|\Theta f\|_q .
\end{equation}
The sum runs over scales admitting positive boxes in \eqref{jet}.
The supremum includes all such boxes at the given scale.
\end{proposition}

\begin{proposition}\label{free}
On each positive box in \eqref{jet},
\begin{equation}\label{overview}
 \|\Theta f\|_q\lesssim\Lambda^{\delta(q)} S^4\|f\|_{1,N}.
\end{equation}
\end{proposition}

\subsection{Proof of \Thmref{wholewindow}}
Apply \eqref{overview} to the supremum in \eqref{globalboxes}.
By \eqref{indices} and \eqref{sizes}, the powers of $b$ cancel and
\begin{equation}\label{scalegain}
 (b^n A)^{-3/D}\Lambda^{\delta(q)} S^4\sqrt{b/S}=\lambda^{\delta(q)} S^{1/2}.
\end{equation}
Since $A\lesssim b^2$ by \eqref{scaleconseq}, the dyadic sum satisfies
\[
 \sum_b\sum_{A\lesssim b^2} S^{1/2}
 =\sum_b\sum_{A\lesssim b^2} A^{1/(2D)}
 \lesssim\sum_b b^{1/D}\lesssim1 .
\]
Thus \eqref{globalboxes} and \eqref{scalegain} give \eqref{target}
by homogeneity. Interpolation as in Section~\ref{criticalreduction}
proves \eqref{main}.\qed

\section{Proofs of Propositions~\ref{decomp} and~\ref{free}}\label{twoproofs}

Comparing cutoffs at adjacent boundary scales gives \Propref{decomp},
while summing over the spectral bands of $D_0$ in \eqref{wallop}
gives \Propref{free}.

\subsection{Auxiliary estimates}
Let $w>0$ and let $\chi\in C_c^\infty(\R)$ be even, supported in
$[-1,1]$ and equal to one near zero. On a signed box the linear
part of the potential in \eqref{signednormal} satisfies
$|zF|\approx w^2$ for $|z|\approx w^2$ by \eqref{jet} and \eqref{boxjets}.
If the normal Fourier support of $f$ lies in $|\mathfrak p|\lesssim w$,
the kinetic term satisfies $\|\mathfrak p^2 f\|_2\lesssim w^2\|f\|_2$.
For $\Omega w^3\gtrsim1$, the product rule and \eqref{boxvars} give
\[
 \|[\mathfrak p^2,\chi(z/w^2)]f\|_2
 \lesssim \big((\Omega w)^{-1}+(\Omega^2w^4)^{-1}\big)\|f\|_2
 \lesssim (\Omega w)^{-1}\|f\|_2 .
\]
For an operator $B$ in the normal variable we therefore extend
\eqref{unitgraph} to
\begin{equation}\label{tracebudget}
 \|f\|_{w,B}=\|f\|_2+w^{-1}\|\mathfrak p f\|_2+w\Omega\|(B-D_0)f\|_2.
\end{equation}
To localize near the boundary at low normal frequencies and small
$|D_0|$, let $0<c_1\ll c_0\ll1$ and define
\begin{equation}\label{lowtest}
 \chi_w(z)=\chi\big(z/(c_1w^2)\big),\qquad
 \mathsf P_w=\one_{[0,c_0w^2]}(\mathfrak p^2)
             \one_{[-c_0w^2,c_0w^2]}(D_0)\chi_w .
\end{equation}

\begin{lemma}\label{physprice}
On any box, for $\Omega^{-1/3}\lesssim w\le1$,
\begin{equation}\label{piecebound}
 \|\Theta f\|_q\lesssim\Lambda^{\delta(q)} S^4 w^{-1/2+1/D}
 \big(\|f\|_{w,N}+\Omega w^3\|\mathsf P_w f\|_2\big).
\end{equation}
\end{lemma}

To state the mass estimate, fix a boundary chart and multiply
$u\in\operatorname{Ran}\Pi_\lambda$ by a smooth cutoff independent
of $r$ near zero. Let $v_0$ be the odd or even reflection of the
product, according to the boundary condition, divided by $\sqrt2$.
Use Lebesgue measure in the chart.
Fix $b,A$ as in \eqref{sizes} with $\Omega S^{1/4}\ge C_*$.
Let $K$ have tangential left symbol $\sigma_K$ supported in a fixed
compact covector set where $G_b\approx A$ and $|F_0|\lesssim\Delta$.
Assume
\begin{equation}\label{testflow}
 |(\Delta\partial_{y_o,\eta})^\alpha\sigma_K|
 +|(\Delta\partial_{y_o,\eta})^\alpha(bH_{p_\partial}\sigma_K)|
 \lesssim_\alpha 1 .
\end{equation}
Use a smooth partition of unity $\omega_i$ on the cubes in \eqref{boxvars}
with bounded overlap and bounded derivatives at scale $b$.
Let $\chi_\perp,\psi_\perp$ be even, compactly supported cutoffs equal
to one near zero, with $\chi_\perp$ supported in the collar. Let
\begin{equation}\label{boxfield}
 f_i(y,z)=(b^n A)^{1/2}\chi_\perp(z)\psi_\perp(\mathfrak p)
             [\omega_i K v_0](y_i+by,bAz).
\end{equation}
Choose $\Theta_i$ and the extensions of $F,G$ so that
$\sigma_{\Theta_i}=1$ and \eqref{boxjets} holds on a neighborhood of
$\supp(\omega_i\sigma_K)$ in the coordinates \eqref{boxvars}.

\begin{lemma}\label{masslem}
Under \eqref{testflow}, the functions in \eqref{boxfield} satisfy
\begin{equation}\label{bandbudget}
 \sum_i\big(\|f_i\|_{1,N_i}^2+\|(1-\Theta_i)f_i\|_q^2\big)
 \lesssim (b/S)\|u\|_2^2 .
\end{equation}
\end{lemma}

\begin{lemma}\label{neglem}
Estimate \eqref{overview} also holds on negative boxes in \eqref{jet}.
\end{lemma}

For the spectral cutoffs below we use the following estimate, proved
in Section~\ref{local}. If the symbol of a tangential operator $U$
has bounded derivatives under products of \eqref{retainwords} and
is constant outside a compact covector set, then by \eqref{wallop},
\begin{equation}\label{wallcomm}
 \|[D_0,U]\|_{2\to2}=A^{-2}\|[P_0,U]\|_{2\to2}\lesssim \Omega^{-1} .
\end{equation}

On a positive box, \eqref{lowtest} and \eqref{piecebound} at $w=1$
leave only the spectral interval $|D_0|\le c_0$ to consider.
Choose a smooth partition
\begin{equation}\label{bandsplit}
 1=\gamma(D_0)+\sum_l\theta_l(D_0/l^2),\qquad
 \Omega^{-1/3}\lesssim l\ll1 .
\end{equation}
Here $l^2$ is dyadic and $1-\gamma$ is a cutoff to $[-c_0,c_0]$
supported in a small neighborhood of zero.
The functions $\theta_l$ have common compact support
and bounded derivatives. They vanish on $[-c_0,c_0]$ except in the
lowest band $l\approx\Omega^{-1/3}$, which contains zero.

\begin{proposition}\label{bandprop}
For some $0<\varepsilon\le1$ depending only on $n$, each band
in \eqref{bandsplit} on a positive box satisfies
\begin{equation}\label{bandbound}
 \begin{aligned}
 \|\Theta\theta_l(D_0/l^2)f\|_q
 &\lesssim\Lambda^{\delta(q)} S^4\|f\|_{1,N}\\
 &\quad\times
 \big(l+(\Omega l^3)^{-1}
      +\min\{\Omega l^6,(\Omega l^6)^{-1}\}\big)^\varepsilon .
 \end{aligned}
\end{equation}
\end{proposition}

\subsection{Proof of \Propref{decomp}}
Use a finite partition of unity.
For an interior cutoff, extend the metric and density to a smooth
closed manifold. Denote the extended operator by $\mathscr L_0$
and the localized function by $v$. By \eqref{windowbound},
$\|(\mathscr L_0-\lambda^2)v\|_2\lesssim\lambda$.
Apply \eqref{closed} at $q$ on disjoint unit intervals $[m,m+1)$
of $\sqrt{\mathscr L_0}$ for $m\ge1$, using finite dimensionality
for $m=0$. Since $\sigma(q)=\delta(q)$, the spectral theorem and
Cauchy--Schwarz give
\[
 \|v\|_q\lesssim
 \Big(\sum_{m\ge0}\frac{(1+m)^{2\delta(q)}}{(1+|m-\lambda|)^2}\Big)^{1/2}
 \Big(\|v\|_2+\lambda^{-1}\|(\mathscr L_0-\lambda^2)v\|_2\Big)
 \lesssim\lambda^{\delta(q)} .
\]
Indeed $(1+m)/\lambda\lesssim 1+|m-\lambda|$ and
$2-2\delta(q)>1$ by \eqref{indices}.

In a boundary chart let $v_0$ be as in \eqref{boxfield}.
Reflect the coefficients evenly. By \eqref{boundarysymbol} the
reflected operator in coordinate measure has principal part
\begin{equation}\label{refop}
 V_o(r)=|r|F_0^w+r^2G_o^w(|r|),\qquad P=(D_r/\lambda)^2+P_\partial+V_o .
\end{equation}
The cutoff, density and Weyl corrections cost $O(\lambda^{-1})$
by \eqref{windowbound}. Matching the traces of $v_0$ and $\partial_r v_0$ across $r=0$
and using boundary $H^2$ regularity \cite[Chapter~5]{TaylorI} give
\begin{align}
 \|(P-1)v_0\|_2&\lesssim\lambda^{-1},\label{localeq}\\
 \sum_{|\beta|\le2}\|(\partial/\lambda)^\beta v_0\|_2&\lesssim1 .\label{vgraph}
\end{align}

Halving $b$ changes the normal cutoffs away from the low frequencies
in \eqref{lowtest}. The difference of the tangential cutoffs selects
signed boxes. Use $\chi,\chi_\perp,\psi_\perp$ from \eqref{lowtest} and
\eqref{boxfield}. For a smooth dyadic partition generated by $\eta_0$
supported in $[1/2,2]$ and $C_2\gg1$ let
\begin{equation}\label{teltests}
 \begin{gathered}
  \gamma_b=\chi\big(bF_0/(C_2G_b)\big),\qquad e_{b,A}=\eta_0(G_b/A),\\
  U_{b,A}=\chi_\perp(r/(bA))\psi_\perp(D_r/(\lambda A)).
 \end{gathered}
\end{equation}
Write $[a]$ for left quantization in \eqref{kerneldef}, including
fixed cutoffs in the chart and in the tangential covector.
With the frequency threshold in \eqref{jet}, let
\begin{equation}\label{telinput}
 \mathfrak R_b=\sum_{A:\ \Omega S^{1/4}\ge C_*}[\gamma_b e_{b,A}]U_{b,A}v_0 .
\end{equation}

At $b=1$, $G_1\approx1$ and all terms are retained by \eqref{sizes}.
Let $1-B$ be a Fourier cutoff to a large ball in
$(D_{y_o},D_r)/\lambda$. Enlarge the frequency cutoffs and $C_2$
and shorten the collar so that $\gamma_1$ and both cutoff factors
of $U_{1,A}$ in \eqref{teltests} equal one on this ball over $\supp v_0$.
By \eqref{telinput} and $\sum_A e_{1,A}=1$, integration by parts
off the enlarged supports gives, for every $j$,
\[
 v_0-\mathfrak R_1
 =Bv_0-\sum_A[\gamma_1e_{1,A}]U_{1,A}Bv_0+O_{H^1}(\lambda^{-j}).
\]
Extend \eqref{refop} elliptically with Lipschitz coefficients.
The first absolute moment of the kernel of $1-B$ is $O(\lambda^{-1})$.
Thus $\|[P,B]v_0\|_2\lesssim\lambda^{-1}$ by \eqref{vgraph}.
Coercivity at high frequency and \eqref{localeq} give
\[
 \|Bv_0\|_2+\|\lambda^{-1}\nabla Bv_0\|_2\lesssim\|(P-1)Bv_0\|_2\lesssim\lambda^{-1}.
\]
At $b=1$ the cutoffs are bounded on $L^q$ by the $L^1$ bounds
on their kernels. Sobolev interpolation and \eqref{indices} give
\[
 \|v_0-\mathfrak R_1\|_q\lesssim\lambda^{-1+3n/D}=\lambda^{-2/D}.
\]

By \eqref{sizes}, $\mathfrak R_b=0$ for small $b$. Thus
\[
 \mathfrak R_1=\sum_{b\le1}(\mathfrak R_b-\mathfrak R_{b/2}).
\]
For $b'=b/2$ expand $\mathfrak R_b-\mathfrak R_{b'}$
using $e_{b,A}$ and $e_{b',A'}$ in \eqref{teltests}--\eqref{telinput}.
Write $S',\Omega'$ for \eqref{sizes} at $(b',A')$. On the overlap,
\begin{equation}\label{adjacentscales}
 \begin{gathered}
 2^{-D}\le G_{b'}/G_b\le1/4,\qquad 2^{-D-2}A\le A'\le A ,\\
 \frac{\Omega S^{1/4}}{\Omega'(S')^{1/4}}=2\Big(\frac{A}{A'}\Big)^{2+1/(4D)} .
 \end{gathered}
\end{equation}
Thus each $A$ meets $O_D(1)$ values of $A'$ and retaining
$(b',A')$ implies retaining $(b,A)$.
For \eqref{testflow}, $bH_{p_\partial}$ takes $b^{j+1}F_j/A$
to $b^{j+2}F_{j+1}/A$ by \eqref{jets}, bounded even at $j+1=D-1$
by \eqref{scaleconseq}. For $|\alpha|\ge1$, \eqref{sizes} gives
\[
 \big|(\Delta\partial_{y_o,\eta})^\alpha(b^{j+1}F_j/A)\big|
 \lesssim_\alpha b^j .
\]

For each pair use $\omega_i$ in \eqref{boxfield}, with $K$ the
tangential operator of the term under consideration. We claim that,
except for the terms with $F_0>0$ specified below,
\begin{equation}\label{telcost}
 \|\Theta_i f_i\|_q\lesssim\Lambda^{\delta(q)}S^{4-1/4}
 \|f_i\|_{1,N_i}+O_j(\Omega^{-j})\qquad(j\ge1).
\end{equation}
If only $(b,A)$ is retained, \eqref{adjacentscales} gives
$\Omega\lesssim S^{-1/4}$. Use \eqref{piecebound} of
\Lemref{physprice} at $w=1$ with $\|\mathsf P_1 f_i\|_2\lesssim\|f_i\|_2$.

If both pairs are retained, their contribution is
\begin{equation}\label{diff}
 [\gamma_b e_{b,A}e_{b',A'}](U_{b,A}-U_{b',A'})v_0
 +[(\gamma_b-\gamma_{b'})e_{b,A}e_{b',A'}]U_{b',A'}v_0 .
\end{equation}
For the first term use $(b,A)$ coordinates and let $f_i$ denote
the difference of the two localized functions. By \eqref{adjacentscales}
the relative dilations are bounded, so \eqref{bandbudget} applies
to each function. Choose $c_0,c_1$
in \eqref{lowtest} so both position cutoffs equal one on $\supp\chi_1$
and both frequency cutoffs equal one on $|\mathfrak p|\le2\sqrt{c_0}$.
Thus only the Fourier tail of $\chi_1$ at frequencies
$\gtrsim\Omega$ couples the difference to
$|\mathfrak p|\le\sqrt{c_0}$. By \eqref{lowtest},
$\|\mathsf P_1f_i\|_2\lesssim_j\Omega^{-j}$, so \eqref{piecebound}
at $w=1$ gives \eqref{telcost}.

In the second term of \eqref{diff}, $\gamma_b-\gamma_{b'}$ vanishes
for small and large $|bF_0/G_b|$ by \eqref{adjacentscales}.
Thus $|F_0|\approx A'/b'$. Split its symbol smoothly according to
the sign of $F_0$ and use $(b',A')$ coordinates.
For $F_0<0$ apply \Lemref{neglem} to get \eqref{telcost}.
For $F_0>0$ use the supremum in \eqref{globalboxes}.

At fixed scales the $f_i$ have bounded spatial overlap. By
$\ell^2\subset\ell^q$, \eqref{boxvars} and \eqref{bandbudget},
each family contributes at most a constant times
\[
 (b^n A)^{-3/D}
 \left[\Big(\sum_i\|\Theta_i f_i\|_q^2\Big)^{1/2}+\sqrt{b/S}\right].
\]
For the terms with $F_0>0$ in the second part of \eqref{diff},
homogeneity and \eqref{bandbudget} give
the summand in \eqref{globalboxes} for the first term. For all
other pieces use \eqref{telcost} and \eqref{bandbudget}. By
\eqref{indices}, \eqref{sizes} and \eqref{scalegain},
\[
 \Lambda^{\delta(q)}S^4=\Lambda^{3k/(2D)}\Omega^{2/D}\gtrsim1,\qquad
 (b^n A)^{-3/D}\Lambda^{\delta(q)}S^{4-1/4}\sqrt{b/S}
 =\lambda^{\delta(q)}S^{1/4}.
\]
The latter bound thus covers the second term for every family.
By \eqref{scaleconseq}, taking $j$ large absorbs the $O(b^{1-n})$
cubes and the dilation factors in the errors. Each scale has boundedly
many neighbors by \eqref{adjacentscales}, and
\[
 \sum_b\sum_{A\lesssim b^2}S^{1/4}
 \lesssim\sum_b b^{1/(2D)}\lesssim1
\]
by \eqref{sizes}. This proves \eqref{globalboxes}.\qed

\subsection{Proof of \Propref{free}}
Normalize $\|f\|_{1,N}\le1$. In \eqref{bandsplit},
$\mathsf P_1\gamma(D_0)f=0$ by \eqref{lowtest}.
Apply \eqref{wallcomm} with $U=C(z)$ from \eqref{signednormal}.
Fourier inversion of $1-\gamma$ in \eqref{profile} and Duhamel's
formula give
\[
 \|[C(z),\gamma(D_0)]\|_{2\to2}\lesssim\Omega^{-1}.
\]
Since $\gamma(D_0)$ commutes with $z$ and $\mathfrak p$,
\eqref{unitgraph} and \eqref{piecebound} at $w=1$ imply
\[
 \|\Theta\gamma(D_0)f\|_q
 \lesssim\Lambda^{\delta(q)} S^4\|\gamma(D_0)f\|_{1,N}
 \lesssim\Lambda^{\delta(q)} S^4 .
\]
For the remaining bands \eqref{bandbound} suffices, since
\[
 \sum_l\left(l^\varepsilon+(\Omega l^3)^{-\varepsilon}
       +\min\{(\Omega l^6)^\varepsilon,(\Omega l^6)^{-\varepsilon}\}\right)
 \lesssim1 .
\]
Indeed the sums are geometric by \eqref{bandsplit}, splitting
the last at $l=\Omega^{-1/6}$.
This proves \eqref{overview}.\qed

\section{Local estimates}\label{local}

We derive the tangential estimate used in Section~\ref{normal} and
prove \Lemref{physprice} by extending across $z=0$ and restricting
the normal frequency.

\subsection{Fourier integral operators}

For \eqref{kerneldef}, including amplitudes acting between
Hilbert spaces, we use
\begin{equation}\label{ampnorm}
 \|\partial^\beta a\|_\infty\lesssim_\beta\delta^{-|\beta|},\qquad
 \omega\delta^2\gtrsim1
 \quad\Longrightarrow\quad\|K_a\|_{2\to2}\lesssim1 .
\end{equation}

Take $\psi\in\mathcal S(\R^m)$ with $\|\psi\|_2=1$. For
$v=(x,\xi)\in\R^{2m}$ let
\begin{equation}\label{windowiso}
 \psi_v(y)=\omega^{m/4}e^{i\omega y\cdot\xi}\psi(\sqrt\omega(y-x)),
 \qquad \mathcal Wf(v)=\la f,\psi_v\ra,\qquad
 \|\mathcal Wf\|_2=\|f\|_2 .
\end{equation}
We use $(\omega/2\pi)^m\,dv$ in the range. The isometry follows
from Plancherel in $\xi$.
For positivity take the Gaussian window $\psi(y)=\pi^{-m/4}e^{-|y|^2/2}$.
Completing the square gives, for a symbol $a(x,\xi)$,
\begin{equation}\label{wick}
 \mathcal W^*a\mathcal W
 =\big((\omega/\pi)^m e^{-\omega|\cdot|^2}*a\big)^w .
\end{equation}
The amplitude in \eqref{ampnorm} has bounded derivatives in
$(y,y',\zeta/\omega)$ at scale $\omega^{-1/2}$. For unit vectors
$e,e'$ in the input and output spaces, integration by parts gives
\[
 |\la K_a(\psi_v e),\psi_{v'}e'\ra|\lesssim_N\la\sqrt\omega(v-v')\ra^{-N}.
\]
Schur's test and \eqref{windowiso} prove \eqref{ampnorm}.
Separate dilations suffice if the scales in each pair
$(y_j,\zeta_j/\omega)$ have product $\gtrsim\omega^{-1}$.

For real $\phi$ on $\R^m$ with bounded derivatives of order $\ge2$
and $a\in C_c^\infty(\R^m)$ with bounded derivatives, integration by parts gives
\begin{equation}\label{nonstat}
 (1-i\nabla\phi\cdot\nabla)e^{i\phi}=\la\nabla\phi\ra^2 e^{i\phi},
 \qquad \left|\int e^{i\phi}a\right|
 \lesssim_N\int_{\supp a}\la\nabla\phi\ra^{-N}.
\end{equation}
On a fixed patch near a nondegenerate critical point $z_c$,
stationary phase in Morse coordinates \cite[Theorem~7.7.5]{HorI} gives
\begin{equation}\label{statphase}
 \int e^{i\omega(\phi(z)-\phi(z_c))}a(z)\,dz=O_{C^j}(\omega^{-m/2}).
\end{equation}
Here $C^j$ refers to smooth parameters with bounded derivatives
and bounded inverse Hessian at $z_c$. Differentiate in Morse
coordinates and use \eqref{nonstat} off the critical patch.

Symbol composition pairs a covector shift $u$ with a spatial
shift $v$. For $f\in C_c^\infty(\R^{2m})$ and $j\ge1$, Fourier inversion gives
\begin{equation}\label{bilinearphase}
 \begin{aligned}
 \mathcal I_\omega f
 &=\Big(\frac{\omega}{2\pi}\Big)^m
       \iint e^{-i\omega u\cdot v}f(u,v)\,du\,dv\\
 &=\sum_{|\alpha|<j}\frac{(-i/\omega)^{|\alpha|}}{\alpha!}
     \partial_u^\alpha\partial_v^\alpha f(0,0)+O_j(\omega^{-j}).
 \end{aligned}
\end{equation}
For $(\xi,\eta)$ dual to $(u,v)$, expand the multiplier
$e^{i\xi\cdot\eta/\omega}$ by Taylor's formula. Off a neighborhood
of zero integrate by parts against $-u\cdot v$. This allows
all derivatives of $f$, including parameter derivatives, to grow
polynomially of fixed degree.

Write $a\#b$ for the symbol of a product and $R_j$ for the error
after terms of order $<j$. For left symbols $a,b$ with bounded
derivatives at scales $\delta_a,\delta_b\gtrsim\omega^{-1/2}$,
rescale $u,v$ separately in \eqref{bilinearphase} to get
\begin{equation}\label{prodrem}
 \begin{aligned}
 a\#b&=\mathcal I_{\omega\delta_a\delta_b}
       [a(y,\eta+\delta_a u)b(y+\delta_b v,\eta)],\\
 \|\partial^\beta R_j\|_\infty&\lesssim_{j,\beta}
       \min(\delta_a,\delta_b)^{-|\beta|}(\omega\delta_a\delta_b)^{-j}.
 \end{aligned}
\end{equation}
For amplitudes use $a(y,y+\delta v,\eta+\delta u)$ at frequency
$\omega\delta^2$ to obtain a left symbol. For the Weyl product, rescaling the
two shifts in \cite[(18.5.6)]{HorIII} gives the same bound
(see also \cite[Theorem~18.5.5]{HorIII}). For disjoint supports all expansion terms vanish.
Use operator norms for Hilbert spaces and $\ell^2$ for partitions
of bounded overlap. Treat polynomial factors by differentiating the
kernel. On a torus periodize and use \eqref{nonstat} between disjoint lifts.

Partition an interval $I$ into consecutive intervals $I_j$. Let $D'$ act
boundedly between space-time $L^q$ spaces, preserving each time block.
For $f$ in a Hilbert space let $(\mathcal T f)(t)=\mathcal T(t)f$.
Assume that for some $K\ge0$ on $I-I$,
\[
 \|\mathcal T(t)\mathcal T(u)^*\|_{q'\to q}\le K(t-u)
       \qquad(t\in I_i,\ u\in I_j,\ |i-j|>1).
\]
Then, also for Hilbert-valued outputs,
\begin{equation}\label{blockgram}
 \|D'\mathcal T\|_{2\to q}^2\lesssim
 \sup_j\|\one_{I_j}D'\mathcal T\|_{2\to q}^2+\|D'\|_{q\to q}^2\|K\|_{L^{q/2}(I-I)} .
\end{equation}
In $D'\mathcal T\mathcal T^*(D')^*$ sum $|i-j|\le1$ by duality and
$\ell^{q'}\subset\ell^q$. For $|i-j|>1$ apply Young's inequality in time
between $D'$ and $(D')^*$. Omit the first term if the kernel bound
holds everywhere.

We apply this calculus to the coefficients in \eqref{boxjets}.
A general cutoff at scale $A$ can lose $A^{-1}$ under $\fl$.
To obtain \eqref{retainwords}, let the cutoffs depend on $y$ and
$b^{j+1}F_j/A$ for $0\le j\le D-2$.
Evaluating $F_j$ at $(y_i+by,\eta)$, we obtain from
\eqref{jets}, \eqref{boxvars} and \eqref{wallop}
\[
 \begin{gathered}
  \fl(b^{j+1}F_j/A)=b^{j+2}F_{j+1}/A,\\
  |(A\partial_{y,\eta})^\beta(b^{j+1}F_j/A)|
  \lesssim_\beta b^{j+1} A^{|\beta|-1}\quad(|\beta|\ge1).
 \end{gathered}
\]
For $j\ge D-1$ use $b^{j+1}\lesssim A$ by \eqref{scaleconseq}. Commuting $\fl$ through
$A\partial$ gives bounded combinations of $A\partial$. This proves
\eqref{retainwords} with margins $\gtrsim A$. Use these cutoffs to
extend $F$ to a constant of the prescribed sign on signed boxes
and $G$ to zero.

For a symbol $M$ with bounded derivatives at scale $A$, the second
moment of the Gaussian in \eqref{wick} at frequency $\Lambda$ and
\eqref{ampnorm} give
\begin{equation}\label{airgap}
 \mathcal W^*M\mathcal W=M^w+O(\Omega^{-1}),\qquad
 \|F\mathcal W-\mathcal W F^w\|_{2\to2}\lesssim\Omega^{-1/2}.
\end{equation}
For the second bound expand the square with $M=F,F^2$ and use
\eqref{prodrem}. On a signed box \eqref{jet} let $\iota=\operatorname{sgn}F_0$.
Then $\iota F^w\ge\inf\iota F-O(\Omega^{-1})$.

For the smooth extension of \eqref{signednormal} let
\begin{equation}\label{smoothnormal}
 W(z)=zF^w+z^2\chi_{\rm col}(z)G^w(Az),\qquad
 N_{\rm s}=\mathfrak p^2+W(z).
\end{equation}
Thus $N=\mathfrak p^2+W(|z|)$. By \eqref{airgap} and
\eqref{smoothnormal}, on a signed box with a sufficiently small
collar we have for $z\ge0$
\begin{equation}\label{wallpositive}
 c\le\iota W'(z)\le C,\qquad
 cz\le\iota W(z)\le Cz,\qquad \|W''(z)\|_{2\to2}\lesssim1 .
\end{equation}

By \eqref{wallop} and \eqref{prodrem}, the leading symbol of
$[D_0,U]$ is $i\Omega^{-1}\fl\sigma_U$. The remainder is
$O(A^{-2}(\Lambda A)^{-2})=O(\Omega^{-2})$ since $p_0$ has bounded
second derivatives on the patch. This proves \eqref{wallcomm},
in particular for $C(z)$ in \eqref{signednormal} and its smooth
extension with $z$ in place of $|z|$.

\subsection{Reduction to an evolution equation}

On a fixed torus use derivatives $D_y/\Lambda$. In dimension $n$
let $P$ be a second-order elliptic differential operator with smooth
coefficients and principal symbol $g^{ij}(y)\eta_i\eta_j$. Fix the
coefficient and ellipticity bounds. We factor $P-1$ near energy one and control the
evolution by the graph norm
\begin{equation}\label{graphmass}
 \|f\|_P=\|f\|_2+\Lambda\|(P-1)f\|_2 .
\end{equation}
In dimension $n-1$ we use the same norm for
\begin{equation}\label{tangop}
 P=P_0+a^2 L(F^{2/3})^w,\qquad 0\le a\ll A,\quad 0<L\lesssim1 ,
\end{equation}
on a positive box. The factor $F^{2/3}$ follows by substituting
$z\mapsto F^{-1/3}z$ in $\mathfrak p^2+zF$ at fixed $(y,\eta)$.
In the unperturbed estimates below we take $a=0$, $A=1$ and
$\Omega=\Lambda$.

Let $p=g^{ij}(y)\eta_i\eta_j$ in dimension $n$ and
$p=p_0+a^2 L F^{2/3}$ in \eqref{tangop}. Near $p=1$ choose a
spatial coordinate $t$ with $\partial_{\eta_t}p\ne0$ and write
$y=(t,Y)$, $\eta=(\eta_t,\eta_Y)$.
Write $d_Y=\dim Y$ and $\mathbb T^{d_Y}$
for the torus in $Y$. The implicit function theorem gives
\begin{equation}\label{localroot}
 p-1=c(\eta_t-m(t,Y,\eta_Y)),\qquad
 |c|\gtrsim1,\qquad m=m_0+a^2m_1 .
\end{equation}
Here $m_0$ is the unperturbed root and $c$ averages
$\partial_{\eta_t}p$ between $m$ and $\eta_t$. Implicit differentiation
bounds $m_1$, $\nabla c$ and their derivatives at scale $A$.
The quadratic formula gives a definite Hessian of $m_0$ in $\eta_Y$.
By \eqref{localroot} the perturbation changes it by $O(a^2/A^2)\ll1$.
Interpolate in position to $m_0$ frozen at the chart center, then
cut off in frequency so that $m_{\eta_Y\eta_Y}$ stays close to a
fixed definite matrix on the patch.

For a fixed cutoff $B$ in left or right quantization on this chart,
use $\sigma_B/c$ and $\overline{\sigma_B}c$, respectively, in the
two estimates below. The gradients of both symbols have bounded
derivatives at scale $A$. Thus \eqref{prodrem},
\eqref{graphmass} and \eqref{localroot} give
\begin{align}
 \|(D_t-\Lambda m^w)Bf\|_2&\lesssim\|f\|_P ,\label{firstsimple}\\
 \Lambda\|(P-1)B^*v\|_2&\lesssim\|(D_t-\Lambda m^w)v\|_2+\|v\|_2 .
 \label{reversefactor}
\end{align}

Let $U(t,t')$ be the unitary evolution for $D_t-\Lambda m^w$.
Cut off the initial covector $\theta$ inside the patch and take
time short enough that the rays stay there. With phase $\sigma$
and amplitude $\mathfrak a$, the kernel from $Y'$ to $Y$ is,
modulo $O_N(\Omega^{-N})$ on $L^2$,
\begin{equation}\label{scalarphase}
 \begin{gathered}
 \Big(\frac{\Lambda}{2\pi}\Big)^{d_Y}
 \int e^{i\Lambda(\sigma(t,Y,\theta)-Y'\cdot\theta)}
                         \mathfrak a(t,Y,\theta)\,d\theta,\\
 \sigma_t=m(t,Y,\sigma_Y),\qquad \sigma(t',Y,\theta)=Y\cdot\theta .
 \end{gathered}
\end{equation}
We track $A$ in the construction of \cite[Section~4.1]{SoggeFIO}.
The initial amplitude is the cutoff symbol, or one for plane waves.
By \eqref{localroot}, derivatives of order $j\ge1$ of the Hamilton
vector field are $O_j(A^{1-j})$. For $T=|t-t'|$, the variational equations
give derivative $I+O(T)$ for the position map and its inverse, and
higher derivatives $O_j(TA^{1-j})$. Thus the initial position
$\sigma_\theta$ satisfies
\begin{equation}\label{phaseunits}
 \sigma_{Y\theta}=I+O(T),\qquad
 |\partial_\theta^j\sigma|\lesssim_j T A^{2-j}\quad(j\ge2).
\end{equation}
Along a ray, differentiating \eqref{scalarphase} twice gives
\begin{equation}\label{rayhessian}
 \frac{d}{dt}\sigma_{\theta\theta}
 =m_{\eta_Y\eta_Y}[\sigma_{Y\theta},\sigma_{Y\theta}] .
\end{equation}
Thus $\sigma_{\theta\theta}/(t-t')$ stays close to a fixed
definite matrix.

To determine $\mathfrak a$, cancel the phase difference in \eqref{kerneldef}.
Let $Y'=Y+Av$ and shift the covector by the mean $\bar\sigma_Y$
of $\sigma_Y$ on $[Y,Y']$. By \eqref{bilinearphase},
\begin{equation}\label{shiftphase}
 e^{-i\Lambda\sigma}m^w(e^{i\Lambda\sigma}\mathfrak a)
 =\mathcal I_\Omega[m(t,Y+Av/2,\bar\sigma_Y+Au)\mathfrak a(t,Y+Av,\theta)] .
\end{equation}
Expand $m$ in \eqref{shiftphase} to first order in $Au$.
The constant term cancels the time derivative of the phase by
\eqref{scalarphase}. Transfer $u_j$ to $-i\Omega^{-1}\partial_{v_j}$ and use
$\partial_v\bar\sigma_Y(0)=A\sigma_{YY}/2$. Writing $\mathcal E$ for the rescaled
Taylor remainder, we obtain
\begin{equation}\label{transport}
 \begin{aligned}
 \mathcal D&=\partial_t-m_{\eta_Y}(t,Y,\sigma_Y)\cdot\partial_Y
          -\tfrac12\operatorname{div}_Y(m_{\eta_Y}(t,Y,\sigma_Y)),\\
 i e^{-i\Lambda\sigma}(D_t-\Lambda m^w)(e^{i\Lambda\sigma}\mathfrak a)
       &=\mathcal D \mathfrak a+\Omega^{-1}\mathcal E \mathfrak a .
 \end{aligned}
\end{equation}
Two such derivatives on the quadratic remainder give
$\Lambda A^2\Omega^{-2}=\Omega^{-1}$.
By \eqref{bilinearphase}, each scaled derivative $(A\partial)^\beta$
of $\mathcal E\mathfrak a$ is bounded by finitely many scaled derivatives
of $\mathfrak a$. For an integer $M\ge1$ solve along rays with zero
initial data for $j\ge1$,
\[
 \mathfrak a=\sum_{j=0}^{M-1}\Omega^{-j}\mathfrak a_j,\qquad
 \mathcal D \mathfrak a_0=0,\quad \mathcal D \mathfrak a_j=-\mathcal E \mathfrak a_{j-1}\quad(j\ge1).
\]
The residual in \eqref{transport} is $\Omega^{-M}\mathcal E \mathfrak a_{M-1}$.
Use \eqref{nonstat} outside the enlarged patch and \eqref{scaleconseq}
to absorb powers of $\Lambda$ by increasing $M$. Duhamel gives
\eqref{scalarphase}.

\subsection{Tangential and normal estimates}

For $P$ as in \eqref{tangop} we claim
\begin{equation}\label{wallscalar}
 \|g\|_q\lesssim\Lambda^{3k/(2D)}\|g\|_P .
\end{equation}
In dimension $n$ write $r$ for one coordinate and $\xi$ for its Fourier
variable. Take $\alpha=1$ without a support restriction, or assume
\[
 \Lambda^{-1/2}\lesssim\alpha<1,\qquad
 \supp\mathcal F_r f\subset\{|\xi|\le C\Lambda\alpha\}.
\]
For the elliptic operator $P$ in dimension $n$ we claim
\begin{equation}\label{apertureglobal}
 \|f\|_q\lesssim\Lambda^{\delta(q)}\alpha^{1/D}(\|f\|_2\,\|f\|_P)^{1/2}.
\end{equation}
For $f$ with collar support use $N_{\rm s}$ in \eqref{smoothnormal}
and the norm \eqref{tracebudget} to obtain
\begin{equation}\label{priceK}
 \|\Theta f\|_q\lesssim\Lambda^{\delta(q)} S^4 w^{-1/2+1/D}\|f\|_{w,N_{\rm s}},
 \qquad \Omega^{-1/3}\lesssim w\le1 .
\end{equation}

\begin{proof}[Proof of \eqref{wallscalar} and \eqref{apertureglobal}]
Write $f$ for the input in either dimension. For small $\alpha$ choose
a cutoff $C_\alpha$ in $D_r/(\Lambda\alpha)$ equal to one on the
indicated Fourier support.
Use $C_\alpha=1$ for $\alpha\approx1$ and take $\alpha=1$ in
dimension $n-1$. Partition $f$ by fixed cutoffs
$B=\beta(D_y/\Lambda)\psi(y)$ in right quantization.
Off $p=1$, elliptic division in \eqref{prodrem} gives
\[
 \|Bf\|_{H^1_\Lambda}^2\le\|Bf\|_2\,\|Bf\|_{H^2_\Lambda}
 \lesssim\Lambda^{-1}\|f\|_2\,\|f\|_P .
\]
By Sobolev and Bernstein in $r$, passing to $\|C_\alpha Bf\|_q$
costs $\Lambda^{3(n-1)/D}$ in dimension $n-1$ and
$\Lambda^{3n/D}\alpha^{3/D}$ in dimension $n$. These suffice by
\eqref{indices}.

Near $p=1$ we may take $t$ tangential for small $\alpha$ since
$C_\alpha$ restricts the normal frequency to $|\eta_r|\lesssim\alpha$.
Choose a cutoff $\chi$ to the $\eta_Y$ projection of $\supp\beta$
supported in the frequency patch. Then
\begin{equation}\label{outertests}
 \mathcal C=\chi(D_Y/\Lambda)C_\alpha,\qquad C_\alpha Bf=\mathcal C Bf .
\end{equation}
In dimension $n$, integration in the normal frequency contributes
the smaller of the cutoff width and the stationary phase scale.
For $t,t'$ in a fixed short interval $I$ with $T=|t-t'|\ge\Omega^{-1}$,
the kernel $K$ of
$\mathcal C U(t,t')\mathcal C^*$ satisfies
\begin{equation}\label{scalarpoint}
 |K|\lesssim (\Lambda/T)^{k/2}
 \begin{cases}
 1,&d_Y=k,\\
 \min\{\Lambda\alpha,(\Lambda/T)^{1/2}\},&d_Y=k+1 .
 \end{cases}
\end{equation}
Use \eqref{scalarphase} with an initial cutoff to $\supp\chi$.
By \eqref{scaleconseq} the remainder contributes at most
\[
 C_N\Omega^{-N}\|\mathcal C\|_{2\to\infty}^2
 \lesssim_N\Omega^{-N}\Lambda^{d_Y}.
\]
The kernel of the output multiplier is bounded in $L^1$. The
input multiplier acts at $\Lambda\theta$. After rescaling $\theta$ by
$(\Lambda T)^{-1/2}$, the phase Hessian is definite with bounded
derivatives by \eqref{phaseunits}--\eqref{rayhessian}.
For $\alpha\ge(\Lambda T)^{-1/2}$ change to the gradient in
\eqref{nonstat}. Otherwise fix $\theta_r$, apply this argument
in the remaining $k$ variables and integrate over length $O(\alpha)$.
Periodize as in \eqref{prodrem}. For $A=1$ use volume if $T<\Lambda^{-1}$.

For $t_0\in I$ we claim
\begin{equation}\label{freeshort}
 M_m^2=\|\mathcal C U(\cdot,t_0)\|_{L^2(\mathbb T^{d_Y})\to L^q(I\times\mathbb T^{d_Y})}^2
 \lesssim\begin{cases}
 \Lambda^{3k/D},&d_Y=k,\\
 \Lambda^{2\delta(q)}\alpha^{2/D},&d_Y=k+1 .
 \end{cases}
\end{equation}
By unitarity $M_m$ is independent of $t_0$. Interpolate
\eqref{scalarpoint} with the $L^2$ bound and use \eqref{blockgram}
with $D'=1$. For $d_Y=k$, $3k/D<2/q$ gives integrability at $T=0$.
For $d_Y=k+1$ split at $T=(\Lambda\alpha^2)^{-1}$. By \eqref{indices},
\[
 \|\sup_{Y,Y'}|K|^{6/D}\|_{L^{q/2}_T}
 \lesssim\Lambda^{3k/D}(\Lambda\alpha)^{6/D}(\Lambda\alpha^2)^{-2/D}
 =\Lambda^{2\delta(q)}\alpha^{2/D}.
\]
This proves \eqref{freeshort} for $a=0$. For $a>0$ it remains to
control the blocks of length $\Omega^{-1}$ in \eqref{blockgram}.

To transfer the bound to inhomogeneous solutions, average over
the initial time. For $G\in H^1(I')$ and $t\in I'=[a',a'+\rho]\subset I$,
integration by parts gives
\begin{equation}\label{timeaverage}
 G(t)=\int_{I'}\Big[\rho^{-1}G(b)
       +\Big(\frac{b-a'}{\rho}-\one_{b>t}\Big)G'(b)\Big]\,db .
\end{equation}
In \eqref{timeaverage} take $G(b)=|\mathcal C U(t,b)v(b)|^2$ at fixed
$Y$. Differentiation inside the square replaces $v$ by
$i(D_b-\Lambda m^w)v$. Minkowski in $L^{q/2}$, H\"older and the
definition of $M_m$ in \eqref{freeshort} give on $I'$
\begin{equation}\label{flowtransfer}
 \|\mathcal C v\|_q^2\lesssim M_m^2\|v\|_2
 \big(\rho^{-1}\|v\|_2+\|(D_t-\Lambda m^w)v\|_2\big).
\end{equation}
On the remaining blocks apply \eqref{flowtransfer} for $m_0$
to $v=U(\cdot,t_0)g$. By \eqref{localroot}, \eqref{ampnorm}
and unitarity,
\[
 \|\mathcal C v\|_q^2\lesssim M_{m_0}^2(1+\rho\Lambda a^2)\|g\|_2^2
 \lesssim M_{m_0}^2\|g\|_2^2
\]
since $\rho\le\Omega^{-1}$ and $a\le A$. This proves \eqref{freeshort}.
Finally take $v=Bf$ on $I$ of fixed length in \eqref{flowtransfer}.
By \eqref{firstsimple} and \eqref{outertests} we obtain
\eqref{wallscalar} and \eqref{apertureglobal}.
\end{proof}

\begin{proof}[Proof of \eqref{priceK}]
To use \eqref{apertureglobal}, undo only the normal dilation by $A$
in \eqref{boxvars}. Normalize $\|f\|_{w,N_{\rm s}}=1$ in
\eqref{tracebudget}. By \eqref{indices} and \eqref{sizes},
\begin{equation}\label{physical}
 \tilde r=Az,\quad g(y,\tilde r)=A^{-1/2}(\Theta f)(y,z),\quad
 D_{\tilde r}/\Lambda=A\mathfrak p,\quad \|g\|_q=S^{-3}\|\Theta f\|_q .
\end{equation}
Extend the smooth metric to a
fixed torus in $(y,\tilde r)$. Writing $P_{\tilde r}$ for its tangential
part, let $P=(D_{\tilde r}/\Lambda)^2+P_{\tilde r}$.
For $\tilde r'=Az$ in the collar,
\begin{equation}\label{tangphys}
 \begin{aligned}
 (P_{\tilde r'}-P_0)\Theta&=A^2\Theta W(z)+O(\Lambda^{-1}),\\
 \|(P_{\tilde r}-P_{\tilde r'})\Theta\|_{2\to2}&\lesssim A|\tilde r-\tilde r'|+|\tilde r-\tilde r'|^2 .
 \end{aligned}
\end{equation}
Indeed $bF_0=O(A)$ on $\supp\sigma_\Theta$ and $(\Lambda A)^{-1}\lesssim A$.
Apply \eqref{boxjets}, \eqref{smoothnormal}, \eqref{prodrem} and Taylor's
formula. By \eqref{graphmass}, \eqref{wallcomm} and \eqref{tracebudget},
\begin{equation}\label{physgraph}
 \|g\|_2\lesssim1,\qquad \|D_{\tilde r}g\|_2\lesssim\Lambda Aw,\qquad
 \|g\|_P\lesssim w^{-1}.
\end{equation}
For $Aw\ge1$ apply \eqref{apertureglobal} with $\alpha=1$.
Otherwise decompose $g$ into dyadic bands $g_L$ of $D_{\tilde r}/\Lambda$
for $Aw\le L\le1$, using low- and high-frequency cutoffs at $Aw$ and $1$,
respectively. By \eqref{tangphys} the first two absolute moments of the
kernels bound the commutator of each multiplier with $P$ on $g$ by
\[
 \frac{A}{\Lambda L}+\frac1{(\Lambda L)^2}
 \lesssim\frac1{\Lambda w},\qquad \Lambda(Aw)^2=\Omega w^2\gtrsim1 .
\]
Hence by \eqref{physgraph} and \eqref{apertureglobal} at $\alpha=L$,
\[
 \|g_L\|_2\lesssim Aw/L,\quad \|g_L\|_P\lesssim w^{-1},\quad
 \|g_L\|_q\lesssim\Lambda^{\delta(q)} S w^{-1/2+1/D}(Aw/L)^{1/2-1/D}.
\]
Sum in $L$ and use \eqref{physical}.
\end{proof}

\subsection{Proof of \Lemref{physprice}}

Normalize the sum in parentheses in \eqref{piecebound} to one.
By parity and \eqref{priceK} it suffices to extend $f|_{z\ge0}$
across zero with collar support and bounded $\|\cdot\|_{w,N_{\rm s}}$.

Let $\beta$ be smooth, zero below $c_0/4$ and one above $c_0/2$.
With $\chi_w$ from \eqref{lowtest}, let
\begin{equation}\label{collarcut}
 v=\chi_w f,\quad B=\beta(D_0/w^2),\quad
 g=(1-B^2)v,\qquad D_+=\max(D_0,c_0w^2/4).
\end{equation}
We retain $g$ and extend $Bv$ by solving a second-order ODE in $z$.
For $|z|\le c_1w^2$, Fourier inversion of $\beta'$ and Duhamel's
formula give, by \eqref{wallcomm} and \eqref{smoothnormal},
\begin{equation}\label{extcomm}
 \|[B,W(z)]\|_{2\to2}\lesssim w^{-2}\|[D_0,W(z)]\|_{2\to2}
 \lesssim\Omega^{-1}.
\end{equation}
Since $\Omega w^3\gtrsim1$, the product rule for $\mathfrak p^2$
and \eqref{tracebudget} give
\[
 \|Bv\|_{w,N}+\|g\|_{w,N}\lesssim1 .
\]

By \eqref{collarcut}, $g=\one_{(-\infty,c_0w^2/2]}(D_0)g$.
Outside the joint spectral window in \eqref{lowtest} this gives
$|\mathfrak p^2-D_0|\ge c_0w^2/2$. Hence
\[
 w^2\|g\|_2
 \lesssim w^2\|\mathsf P_w f\|_2+\|(\mathfrak p^2-D_0)g\|_2
 \le C_{c_1}/(\Omega w)+C c_1w^2\|g\|_2 .
\]
Absorb the last term. Since $W(z)-W(|z|)=O(w^2)$ on $\supp g$,
\eqref{smoothnormal} gives $\|g\|_{w,N_{\rm s}}\lesssim1$.

Continue $V=Bv$ from $z\ge0$ with matching Cauchy data by
\[
 (N_{\rm s}-D_+)V=0,\qquad -c_1w^2\le z<0 .
\]
By \eqref{wallop} and \eqref{collarcut}, $BD_+=BD_0$ and $D_+$
is bounded, so this is a linear ODE in $L^2_y$. For $|z|\le c_1w^2$,
$D_+-W(z)\ge c_0w^2/8$.
Differentiating the energy in $L^2_y$ gives
\[
 \mathscr H=\|\mathfrak p V\|_2^2+\la(D_+-W)V,V\ra,\qquad
 |\mathscr H'|\lesssim w^{-2}\mathscr H+
 (w\Omega)^2\|(N_{\rm s}-D_+)V\|_2^2 .
\]
Gronwall from $\mathscr H(c_1w^2)=0$ and the bound for $Bv$ yield
$\sup\mathscr H\lesssim1$. Integrating over $|z|\le c_1w^2$ gives
$\|V\|_2+w^{-1}\|\mathfrak p V\|_2\lesssim1$.
Use $g+\chi_w BV$ on $z<0$, extended by zero. Both traces match
by \eqref{collarcut}. Here $(N_{\rm s}-D_0)BV=[W,B]V$, so
\eqref{extcomm} and the product rule for $\chi_w$ bound
$\|\chi_w BV\|_{w,N_{\rm s}}$ on $z<0$. This proves \eqref{piecebound}.\qed

\section{Boundary localization and the case \texorpdfstring{$F_0<0$}{F0 < 0}}\label{budget}

Tangential and normal commutators give the mass bound in
\Lemref{masslem} and the estimate on negative boxes in
\Lemref{neglem}, respectively.

\subsection{Localization at low normal frequency}
Normalize $\|u\|_2=1$. Let $P,V_o$ be as in \eqref{refop} and
let $\lambda\xi$ be dual to $r$. We estimate the mass of $v_0$ for
$|r|+|\xi|+|F_0|\lesssim\Delta$. On the fixed tangential covector
patch truncate $V_o$ outside a larger patch modulo $O_N(\lambda^{-N})$
by \eqref{prodrem}.

Since $V_o$ is only Lipschitz in $r$, we work with kernels in $r,r'$
and symbols in the tangential variables. Let
$\lambda^{-1/2}\lesssim\rho\lesssim\delta\lesssim1$.
Suppose the kernel $B(r,r')$ satisfies for $i=0,1$
\begin{equation}\label{rkernel}
 \left|(\lambda\rho)^{-i}\partial_{r'}^i\sigma_{B(r,r')}\right|
 \lesssim_N\lambda\rho
 \Big(1+\lambda\rho|r-r'|+(|r|+|r'|+|F_0|)/\delta\Big)^{-N}
\end{equation}
also after applying $(\delta\partial_{y_o,\eta})^\alpha$ to the symbol. Then
\begin{equation}\label{vkernel}
 \|(\lambda\rho)^{-i}\partial_{r'}^i
 (V_o(r)B(r,r')-B(r,r')V_o(r'))\|_{2\to2}
 \lesssim_N\delta\la\lambda\rho(r-r')\ra^{-N}.
\end{equation}
Split the kernel as
\[
 [V_o(r),B(r,r')]+B(r,r')\big(V_o(r)-V_o(r')\big).
\]
After division by $\lambda\rho$, \eqref{ampnorm} and \eqref{prodrem}
bound the first term by $O(|r|/(\lambda\delta))$ and $BF_0^w$ by
$O(\delta+(\lambda\delta)^{-1})$, retaining the decay in $r-r'$.
Thus the second term costs $O(\delta|r-r'|)$ by \eqref{refop} and
\eqref{rkernel}. A weak derivative on $V_o(r')$ removes $|r-r'|$.

Let $X=S H_{p_\partial}$. Use $\mathcal W$ in \eqref{windowiso} with
the Gaussian window of \eqref{wick}, $\omega=\lambda$ and $m=n$.
For compactly supported $a=a(y_o,r,\eta,\xi)$ we claim
\begin{equation}\label{escape}
 |\partial^\alpha a|\lesssim_\alpha
 (\Delta+|r|+|\xi|+|F_0|)^{-|\alpha|}
 \quad\Longrightarrow\quad
 |\la\mathcal W^*(Xa)\mathcal Wv_0,v_0\ra|\lesssim1 .
\end{equation}
Use a smooth dyadic partition
\begin{equation}\label{shellsize}
 a=\sum_\delta a_\delta,\qquad
 \Delta^2+r^2+\xi^2+F_0^2\approx\delta^2
 \ \text{on }\supp a_\delta,\qquad B=\mathcal W^*a_\delta\mathcal W.
\end{equation}
By \eqref{sizes}, $\lambda\Delta^2=\Omega/b^3\gtrsim1$.
Thus \eqref{wick}, \eqref{prodrem} and \eqref{shellsize} give
\[
 i\lambda[P_\partial+(D_r/\lambda)^2,B]
 =\mathcal W^*(H_{p_\partial}a_\delta)\mathcal W+O(1).
\]
Indeed $\xi\partial_r a_\delta=O(1)$. The product error is
$O((\lambda\delta^2)^{-1})$ and commuting $H_{p_\partial}$ with
Gaussian convolution in \eqref{wick} costs $O(\lambda^{-1/2}/\delta)$.

By \eqref{wick}, integration by parts in $\xi$ gives \eqref{rkernel}
with $\rho=\delta$. Thus \eqref{vkernel} and Schur's test give
$\|[V_o,B]\|_{2\to2}\lesssim\lambda^{-1}$. Pair with $v_0$ by
\eqref{localeq} and sum with weight $S$ to get \eqref{escape},
since $\Delta\ge S^D$ and $S\log(2+1/\Delta)\lesssim1$.

Let $K_+$ have tangential left symbol $\sigma_{K_+}$ supported in
$G_b\approx A$, $|F_0|\lesssim\Delta$, with bounded derivatives at
scale $\Delta$. For fixed compactly supported cutoffs $e_r,e_\xi$ equal to one near zero we claim
\begin{equation}\label{residence}
 E_r=e_r(r/\Delta),\quad E_\xi=e_\xi(D_r/(\lambda\Delta)),\qquad
 \|E_r E_\xi K_+v_0\|_2^2\lesssim b/S .
\end{equation}
If $A\lesssim b^D$, this follows from \eqref{ampnorm}.
Otherwise let
\[
 \sigma=e_r(r/\Delta)e_\xi(\xi/\Delta)\sigma_{K_+}.
\]
At each point of $\supp\sigma$, \eqref{sizes} gives
$b^{i+1}|F_i|\approx A$ for some $1\le i\le D-2$. To exploit this derivative,
let $Z_j=S^jF_j$, so $XZ_j=Z_{j+1}$ by \eqref{jets}.
For $1\le i\le D-2$ and $0\le j\le D-2$ define $R_j>0$, $u_j$ and $a_i$ by
\begin{equation}\label{escdenom}
 \begin{aligned}
 R_j^2&=r^2+\xi^2+\Delta^2(S/b)^{2i-2}+\sum_{a=0}^j Z_a^2,\\
 u_j&=Z_j/R_j,\qquad a_i=\sum_{j=i-1}^{D-3}u_ju_{j+1}.
 \end{aligned}
\end{equation}
By \eqref{sizes}, \eqref{scaleconseq} and \eqref{escdenom},
\[
 Xu_j=(1-u_j^2)Z_{j+1}/R_j+O(1),\qquad
 |Xu_{D-2}|\lesssim1+S^{D-1}/\Delta\lesssim1 .
\]
Using $t^2/\sqrt{1+t^2}\ge |t|-1$ at $t=Z_{j+1}/R_j$ and summing
in $j$ gives
\[
 X(u_ju_{j+1})\ge |Xu_j|-|Xu_{j+1}|-C,\qquad
 Xa_i\ge |Xu_{i-1}|-C .
\]
On $\supp\sigma$ choose $i$ with $b^{i+1}|F_i|\approx A$.
The term $\Delta^2(S/b)^{2i-2}$ in \eqref{escdenom} ensures
\[
 |Z_i|\approx(S/b)R_{i-1},\qquad R_{i-1}\approx\Delta(S/b)^{i-1},
 \qquad 1-u_{i-1}^2\gtrsim1 .
\]
For a fixed nonnegative $\chi_*\in C_c^\infty$ equal to one near
$\supp\sigma$, we obtain
\[
 a=\chi_*\sum_{i=1}^{D-2}a_i,\qquad Xa\ge c(S/b)|\sigma|^2-C .
\]
Since $R_j\gtrsim\Delta+|r|+|\xi|+|F_0|$, apply \eqref{escape}
and positivity in \eqref{wick}. This proves \eqref{residence} since
\eqref{prodrem} and the second moment of the Gaussian in \eqref{wick} give
\[
 \|\mathcal W^*(|\sigma|^2)\mathcal W-(E_rE_\xi K_+)^*E_rE_\xi K_+\|_{2\to2}
 \lesssim (\lambda\Delta^2)^{-1}=b^3/\Omega\lesssim b/S .
\]

\subsection{Proof of \Lemref{masslem}}
We transfer \eqref{residence} to scales $bA$ in $r$ and $A$ in $\xi$.
In \eqref{boxvars} write $\mathbf K=(\omega_i K)_i$ and let
\begin{equation}\label{boxkernels}
 U=\chi_\perp(z)\psi_\perp(\mathfrak p),\qquad
 T=(\mathbf K U,\mathfrak p\mathbf K U,\Lambda[P,\mathbf K U]).
\end{equation}
To insert $E_rE_\xi$ on the right we prove
\begin{equation}\label{boxright}
 \|T\|_{2\to2}+\|Tz\|_{2\to2}+\|T\mathfrak p\|_{2\to2}\lesssim1 .
\end{equation}
Bounded overlap and $\Delta\lesssim b$ give \eqref{testflow} for
$\mathbf K$ in $\ell^2$. Hence by \eqref{prodrem},
\[
 \|[P_\partial,\mathbf K]\|_{2\to2}
 \lesssim\Lambda^{-1}+(\lambda\Delta)^{-2}\lesssim\Lambda^{-1}.
\]
In $z$ the kernels of $U,\mathfrak p U,\Omega[\mathfrak p^2,U]$
have Schwartz decay at scale $\Omega^{-1}$ and compact output
support. This proves \eqref{boxright} except for the $V_o$ term.
In the original variables $\mathbf K U$ satisfies \eqref{rkernel}
with $\rho=A$, $\delta=\Delta$ since $|r|\lesssim bA$. By
\eqref{boxvars}, $\lambda A(r-r')=\Omega(z-z')$.
Thus \eqref{vkernel} and Schur's test bound $[V_o,\mathbf K U]$
with either right factor by $O(\Delta/(\lambda A))=O(\Lambda^{-1})$.

Insert a tangential cutoff $K_+$ to $\supp\sigma_K$ on the right
modulo $O_j(\Omega^{-j})$ by \eqref{prodrem} and \eqref{scaleconseq}.
Since $1-E_rE_\xi=(1-E_\xi)+(1-E_r)E_\xi$,
\eqref{boxvars}, \eqref{residence} and \eqref{boxright} give
\[
 \|T(1-E_rE_\xi)\|_{2\to2}
 \lesssim\|(1-E_\xi)/\mathfrak p\|_{2\to2}+\|(1-E_r)/z\|_{2\to2}\lesssim b+b^2 .
\]
Since $b\lesssim\sqrt{b/S}$ by \eqref{scaleconseq}, it follows that
$\|Tv_0\|_2\lesssim\sqrt{b/S}$. Apply \eqref{localeq} in
\eqref{boxfield} using \eqref{boxkernels} and $\Lambda=b\lambda$ to get
\[
 \sum_i\big(\|f_i\|_2^2+\|\mathfrak p f_i\|_2^2+
 \Lambda^2\|(P-1)f_i\|_2^2\big)
 \lesssim\|Tv_0\|_2^2+b^2\lesssim b/S .
\]
On the enlarged support of $\omega_i\sigma_K$, the symbols of $P-1$
and $A^2(N_i-D_0)$ agree by \eqref{boxvars}--\eqref{signednormal} and
\eqref{refop}. Since $\sigma_{\Theta_i}=1$ there, separation of supports in
\eqref{prodrem} gives
\[
 \|[P-1-A^2(N_i-D_0)]f_i\|_2
 +\|(1-\Theta_i)f_i\|_{H^1_{y,z}}\lesssim_j\Omega^{-j}.
\]
Increasing $j$ absorbs the $O(b^{1-n})$ cubes and powers of
$\Lambda$ by \eqref{scaleconseq}. Thus \eqref{unitgraph} and
$\Lambda A^2=\Omega$ give \eqref{bandbudget} by Sobolev embedding,
since $3n/D<1$ by \eqref{indices}.\qed

\subsection{Proof of \Lemref{neglem}}
Normalize $\|f\|_{1,N}\le1$. Let $w_0$ be the first dyadic number
above $C_0\Omega^{-1/3}$, with $C_*\gg C_0^3\gg1$ in \eqref{jet}.
To offset the loss $w^{-1/2+1/D}$ in \eqref{piecebound} we prove
\begin{equation}\label{negmass}
 R_w=(1+i\mathfrak p/w)^{-1},\qquad
 \sum_{w_0\le w\le1}w^{-1+1/D}\|R_w f\|_2^2\lesssim1 ,
\end{equation}
where the sum is dyadic.
Let $V(z)=W(|z|)$ from \eqref{smoothnormal} and
$a=\tanh(\delta\Omega^{2/3}z)$ with $0<\delta\ll1$. By \eqref{wallpositive},
$-aV'\approx|a|$, so
\begin{equation}\label{negslope}
 -aV'/D-\Omega^{-2}a'''/2
 =-aV'/D+\delta^3(1-a^2)(1-3a^2)\gtrsim\delta^3 .
\end{equation}
Use the second term for $|a|\le1/3$ and the first elsewhere.

For $w\in[w_0,1]$ let $\sigma=1/(\Omega w)$, $R=R_w$, $g=Rf$ and
\begin{equation}\label{negtest}
 iB=\tfrac12(R^*a-aR)=\sigma R^*(a\partial_z+a'/2)R .
\end{equation}
This self-adjoint contraction $B$ commutes with $D_0$ and preserves
$\Dom\mathfrak p^2\cap\Dom D_0\cap\Dom z$ since $[z,R]=\sigma R^2$.
By \eqref{unitgraph}, \eqref{negtest} and integration by parts,
\begin{equation}\label{negpair}
 \begin{aligned}
 Cw\ge \la i[N,B]f,f\ra/\sigma
 &=2\Omega^{-2}\!\int a'\|\partial_z g\|_{L^2_y}^2\,dz-\tfrac12\Omega^{-2}\la a'''g,g\ra\\
 &\quad-\operatorname{Re}\la (R^*)^{-1}aRV'g,g\ra .
 \end{aligned}
\end{equation}
Here $[h,R]=\sigma Rh'R$ for Lipschitz multipliers $h=h(z)$. Since $a(0)=0$,
$a$ and $aV'$ are Lipschitz with constants $O(\delta\Omega^{2/3})$
by \eqref{wallpositive}. Hence
\[
 (R^*)^{-1}aRV'=a(2R-1)V'-\sigma a'RV'
                 =aV'(2R-1)+O(\delta/C_0)
\]
by commuting $R$ past $a$ and $aV'$. Let $M(w)=\la-aV'g,g\ra$.
Since $w\partial_w g=(1-R)g$, the last term in \eqref{negpair}
equals $(1-w\partial_w)M+O(\delta/C_0)\|g\|_2^2$.
By \eqref{negslope} and \eqref{negpair}, for $C_0\gg\delta^{-2}$,
\[
 c\delta^3 w^{-2+1/D}\|R_w f\|_2^2
 \le Cw^{-1+1/D}+\partial_w(w^{-1+1/D}M).
\]
Integrate from $w_0$ to $1$. Since $M\ge0$ and $M(1)\lesssim1$,
the integral on the left is bounded. By Plancherel
$\|R_w f\|_2$ increases with $w$, so each interval $[w,2w]$ controls
the term at $w$ in \eqref{negmass}. Use $\|f\|_2\le1$ for $w=1$.

Let $f=\sum_{w_0\le w\le1}B_w f$ with smooth even multipliers supported in
$|\mathfrak p|\lesssim w_0$ for $w=w_0$, $|\mathfrak p|\approx w$
for $w_0<w<1$ and $|\mathfrak p|\gtrsim1$ for $w=1$.
Choose an even cutoff $\chi_f$ to $\supp f$ supported in $\{\chi_{\rm col}=1\}$.
With $\mathsf P_w$ from \eqref{lowtest} we claim
\begin{equation}\label{negband}
 \|\chi_f B_w f\|_{w,N}+\Omega w^3\|\mathsf P_w\chi_f B_w f\|_2
 \lesssim \|R_w f\|_2+w .
\end{equation}
For $w<1$ the multiplier $B_w R_w^{-1}$ has a smooth compactly supported
symbol in $\mathfrak p/w$. The first absolute moment of its kernel and
\eqref{wallpositive} give
\[
 [N,B_w]R_w^{-1}=[N,B_w R_w^{-1}]+B_w[R_w^{-1},N]=O((\Omega w)^{-1}).
\]
At $w=1$ write $B_1$ as one minus a low-frequency cutoff.
The product rule in \eqref{tracebudget} now controls the first term
of \eqref{negband}. For the second use $\Omega w_0^3\approx1$ at
$w_0$. For $w>w_0$ insert a Fourier cutoff to
$|\mathfrak p|\le\sqrt{c_0}w$ annihilating $B_w$. By the first absolute
moment of its kernel, commuting it through $\chi_w\chi_f$ in
\eqref{lowtest} costs $O((\Omega w^3)^{-1})$. This proves \eqref{negband}.
Apply \eqref{piecebound} of \Lemref{physprice} to $\chi_f B_w f$ and
sum by \eqref{negband}, Cauchy--Schwarz and \eqref{negmass} to obtain
\[
 \Lambda^{-\delta(q)}S^{-4}\|\Theta f\|_q
 \lesssim\sum_w w^{-1/2+1/D}(\|R_w f\|_2+w)
 \lesssim\Big(\sum_w w^{1/D}\Big)^{1/2}\lesssim1 .
\]
This proves \eqref{overview} on negative boxes.\qed

\section{Proof of Proposition~\ref{bandprop}}\label{normal}

We reduce \eqref{bandbound} to two Fourier integral estimates by
expanding in Airy modes and propagating their coefficients.

\subsection{Rescaling a normal energy band}

Fix a positive box, a band in \eqref{bandsplit} and $f$ as in
\Propref{bandprop}. Normalize $\|f\|_{1,N}\le1$.
By \eqref{wallpositive} the potential grows linearly for $z\ge0$.
At energy $l^2$ the position and momentum scales are $l^2$ and $l$.
Use parity to restrict to $z\ge0$ and let $x=z/l^2$. Define
\begin{equation}\label{measurement}
 \mathsf B=D_0/l^2,\qquad f_l(y,x)=\sqrt2\,l f(y,l^2x),\qquad
 v_l=\theta_l(\mathsf B)f_l .
\end{equation}
By \eqref{indices} this dilation preserves the $L^2$ norm and gives
\begin{equation}\label{banddilation}
 \|\Theta v_l\|_{L^q(x>0)}
 =2^{1/2-1/q}l^{6/D}\|\Theta\theta_l(D_0/l^2)f\|_q .
\end{equation}
By \eqref{sizes} and \eqref{banddilation} the relevant scales are
\begin{equation}\label{units}
 \begin{gathered}
 a=Al,\qquad J=\Omega l^3,\qquad \nu=J^{-1}D_x,\qquad
 \Lambda a^2=J/l,\\
 \mathsf S_l=\Lambda^{\delta(q)} S^4 l^{6/D}=\Lambda^{3k/(2D)}J^{2/D}.
 \end{gathered}
\end{equation}
Here $J\gtrsim1$ and $l/J\lesssim\Omega^{-1/3}$ by \eqref{bandsplit}.
By \eqref{signednormal} and \eqref{measurement}, $\mathfrak p=l\nu$
and $(N-D_0)/l^2$ becomes
\begin{equation}\label{normalops}
 Q=\mathsf T-\mathsf B,\qquad \mathsf T=\nu^2+xC(l^2x),\qquad \Dom Q=\Dom\mathsf T\cap\Dom\mathsf B .
\end{equation}
Impose the given boundary condition and $\nu^2g,xg\in L^2$ on
$\Dom\mathsf T$. By \eqref{wallpositive}, testing $\mathsf Tg$
against $g$ and $xg$ with a cutoff at infinity gives
\[
 \|\nu g\|_2^2\le\|\mathsf T g\|_2\|g\|_2,\qquad
 c\|xg\|_2^2\le\|\mathsf T g\|_2\|xg\|_2+J^{-1}\|\nu g\|_2\|g\|_2 .
\]
Thus
\begin{equation}\label{ngraph}
 \|\nu^2g\|_2+\|xg\|_2\lesssim\|\mathsf T g\|_2+\|g\|_2 .
\end{equation}

The commutator of $Q$ with $\theta_l(\mathsf B)$ contains $x$.
To use \eqref{ngraph}, first regularize in $\mathsf B$.
For $s\in\R$ let
\begin{equation}\label{bandinput}
 g_s=e^{is\mathsf B}(\mathsf B+i)^{-1}f_l,\qquad
 \beta(v)=(v+i)\theta_l(v),\qquad v_l=\beta(\mathsf B)g_0 .
\end{equation}
By \eqref{unitgraph}, \eqref{wallcomm} and \eqref{units}--\eqref{normalops},
\[
 \|Qf_l\|_2+\|[\mathsf B,C(l^2x)]\|_{2\to2}\lesssim l/J,\qquad
 Qg_0=(\mathsf B+i)^{-1}\big(Qf_l+[\mathsf B,C(l^2x)]xg_0\big).
\]
Since $\|\mathsf B g_0\|_2\le1$ and $l/J\ll1$, \eqref{ngraph}
absorbs $(l/J)\|xg_0\|_2$. Commuting $Q$ past $e^{is\mathsf B}$
costs $O(|s|l/J)$ by Duhamel since $x$ commutes with $\mathsf B$.
Integration against $\widehat\beta$ in \eqref{profile} now gives
\begin{equation}\label{banddata}
 \begin{gathered}
 \|xg_s\|_2+\|\nu g_s\|_2+(J/l)\|Qg_s\|_2\lesssim1+|s|,\\
 \|v_l\|_2+\|\mathsf Bv_l\|_2+(J/l)\|Qv_l\|_2\lesssim1 .
 \end{gathered}
\end{equation}

\subsection{Airy modes and the phase equation}

Freeze the coefficient of the linear term in \eqref{normalops}
at $Z=(y,\eta)$.
Let $\mathsf H_F=\nu^2+xF(Z)$ and $c=c(Z)=F(Z)^{1/3}$. Write
$\mathsf H_1=\nu^2+x$. Order the normalized
eigenpairs $(L_j,u_j^1)$ of $\mathsf H_1$ on $x>0$ by increasing energy.
With either boundary condition, compactness of the form embedding
and dilation give
\begin{equation}\label{airydilate}
 u_j^F(x)=c^{1/2}u_j^1(cx),\qquad \mathsf H_Fu_j^F=c^2L_j u_j^F,\qquad
 \sum_j u_j^F\la\cdot,u_j^F\ra=I .
\end{equation}
For Poisson summation we use a smooth quantization condition for $L_j$.
Let $\Ai,\mathrm{Bi}$ be the standard Airy functions.
Let $\vartheta(t)$ be a continuous argument of
$\mathrm{Bi}(-t)+i\Ai(-t)$ for Dirichlet or
$\mathrm{Bi}'(-t)+i\Ai'(-t)$ for Neumann, and let
\begin{equation}\label{airargument}
 I_J(L)=\frac{\vartheta(J^{2/3}L)}{\pi J},\qquad
 I_0(L)=\frac{2L^{3/2}}{3\pi}.
\end{equation}
By the Wronskian \cite[(9.2.7)]{Ai}, $\vartheta'(t)>0$ for $t>0$.
The boundary equation $\sin\vartheta(J^{2/3}L)=0$ and \eqref{airargument}
give on compact positive intervals, for each fixed $m\ge0$,
\begin{equation}\label{airmesh}
 L\in\{L_j\}\iff JI_J(L)\in\Z,\qquad
 I_J=I_0+O_{C^m}(J^{-1}),\qquad L_{j+1}-L_j\approx J^{-1}.
\end{equation}
For the expansion use \cite[(9.8.22)--(9.8.23)]{Ai}, interpolating
a sufficiently long remainder with its polynomial $C^{2m}$ bound
from the equation and \cite[(9.7.9)--(9.7.12)]{Ai}.
At $t_j=J^{2/3}L_j$ the Wronskian gives
\[
 J^{1/3}I_J'(L_j)=\Ai'(-t_j)^2+t_j\Ai(-t_j)^2
                 =\int_{-t_j}^\infty\Ai(t)^2\,dt .
\]
By \eqref{airydilate} and \cite[(9.5.1)]{Ai} we may take
\begin{equation}\label{column}
 \begin{gathered}
 \Phi_0(Z,x,\zeta,L)=(cx-L)\zeta+\zeta^3/3,\qquad c_j=(2\pi\sqrt{I_J'(L_j)})^{-1},\\
 u_j^F(x)=\sqrt{Jc}\,c_j\int_\R e^{iJ\Phi_0(Z,x,\zeta,L_j)}\,d\zeta .
 \end{gathered}
\end{equation}

By \eqref{bandsplit} and \eqref{bandinput}, $\beta(c^2L_j)\ne0$
implies $L_j\approx1$. Indeed $c\approx1$, and in the lowest band
$L_1\approx J^{-2/3}\approx1$ by \eqref{units} and dilation.
Choose a real $\psi\in C_c^\infty((0,\infty))$ such that
\begin{equation}\label{bandcover}
 \psi^2(\mathsf H_F/c^2)\beta(\mathsf H_F)=\beta(\mathsf H_F).
\end{equation}
Retain $L_j\in\supp\psi$. On the charts $y=(t,Y)$ of \eqref{localroot}
with $\partial_{\eta_t}p_0\ne0$, take fixed real cutoffs $K_\alpha$
with $\kappa=\sum_\alpha K_\alpha^2=1$ near $p_0=1$.

By \eqref{wallop} and \eqref{units}, $a^2Q=P_0-1+a^2\mathsf T$.
Replacing $\mathsf T$ by the frozen eigenvalues in \eqref{airydilate}
gives
\begin{equation}\label{diageq}
 \mathbf D_j=P_0-1+a^2L_j(F^{2/3})^w,\qquad
 \mathbf D=\diag_{\alpha,j}\mathbf D_j .
\end{equation}

On $\ell^2_{\alpha,j}L^2_y$ take $\Dom\mathbf D=\ell^2_{\alpha,j}H^2_y$.
On each chart we modify \eqref{column} to account for the variation
of $c$ along $\fl$. Both branches must have the same phase shift
$l b_\partial(Z,L)$ at $x=0$ to preserve the boundary condition.
We seek a real phase $\Phi=\Phi(Z,x,\zeta,L)$ satisfying
\begin{align}
 \Phi&=\Phi_0+l(S_1+b_\partial)+O(l^2),\qquad
 S_1=-x^2\fl\log c/4,\label{ans}\\
 \Phi|_{x=0}&=\zeta^3/3-L\zeta+l b_\partial(Z,L),\qquad b_\partial=O(1).
 \label{wallphase}
\end{align}
Bounds include \eqref{retainwords} and $\partial_{x,\zeta,L}$
derivatives on convex enlargements of the supports. The error in
\eqref{ans} vanishes near $(x,\zeta)=(0,0)$.

Choose $J_0$ above the range of $J$ in the lowest band and large
enough that $I'_J,I''_J\approx1$ on $\supp\psi$ for $J>J_0$
by \eqref{airargument}--\eqref{airmesh}.
For $J\le J_0$ take $b_\partial=0$ and
$\Phi=\Phi_0+lS_1$. For $J>J_0$ the factor $e^{iJ\Phi}$ in the
left symbol shifts the output covector and input position in the
composition with $Q$ and $a^{-2}\mathbf D$, respectively.
For $x<0$ use the smooth potential $l^{-2}W(l^2x)$
from \eqref{smoothnormal}. By \eqref{normalops} and \eqref{diageq}
the difference of the principal terms is $\mathscr E$, where
\begin{equation}\label{realeq}
 \begin{aligned}
 \delta&=J/\Lambda=A^2l^3,\qquad
 Z_+=(y,\eta+\delta\Phi_y),\quad Z_-=(y+\delta\Phi_\eta,\eta),\\
 \mathscr E&=\Phi_x^2+\frac{p_0(Z_+)-p_0(Z_-)}{a^2}
 +xF(Z_+)+l^2x^2G(Z_+,Al^2x)-Lc(Z_-)^2 .
 \end{aligned}
\end{equation}
We cancel $\mathscr E$ on $\Phi_\zeta=0$ since a factor $\Phi_\zeta$
gives $J^{-1}$ by integration by parts. The shifts are $O(Al^3)$
by \eqref{retainwords}, so the quotient in \eqref{realeq} is
$l\fl\Phi+O(l^4)$. For $\Phi_0$ the terms of order one give
$c^2\partial_\zeta\Phi_0$. The linear term vanishes since
$2c(S_1)_x=-x\fl c$ by \eqref{ans}.

In coordinates $(s_*,Z')$ with $\fl=\partial_{s_*}$ let
\begin{equation}\label{flowtime}
 w=cx+\zeta^2,\quad \omega=\zeta/\sqrt w,\quad
 Z_*=\Big(L^{-1/2}\int_0^{s_*}c^2(r,Z')\,dr,Z'/A\Big).
\end{equation}
In $(x,\zeta)$ the Hamilton vector field $H_w$ of \eqref{jets}
satisfies
\[
 cH_w=2c\zeta\partial_x-c^2\partial_\zeta,\qquad
 cH_w\omega=-c^2/\sqrt w .
\]
Thus $w$ is constant and $\omega$ decreases from $1$ to $-1$
between successive intersections with $x=0$.
Write $\tau$ for the first coordinate of $Z_*$. Near $w=L$ seek
a function $S_2$ with
\[
 \Phi=\Phi_0+l(S_1+S_2(Z_*,\omega,L)),\qquad
 \xi=\nabla_{Z_*}S_2,\quad \xi_0=l^{-1}\partial_\omega S_2 .
\]
Let $\xi_1=\partial_\tau S_2$. Since $\fl\tau=c^2/\sqrt L$
by \eqref{flowtime}, \eqref{realeq} gives
\begin{equation}\label{arceq}
 \begin{aligned}
 \Phi_\zeta&=w-L+l^2\xi_0\omega_\zeta,\\
 l^{-2}(\mathscr E-c^2\Phi_\zeta)
 &=c^2\Big(\frac{\xi_1}{\sqrt L}-\frac{\xi_0}{\sqrt w}\Big)
    +(S_1)_x^2+\fl S_1+x^2G(Z,0)+O(l).
 \end{aligned}
\end{equation}
The bounds include derivatives for bounded $\xi,\xi_0$.
At $l=0,w=L$ the Jacobian determinant in $(w,\xi_0)$ is $-c^2/\sqrt L$.
Since $L$ ranges over a compact positive interval, the implicit
function theorem gives a common zero for $|\omega|\le1+\epsilon$
with fixed $0<\epsilon<1$,
\[
 w=L+O(l^2),\qquad \xi_0=\mathfrak g(Z_*,\omega,L,\xi),\qquad
 \nabla_\xi\mathfrak g=\mathbf e_1+O(l).
\]
The common phase shift at $x=0$ in \eqref{wallphase} requires
\begin{equation}\label{cylinderhj}
 \partial_\omega S_2=l\mathfrak g(Z_*,\omega,L,\nabla_{Z_*}S_2),\qquad
 S_2(Z_*,-1,L)=S_2(Z_*,1,L).
\end{equation}
To match the endpoints, cut off $\mathfrak g-\xi_1$ outside an
enlargement of the chart in a fixed $\tau$ strip. Repeat the
equation on $[-1,1]$ with period two, matching values at the junctions.
Start with zero data at $\omega=-1-2M_0$, where
$M_0$ is an integer and $M_0l\approx1$ exceeds the strip width. By \eqref{arceq} the
characteristics of \eqref{cylinderhj} satisfy
\[
 \dot Z_*=-l\mathfrak g_\xi=-l\mathbf e_1+O(l^2),\qquad
 \dot\xi=l\mathfrak g_{Z_*},\qquad
 \dot S_2=l(\mathfrak g-\xi\cdot\mathfrak g_\xi).
\]
For $|\xi|\le B$ the last two right-hand sides are $O(l)+O_B(l^2)$, so choosing
$B$ large and then $l$ small gives $|\xi|<B$ up to $\omega=1$.
Gronwall's inequality bounds all derivatives with respect to the initial
position and $L$. Thus the position map is a translation plus $O(l)$
in $C^1$ and remains invertible. Since $\dot\tau\le-l/2$, each
backward ray from the chart exits the strip as $\omega$ decreases
by at most $2M_0$. There $\partial_\omega S_2=l\partial_\tau S_2$ with
zero incoming data. The extra period therefore contributes zero,
giving \eqref{cylinderhj}.

To treat $x<0$, continue $S_2$ from each trace at $\omega=\pm1$
to $\pm(1+\epsilon)$ by the first equation of \eqref{cylinderhj}
with the original smooth $\mathfrak g$ on that branch.
The same characteristic bounds give position maps
$\mathrm{Id}+O_{C^1}(l)$ on these fixed intervals. Uniqueness gives
smooth matching at each endpoint. Integrating \eqref{cylinderhj}
from the corresponding endpoint gives $S_2-b_\partial=O(l)$ with
derivatives, where $b_\partial=S_2(Z_*,-1,L)$.

Choose a cutoff $\iota$ equal to one near $w=L$ and supported where
\eqref{arceq} holds and $w>L/2$. For $x\ge-2c'$ with $c'>0$ sufficiently small,
\eqref{flowtime} gives on $\supp\iota$
\[
 \omega^2=1-cx/w\le1+4cc'/L<(1+\epsilon)^2 .
\]
On this enlarged patch let
\begin{equation}\label{arcphase}
 \Phi=\Phi_0+l(S_1+b_\partial)+l\iota(S_2-b_\partial).
\end{equation}
This gives \eqref{ans}--\eqref{wallphase}. Since
$\Phi_\zeta=w-L+O(l^2)$, all its zeros lie where $\iota=1$.
At fixed $(Z_*,\omega,L)$, \eqref{cylinderhj} fixes $\xi_0$.
As $\omega_\zeta=(1-\omega^2)/\sqrt w$, \eqref{arceq} gives
$\partial_w\Phi_\zeta=1+O(l^2)$ there. Thus each zero is the
common zero above. The cancellation in \eqref{arceq} gives
$\mathscr E-c^2\Phi_\zeta=O(l^2)$ throughout. Division in $x$ near
the zeros, where $\Phi_{\zeta x}=c+O(l^2)$, and direct division
elsewhere give
\begin{equation}\label{airydivision}
                    \mathscr E=(c^2+O(l^2))\Phi_\zeta .
\end{equation}

For Dirichlet data let $\mathfrak b=1$. For Neumann data compensate
for the derivative at $x=0$ by taking $\mathfrak b$ independent of $x$,
\begin{equation}\label{traceidentity}
 \mathfrak b=\frac{c\zeta}{\Phi_x(Z,0,\zeta,L)}=1+O(l^2),\qquad
 \partial_x(e^{iJ\Phi}\mathfrak b)|_{x=0}
 =e^{iJl b_\partial}\partial_x(e^{iJ\Phi_0})|_{x=0}.
\end{equation}
The quotient extends as one near $\zeta=0$ by \eqref{ans}.

\subsection{Reconstruction and diagonalization}

For $J>J_0$ let $\chi=\chi_x\chi_\zeta$ with compactly supported
cutoffs to $[0,1+\max(L/c)]$ and $|\zeta|\le1+\max\sqrt L$,
respectively, taking both maxima over $\supp K_\alpha\times\supp\psi$.
Take $\supp\chi_x\subset[-c',\infty)$
with $c'$ as in the construction of \eqref{arcphase}. For $J\le J_0$ let $\chi=0$.
Define $\mathcal U_{\rm c}$ from
$\ell^2_{\alpha,j}L^2_y$ to $L^2_{y,x}$ on the line
by the left symbols of its columns at frequency $\Lambda$,
\begin{equation}\label{phase}
 \mathfrak a=K_\alpha\psi(L)c^{1/2}\chi\mathfrak b,\qquad
 U_{\alpha j}=\sqrt J\,c_j\int [e^{iJ\Phi}\mathfrak a]_{L=L_j}\,d\zeta .
\end{equation}
Truncation changes the trace. To restore it on $x\ge0$, let
$U^0_{\alpha j}$ use $(\Phi_0,1)$ instead of $(\Phi,\mathfrak b)$ in
\eqref{phase} and add to $U_{\alpha j}$ the symbol
\begin{equation}\label{restore}
 C_{\alpha j}=\chi_*(l^2x)e^{iJl b_\partial(Z,L_j)}C^0_{\alpha j},\qquad
 C^0_{\alpha j}=K_\alpha\psi(L_j)u_j^F-U^0_{\alpha j},
\end{equation}
where $\chi_*$ is a smooth cutoff equal to one near zero and supported
in the collar specified after \eqref{unitgraph}.
Let $\mathcal U$ have columns $U_{\alpha j}+C_{\alpha j}$ on $x>0$.
By \eqref{wallphase} and \eqref{traceidentity} its columns satisfy the boundary condition.
With $\partial_x$ and \eqref{retainwords} derivatives,
\begin{equation}\label{frozentail}
 |C^0_{\alpha j}|+l^{-1}|C_{\alpha j}-C^0_{\alpha j}|
 \lesssim_N J^{-N}\la x\ra^{-N}.
\end{equation}
Use \cite[(9.7.5)--(9.7.6)]{Ai} for $x\ge1+L_j/c$, beyond the
turning point. Where $\chi_\zeta\ne1$, integrate by parts in
\eqref{column} using $|\partial_\zeta\Phi_0|\gtrsim1+x+\zeta^2$.
The multiplier in \eqref{restore}
differs from one by $O(l(1+J+x)^C)$ with fixed derivatives.

We need only a coefficient vector bounded in the graph norm of \eqref{diageq}
and an $L^q$ error summable over \eqref{bandsplit}.

\begin{lemma}\label{rowmass}
For $v_l$ in \eqref{measurement} there exists $\mathbf z\in\Dom\mathbf D$
such that
\begin{align}
 \|\mathbf z\|_2+\Lambda\|\mathbf D\mathbf z\|_2&\lesssim1,\label{inversegraph}\\
 \|\Theta v_l\|_q&\lesssim\|\Theta\mathcal U_{\rm c}\mathbf z\|_q+
                        \mathsf S_l(l^{1/D}+J^{-1}).\label{reconstructed}
\end{align}
\end{lemma}

Let
\begin{equation}\label{airycoeff}
 \mathbf z=\mathcal U^*v_l,\qquad e_l=v_l-\mathcal U\mathbf z .
\end{equation}
By \eqref{lowtest} and \eqref{units}, the factor $\Omega w^3$ in
\eqref{piecebound} at $w=l$ costs $J$ only for $|\mathsf B|\le c_0$.
We prove
\begin{equation}\label{compared}
 \|e_l\|_2+J\|\one_{[-c_0,c_0]}(\mathsf B)e_l\|_2\lesssim l .
\end{equation}

\begin{proof}[Proof of \eqref{compared}]
We compare $\mathcal U\mathcal U^*$ to the sum of the frozen
projections in \eqref{airydilate}. We first prove
\begin{equation}\label{frozenrow}
 \mathcal U\mathcal U^*=M^w+O(\Omega^{-1}),\qquad
 M=\kappa \psi^2(\mathsf H_F/c^2)+O(l)
\end{equation}
in operator norm, with derivatives \eqref{retainwords} on $M$.

Plancherel pairs columns at $y,y'$ with common $\eta,\alpha,j$.
In products containing a tail, freezing the factors at
$\Phi_0,\mathfrak b=1,C^0_{\alpha j}$ costs $O(l)$ by \eqref{frozentail}.
Indeed $J^{-N}$ absorbs the $O(J)$ levels from \eqref{airmesh}
and polynomial losses from differentiating \eqref{phase}.

For $J\le J_0$, $\mathcal U_{\rm c}=0$. For $J>J_0$, evaluate
$\mathcal U_{\rm c}\mathcal U_{\rm c}^*$ by \eqref{airmesh} and Poisson summation,
\begin{equation}\label{poisson}
 \sum_j b_0(L_j)=J\sum_{m\in\Z}
       \int e^{-2\pi i mJ I_J(L)}b_0(L)I_J'(L)\,dL,\qquad
 b_0\in C_c^\infty((0,\infty)).
\end{equation}
For the Airy--Poisson formula, see \cite[Lemma~3]{ILP21} for
Dirichlet data and \cite[Lemma~3.6]{IS} for Neumann data.
By \eqref{column} the $I_J'$ factors cancel, leaving prefactor
$\Lambda^{k+1}J^2$ up to constants and phase
\begin{equation}\label{gramphase}
 \Lambda(y-y')\cdot\eta+
 J\{\Phi(y,\eta,x,\zeta,L)-\Phi(y',\eta,x',\zeta',L)-2\pi m I_J(L)\}.
\end{equation}
Separated lifts give $O_N(\Omega^{-N})$ by integration in $\eta$
since $J\Phi_\eta/\Lambda=O(Al^3)$ by \eqref{units} and \eqref{ans}.
For nearby lifts evaluate both phases at $(y',\eta)$ by changing to
\begin{equation}\label{averagemap}
 \widetilde\eta=\eta+\frac J\Lambda\int_0^1
          \Phi_y(y'+t(y-y'),\eta,x,\zeta,L)\,dt .
\end{equation}
Then $(\eta-\widetilde\eta)/A=O(l^3)$ with derivatives at scale $A$, also under $\fl$
at $y=y'$. In fact, for a map $T$ with $(T(Z)-Z)/A$ bounded
under \eqref{retainwords}, identifying $\fl$ with its vector field,
\begin{equation}\label{translatedflow}
 \fl(f\circ T)=(\fl f)\circ T+
   (\fl T-\fl\circ T)\cdot((\nabla f)\circ T),\qquad
   \fl T-\fl\circ T=O(A) .
\end{equation}

For bounded $m$ absorb $I_J-I_0$ into the amplitude by \eqref{airmesh}.
At $l=0$ with $c=F(y',\widetilde\eta)^{1/3}$ the critical equations are
\[
 \zeta^2=L-cx,\qquad (\zeta')^2=L-cx',\qquad
 \zeta'-\zeta=2m\sqrt L .
\]
For the whole-line bound restrict the output to each half-line
before forming the product with the adjoint. For $x,x'$ of the
same sign and $m\ne0$ these equations force $|m|=1$, $x=x'=0$
and $\zeta'=-\zeta=m\sqrt L$. Indeed on the negative side
$\sqrt L\le|\zeta|,|\zeta'|<2\sqrt L$ by the choice of $c'$.
Outside fixed neighborhoods of the
critical sets the gradient is $\gtrsim1+|m|$, also along the
interpolation to $l=0$ by \eqref{ans} and \eqref{averagemap}.
Apply \eqref{nonstat} there.

Near each critical set absorb one power of $J$ by \eqref{statphase}
in two variables. For $m=0$ use $(\zeta-\zeta',L)$ at fixed
$v=(\zeta+\zeta')/2$. For $|m|=1$ use $(\zeta,\zeta')$ at fixed $L$.
The frozen Hessian determinants are $-1$ and $4L$, respectively.
The critical values $\Psi_m$ of the phase in braces in
\eqref{gramphase}, with $I_J$ replaced by $I_0$, satisfy
\begin{equation}\label{gramreduced}
 \begin{aligned}
 \Psi_0|_{x=x'}&=0,&
 \partial_v\Psi_0&=(x-x')(c+O(l)),\\
 \Psi_{\pm1}|_{x=x'=0}&=0,&
 \partial_L\Psi_{\pm1}&=(x+x')\big(\mp c/(2\sqrt L)+O(l+|x|+|x'|)\big).
 \end{aligned}
\end{equation}
Indeed the frozen value at $m=0$ is $cv(x-x')$ and on the diagonal
$\zeta=\zeta',\ \Phi_\zeta=0$ remains critical. For $|m|=1$ the
phases at $x=x'=0$ cancel by \eqref{wallphase}, and both frozen
normal derivatives there equal $-mc\sqrt L$. Use Taylor's formula
and $|x|+|x'|=|x+x'|$.

By \eqref{gramreduced}, integration in $v$ or $L$ bounds the normal
kernel, including $J^2$ and scaled derivatives, by
\[
 C_N J\la J(x\mp x')\ra^{-N}
 \qquad(-\text{ for }m=0,\quad+\text{ for }|m|=1).
\]
Schur's test and \eqref{ampnorm} give an $L^2$ bound for any amplitude
in \eqref{phase} with the same support and derivative bounds.
Applying $\nu^2$ preserves these bounds, so
\begin{equation}\label{compactrow}
 \|(1+\nu^2)\mathcal U_{\rm c}\|_{2\to2}\lesssim1 .
\end{equation}
By \eqref{prodrem} taking the diagonal $y=y'$ costs $O(\Omega^{-1})$.
On this diagonal interpolate \eqref{ans}, \eqref{averagemap} and
\eqref{traceidentity} to their frozen values. The critical values
in \eqref{gramreduced} still vanish at $x=x'$ or $x=x'=0$, respectively.
Thus differentiation in the interpolation parameter costs
$O(l(1+J|x\mp x'|))$. Increasing $N$ absorbs the weight.
This proves \eqref{frozenrow} by \eqref{restore} and \eqref{airydilate}.

It remains to compare the cutoffs in \eqref{bandinput} and
\eqref{bandcover}. For the periodized $\mathcal W$ in \eqref{airgap}
let $V_s=\rho(lx)\mathcal Wg_s$ with $\rho\in C_c^\infty(\R)$ equal to one near zero.
On its support $l^2x^2\lesssim lx$, so \eqref{normalops} and
\eqref{banddata} give
\[
 \begin{aligned}
 \|(i\partial_s+\mathsf H_F)V_s\|_2
 &\lesssim \|Qg_s\|_2+(\Omega^{-1/2}+l)\|xg_s\|_2
     +\frac{l}{J}(\|\nu g_s\|_2+\|g_s\|_2)\\
 &\lesssim l(1+|s|).
 \end{aligned}
\]
Removing $\rho(lx)$ costs $O(l\|xg_s\|_2)$. Integrate Duhamel
against $\widehat\beta$ by \eqref{profile} and use \eqref{bandinput},
\[
 \|\mathcal Wv_l-\beta(\mathsf H_F)\mathcal Wg_0\|_2\lesssim l .
\]
By \eqref{bandcover}, \eqref{airgap} and \eqref{frozenrow}, followed
by elliptic division in \eqref{prodrem} off $p_0=1$,
\[
 \|e_l\|_2\lesssim l+\|(1-\kappa^w)v_l\|_2
 \lesssim l+a^2\|\mathsf Bv_l\|_2+\Lambda^{-1}\lesssim l .
\]
For $J\le J_0$ this also bounds the second term in \eqref{compared}.
For $J>J_0$, \eqref{bandsplit} gives $\beta=0$ on $[-c_0,c_0]$.
Commuting
$\beta(\mathsf B)$ past $M^w$ in \eqref{frozenrow} gives the extra
gain by \eqref{bandinput}, \eqref{profile} and \eqref{wallcomm},
\[
 \|\one_{[-c_0,c_0]}(\mathsf B)e_l\|_2
 \lesssim\Omega^{-1}+\|[\beta(\mathsf B),M^w]\|_{2\to2}
 \lesssim(\Omega l^2)^{-1}=l/J .\qedhere
\]
\end{proof}

Next we compare $Q$ and $\mathbf D$ on $\Dom\mathbf D$,
\begin{equation}\label{intertwine}
 \|Q\mathcal U-\mathcal U\mathbf D/a^2\|_{2\to2}\lesssim l/J .
\end{equation}

\begin{proof}[Proof of \eqref{intertwine}]
For $J>J_0$ first consider the columns of $\mathcal U_{\rm c}$.
To bound the error in \eqref{realeq}, compose \eqref{phase} with
a left symbol $p$ on either side. Average $\Phi_y,\Phi_\eta$ along
the displacements $Av,Au$ in $y,\eta$ as in \eqref{averagemap}.
With $\mathcal I_\Omega$ from \eqref{bilinearphase} the amplitudes are
\begin{equation}\label{airyproduct}
 \begin{aligned}
 b_+&=\mathcal I_\Omega[p(y,\eta+\delta\overline{\Phi_y}(v)+Au)\mathfrak a(y+Av,\eta)],\\
 b_-&=\mathcal I_\Omega[\mathfrak a(y,\eta+Au)p(y+\delta\overline{\Phi_\eta}(u)+Av,\eta)] .
 \end{aligned}
\end{equation}
For $F,G,c^2$, \eqref{bilinearphase} gives $p(Z_\pm)\mathfrak a$
modulo $O(\Omega^{-1})$, including conversion to left symbols.
For $P_0$ with left symbol $p_0+O(\Lambda^{-1})$,
\[
 b_+-b_-=(p_0(Z_+)-p_0(Z_-))\mathfrak a
      -i\Lambda^{-1}\fl\mathfrak a+O(\Lambda^{-1}l^3+A^2\Omega^{-2}).
\]
Indeed for $|\alpha|=1$ in \eqref{bilinearphase} applied to
\eqref{airyproduct}, the shifts change the coefficient of
$\Lambda^{-1}$ by $O(Al^3)O(A^{-1})$. In higher terms
at least two $u$ derivatives in $b_+$ or two $v$ derivatives in
$b_-$ hit the smooth symbol of $P_0$, giving $A^2$.
Take $j=8D+2$ in \eqref{bilinearphase} so that
$\Omega^{-j}\lesssim A^2\Omega^{-2}$ by \eqref{scaleconseq}.
After division by $a^2$ all corrections are $O(l/J)$
by \eqref{retainwords}, \eqref{units} and \eqref{translatedflow}.
For large $|\eta|$, $b_+=0$ and $A|u|\gtrsim|\eta|$ in $b_-$.
Integration by parts and \eqref{scaleconseq} absorb $a^{-2}$ and the level sum.

On $\supp\chi$, $\chi_{\rm col}(l^2x)=1$ in \eqref{signednormal}.
Apply $\nu^2$ and integrate by parts in $\zeta$ using \eqref{airydivision}.
By \eqref{ans} and \eqref{traceidentity}, $\Phi_x=c\zeta+O(l)$ and
$\mathfrak b=1+O(l^2)$. Thus the contribution of $\mathcal U_{\rm c}$
to the difference in \eqref{intertwine} has amplitude
\begin{equation}\label{compactdefect}
 K_\alpha\psi(L)c^{1/2}
 \Big[\frac{i}{J}(c^2\partial_\zeta-2c\zeta\partial_x)-J^{-2}\partial_x^2\Big]\chi
 +O(l/J).
\end{equation}
On the line the proof of \eqref{compactrow} bounds this error by $O(J^{-1})$.
Undo the dilation in \eqref{measurement} on the line. Writing
$\mathcal U_{\rm c}$ also for the columns in the $z$ variable
with the unitary normalization, this gives
\begin{equation}\label{columnprice}
 \|(N_{\rm s}-D_0)\mathcal U_{\rm c}
       -\mathcal U_{\rm c}\mathbf D/A^2\|_{2\to2}\lesssim l^2/J .
\end{equation}

On $x>0$ we gain the missing factor $l$ by adding the tail before estimating.
On $\supp\nabla\chi$ for $x>0$, we have $|\Phi_\zeta|\gtrsim1$ throughout
interpolation to $\Phi_0$. Thus freezing the exponential in
\eqref{compactdefect} costs $O_N(lJ^{-N})$ per column by integration
in $\zeta$. For $J\le J_0$ we have $\chi=0$.
In both cases the error for the frozen operator cancels exactly,
since \eqref{airydilate} and \eqref{restore} give
\[
 (\mathsf H_F-c^2L_j)(U^0_{\alpha j}+C^0_{\alpha j})=0 .
\]
Indeed for the tail, denoting also its operator by $C_{\alpha j}$,
\eqref{wallcomm}, \eqref{frozentail} and $\Lambda a^2/\Omega=l^2$ give
\begin{equation}\label{tailcomm}
 \|C_{\alpha j}(x)\|_{2\to2}+\Lambda\|[\mathbf D_j,C_{\alpha j}(x)]\|_{2\to2}
 \lesssim_N J^{-N}\la x\ra^{-N}.
\end{equation}
This holds also for $\Theta C_{\alpha j}$. By \eqref{tailcomm},
\eqref{frozentail}, \eqref{normalops} and \eqref{prodrem}, the
commutator divided by $a^2$, freezing error, quadratic potential
and composition error together cost at most
\[
 C_N(l/J+l+l^2+\Omega^{-1})J^{-N}\la x\ra^{-N}
\]
per column. Summing the $O(J)$ columns gives $O(l/J)$.
\end{proof}

\begin{proof}[Proof of \Lemref{rowmass}]
Test \eqref{intertwine} against $v_l$.
The boundary terms vanish by \eqref{traceidentity} and \eqref{restore}.
Self-adjointness in \eqref{diageq} gives, for \eqref{airycoeff},
\[
 \mathbf z\in\Dom\mathbf D,\qquad
 a^{-2}\mathbf D\mathbf z=\mathcal U^*Qv_l+O_{L^2}(l/J).
\]
Since $\Lambda a^2=J/l$, \eqref{banddata}, \eqref{compactrow} and
\eqref{frozentail} give \eqref{inversegraph}. Applying
\eqref{intertwine} to $\mathbf z$ and \eqref{ngraph} to $v_l$ gives
\[
 \|Qe_l\|_2\lesssim l/J,\qquad
 \|\nu^2e_l\|_2\le\|\nu^2v_l\|_2+\|\nu^2\mathcal U\mathbf z\|_2\lesssim1 .
\]
Undo \eqref{measurement} and extend $e_l$ with the prescribed parity.
At $w=l$ the residual in \eqref{tracebudget} costs $J\|Qe_l\|_2\lesssim l$,
and \eqref{lowtest} costs $J\|\one_{[-c_0,c_0]}(\mathsf B)e_l\|_2\lesssim l$
by \eqref{compared}. Thus \eqref{piecebound} and \eqref{units} give
\[
 \frac{\|\Theta e_l\|_q}{\mathsf S_l}
 \lesssim l^{-1/2+1/D}\big(l+\|\nu e_l\|_2\big)
 \lesssim l^{1/D}.
\]
The last bound follows from \eqref{compared} and
$\|\nu e_l\|_2^2\le\|\nu^2 e_l\|_2\|e_l\|_2$.
For the tail apply
\eqref{wallscalar} with \eqref{diageq}, \eqref{tailcomm} and
Cauchy--Schwarz over $O(J)$ columns. By \eqref{units},
\[
 \|\Theta(\mathcal U-\mathcal U_{\rm c})\mathbf z\|_{L^q(x>0)}
 \lesssim\Lambda^{3k/(2D)}\sqrt J\,J^{-2}\lesssim\mathsf S_l J^{-1}.
\]
Use \eqref{airycoeff} and bound $\Theta\mathcal U_{\rm c}\mathbf z$ on $x>0$
by its whole-line norm to get \eqref{reconstructed}.
\end{proof}

\subsection{Propagation of the Airy coefficients}

For $J\le J_0$ we have $\mathcal U_{\rm c}=0$ by \eqref{phase}.
Thus \eqref{banddilation}, \eqref{units} and \eqref{reconstructed}
give \eqref{bandbound} since $J\gtrsim1$.

Henceforth $J>J_0$. We propagate $\mathbf z$ from \eqref{inversegraph}.
Fix a chart in \eqref{phase}, omit $\alpha$ and factor as in
\eqref{localroot} for $0\le L\le\max\supp\psi$,
\begin{equation}\label{sheetfactor}
 d_L=p_0-1+a^2 LF^{2/3}=c_L(\eta_t-m_L(t,Y,\eta_Y)),\qquad
                         |c_L|\gtrsim1 .
\end{equation}
Let $U(t,s)$ be the diagonal evolution for $D_t-\Lambda m_{L_j}^w$
from $s$ to $t$, and $U(t)=U(t,t_0)$ for the chart center $t_0$.
Let $B$ have left symbol supported over a short time interval $I_*$
in the chart and equal to one near $\supp K_\alpha$. Write $(Ug)(t)=U(t)g(t)$,
including constant $g$, and let
\begin{equation}\label{output}
 \mathcal Rg=\Theta\mathcal U_{\rm c} B^*(Ug),\qquad
 g_*(t)=U(t)^*(B\mathbf z)(t) .
\end{equation}
By \eqref{firstsimple}, \eqref{sheetfactor} and \eqref{inversegraph},
\begin{equation}\label{evoldata}
 \|g_*\|_{H^1_t(\ell^2_jL^2_Y)}\lesssim1,\qquad
 \Theta\mathcal U_{\rm c}\mathbf z=\mathcal Rg_*+O_{L^q}(\Omega^{-N})
\end{equation}
on this chart. Indeed every term for $1-B^*B$ in \eqref{airyproduct}
vanishes since both shifts in \eqref{realeq} are $O(Al^3)$.
Use Sobolev and \eqref{scaleconseq} for the remainder.

We freeze $g_*$ at the left endpoints of intervals $I$ of length
$l$. Write $2I,3I$ for the concentric dilates of $I$. For locally
$H^1$ data $g$ with values in $\ell^2_j L^2_Y$ we claim, modulo
$O_N(\Omega^{-N})\|g\|_{L^2(I_*)}$,
\begin{equation}\label{localdata}
 \|\mathcal Rg\|_{L^2(t\in I)}
 +\frac{l^{1/2-1/D}}{\mathsf S_l}\|\mathcal Rg\|_{L^q(t\in I)}
 \lesssim\|g\|_{L^2(3I)}+l\|g'\|_{L^2(3I)} .
\end{equation}
Insert a cutoff $\chi_I$ to $2I$ supported in $3I$ before $B^*$ in
\eqref{output}. Off $2I$ a time separation $\gtrsim l$ dominates
the shift $O(Al^3)$ in \eqref{realeq}. Each integration in the time
covector gains $O((\Lambda Al)^{-1})=O(\Omega^{-2/3})$ by \eqref{bandsplit}.
Let $\mathbf b=B^*(\chi_I Ug)$. Apply \eqref{priceK} at $w=l$
before \eqref{measurement}. Since $\mathfrak p=l\nu$ and
$J/a^2=\Lambda l$, \eqref{compactrow} and \eqref{columnprice}
bound the left side of \eqref{localdata} by
\[
 \|\mathbf b\|_2+\Lambda l\|\mathbf D\mathbf b\|_2
 \lesssim\|g\|_{L^2(3I)}+l\|g'\|_{L^2(3I)}
\]
using \eqref{reversefactor} and \eqref{sheetfactor}.

Partition time into $I=[t_I,t_I+l)$. By \eqref{localdata},
Poincar\'e, $\ell^2\subset\ell^q$ and \eqref{evoldata},
\[
 \Big\|\sum_I \one_I \mathcal R(g_*-g_*(t_I))\Big\|_q
 \lesssim\mathsf S_l l^{1/2+1/D}\|g_*'\|_2+O_N(\Omega^{-N}).
\]
Extend $g_*$ by zero outside $I_*$. Write
$g_*(t_I)=\int_{-\infty}^{t_I}g_*'(s)\,ds$. Since
$\sum_I\one_I(t)\one_{\{s<t_I\}}\le1$, Minkowski gives
\begin{equation}\label{constdata}
 \Big\|\sum_I\one_I\mathcal R(g_*(t_I))\Big\|_q
 \le\int_{I_*}\|\mathcal R(g_*'(s))\|_q\,ds
 \lesssim\|\mathcal R\|_{2\to q}.
\end{equation}
Here $\mathcal R$ on the right acts on time-independent data.

\subsection{Reduction to two Fourier integral estimates}

To compose \eqref{phase} with the evolution in \eqref{output} let
$\sigma=\sigma(t,Y,\theta,L)$ solve \eqref{scalarphase} for $m_L$
with $t'=t_0$. Let
\begin{equation}\label{airflow}
 Z_L=(y,\sigma_y),\qquad
 \mathcal V=\partial_t-m_{L,\eta_Y}(t,Y,\sigma_Y)\cdot\partial_Y .
\end{equation}
Write $\sigma_0=\sigma|_{L=0}$ and $Z_0=Z_L|_{L=0}$.
Use the unitary Fourier transform in the lifted $Y$ coordinates
with covector $\Lambda\theta$ and normalization $\Lambda^{k/2}$.
For the transformed data $g=(g_j)$ use $\|g\|_2^2=\sum_j\|g_j\|_2^2$.
For a real phase
$\varphi$ and a smooth compactly supported amplitude $\mathfrak c$
in $(t,Y,\theta,x,\zeta,L)$ let
\begin{equation}\label{row}
 \mathcal P g=\Big(\frac{\Lambda}{2\pi}\Big)^{k/2}\sqrt J\sum_j
  \iint\big[e^{i\Lambda\sigma+iJ\varphi}\mathfrak c\big]_{L=L_j}
          g_j(\theta)\,d\zeta\,d\theta .
\end{equation}

We claim that composing \eqref{output} on a chart maximizing
$\|\mathcal R\|_{2\to q}$ in \eqref{constdata} gives an operator
\eqref{row} satisfying
\begin{align}
 \|\Theta v_l\|_q&\lesssim\|\mathcal P\|_{2\to q}
                    +\mathsf S_l(l^{1/D}+J^{-1}),\label{freebound}\\
 l^{-1/2}\|\mathcal P g\|_{L^2(t\in I)}
 +l^{-1/D}\mathsf S_l^{-1}\|\mathcal P g\|_{L^q(t\in I)}
 &\lesssim\|g\|_2,\qquad |I|=l .\label{short}
\end{align}
With $A\partial_{Y,\theta}$, $\partial_{x,\zeta,L}$ and $\mathcal V$
derivatives,
\begin{equation}\label{phi}
 \varphi=\Phi(Z_0,x,\zeta,L)+O(l^2),\qquad \mathfrak c=O(1).
\end{equation}

To obtain \eqref{phi} we need the dependence of the rays on $L$.
By \eqref{scalarphase}, \eqref{sheetfactor} and \eqref{airflow},
\begin{equation}\label{levelspeed}
 \mathcal V Z_L=\frac{H_{d_L}}{\partial_{\eta_t}d_L}(Z_L),\qquad
 \mathcal V\sigma_\theta=0,\qquad
 \frac{\mathcal V\partial_L\sigma}{a^2}
 =\frac{\partial_L m_L}{a^2}
 =-\frac{F^{2/3}}{\partial_{\eta_t}d_L}(Z_L).
\end{equation}
At fixed initial position $\sigma_\theta$ we have
$\mathcal V=\partial_t$ by \eqref{phaseunits} and \eqref{levelspeed}.
By \eqref{sheetfactor} and \eqref{retainwords} the ray field and
its differential differ from their values at $L=0$ by $O(Al^2)$
and $O(l^2)$, respectively, also after scaled differentiation
and differentiation in $L$. The variational
equations give the same bounds for the flow and its inverse. Thus
\begin{equation}\label{liftlevel}
 Z_L-Z_0=O(Al^2),\qquad \partial_L\sigma=O(a^2),\qquad
 \partial_L^j\sigma=O_j(a^2l^2)\quad(j\ge2).
\end{equation}
Indeed every $L$-derivative of positive order of the last quotient in
\eqref{levelspeed} is $O(l^2)$ since the rays move by $O(Al^2)$.
By \eqref{sheetfactor} and \eqref{liftlevel} the Hessians of $m_L,\sigma$
differ from those at $L=0$ by $O(l^2)$. The bounds persist under
$\mathcal V$ by \eqref{levelspeed} since
\[
 H_{d_L}=\fl+O(Al^2)\cdot\nabla_{y,\eta},\qquad
 [\mathcal V,\partial]=\partial\big(m_{L,\eta_Y}(t,Y,\sigma_Y)\big)\cdot\partial_Y
\]
for first derivatives in $t,Y,\theta,L$. By \eqref{translatedflow},
translations by $Av$ allow polynomial growth in $v$. Thus \eqref{transport}
and \eqref{bilinearphase} preserve the amplitude bounds.

We first localize the initial covectors in \eqref{output}.
Choose real $C^\infty_c$ cutoffs $C_{\rm out},C_{\rm in}$ in
$D_Y/\Lambda$ with fixed margins. Let $C_{\rm out}=1$ near the
$\eta_Y$ projection of $\supp\sigma_B$ and $C_{\rm in}=1$ near all
covectors reached by flowing $\supp C_{\rm out}$ back from $t\in I_*$
to $t_0$ at the retained levels. Take $I_*$ short
enough that the rays from both supports stay in the enlarged
frequency patch of \eqref{localroot}. By \eqref{prodrem},
$B^*(1-C_{\rm out})=O_N(\Omega^{-N})$ on $L^2$. Also
\begin{equation}\label{initialcut}
 \|C_{\rm out}U(t,t_0)(1-C_{\rm in})\|_{2\to2}
 =\|(1-C_{\rm in})U(t_0,t)C_{\rm out}\|_{2\to2}
 \lesssim_N\Omega^{-N}.
\end{equation}
Apply \eqref{scalarphase} with the times interchanged. For output
covectors $\Lambda\xi$ with $C_{\rm in}(\xi)\ne1$ the backward phase
satisfies $|\sigma_Y-\xi|\gtrsim\la\xi\ra$. Integration by parts
in $Y$ at scale $A$ gives $O_j((\Lambda A\la\xi\ra)^{-j})$ per Fourier matrix
entry of the parametrix. Sum using \eqref{scaleconseq}.

Thus \eqref{initialcut} allows us to replace $U(t)$ by
$U(t)C_{\rm in}$ before $B^*$. The $L^2$ errors remain rapidly
decreasing in $L^2$ and $L^q$ after $\Theta\mathcal U_{\rm c}$.
Indeed Cauchy--Schwarz over $O(J)$ columns and $O(\Lambda^{k+1})$
tangential modes in \eqref{phase} gives
\[
 \|\Theta\mathcal U_{\rm c}\|_{2\to\infty}
 \lesssim J\Lambda^{k+1},
\]
a polynomial loss by \eqref{scaleconseq} and \eqref{units}.

Periodize \eqref{scalarphase} in the initial position $Y'$.
Choose a cutoff $0\le\rho\le1$ supported in one injective lift
and equal to one near all $\sigma_\theta$ over the spatial
support of $B$ for these initial covectors. This is possible for
short time by \eqref{phaseunits}. Where $\rho(Y')\ne1$ we have
$|\sigma_\theta-Y'|\gtrsim\la Y'\ra$,
so integration in $\theta$ gives $O_N(\Omega^{-N}\la Y'\ra^{-N})$
there. Let $E$ lift torus data to this patch, multiply by $\rho$,
extend by zero and take the scaled Fourier transform above.

By \eqref{airyproduct}, $\Theta\mathcal U_{\rm c}B^*$ retains the
phase in \eqref{phase} and the bounds in \eqref{retainwords}.
In its composition with \eqref{scalarphase} let $y'=y+Av$ and
\begin{equation}\label{criticalvalue}
 \eta=\int_0^1\sigma_y(y+sAv,\theta,L)\,ds+Au,\qquad
 \Psi=-v\cdot u+l^3\Phi(y,\eta,x,\zeta,L).
\end{equation}
The phase is $\Lambda\sigma+\Omega\Psi$. For $|u|+|v|\le C$ the
Hessian bounds control all derivatives of $(\eta-\sigma_y)/A$.
Thus by \eqref{ans} the critical point $(u,v)=O(l^3)$ is unique
and nondegenerate. Apply \eqref{statphase} and absorb the smooth
normalization from \eqref{column}. By \eqref{criticalvalue} and
\eqref{liftlevel} the phase in \eqref{row} satisfies
\[
 \varphi=l^{-3}\Psi\big|_{\nabla_{u,v}\Psi=0}
 =\Phi(Z_L,x,\zeta,L)+O(l^3)
 =\Phi(Z_0,x,\zeta,L)+O(l^2).
\]
We retain the exact critical value since $Jl^3$ can be large.

For $|u|+|v|>C$ we have $|\nabla_{u,v}\Psi|\gtrsim|u|+|v|$ by \eqref{ans}.
Apply \eqref{nonstat} and \eqref{scaleconseq} to sum the errors
over the levels. Thus for time-independent data, modulo $O_N(\Omega^{-N})$
from $L^2$ to $L^2\cap L^q$,
\[
 \mathcal R=\mathcal P E,\qquad \mathcal P=\mathcal R E^* .
\]
Indeed $EE^*$ corresponds in physical coordinates to multiplication
by $\rho^2$, also equal to one near all these $\sigma_\theta$. The first identity and
\eqref{reconstructed}, \eqref{evoldata}--\eqref{constdata} give
\eqref{freebound}. For the second apply \eqref{localdata} to
$E^*g$, constant in time, whose $L^2(3I)$ norm is at most
$(3l)^{1/2}\|g\|_2$. This proves \eqref{short} by \eqref{units}.

Over time $T\gg l$, $\partial_L\sigma$ changes by order $Ta^2$
along a ray by \eqref{levelspeed}. The phase difference therefore
changes by order $\Lambda Ta^2/J=T/l$ between consecutive levels
by \eqref{airmesh} and \eqref{units}. As shown in Section~\ref{kernel},
only $O(T/l)$ indices $m$ in \eqref{poisson} contribute up to a
rapidly decreasing error. In the interpolation for $\mathcal P\mathcal P^*$
the pointwise bound has weight $1-2/q=6/D$ by \eqref{indices}.
Raising the result to the power $D/2$ gives the factor $(T/l)^3$. Let
\begin{equation}\label{returnscale}
 R=Jl^3=\Omega l^6,\qquad \frac{(T/l)^3}{J}=\frac{T^3}{R},\qquad L_*=\max(l,R).
\end{equation}

The next two propositions concern $\mathcal P$ in \eqref{row} for
$J>J_0$, with levels \eqref{airmesh}, phases given by \eqref{scalarphase}
and \eqref{criticalvalue}, and bounds \eqref{short} and \eqref{phi}.

\begin{proposition}\label{shortprop}
For any interval $I$ of length at most $C L_*$,
\begin{equation}\label{stoplength}
 \|\one_I(t)\mathcal P\|_{2\to q}
 \lesssim_C\mathsf S_l\big(l+\min(R,R^{-1})\big)^{1/(2D)} .
\end{equation}
\end{proposition}

\begin{proposition}\label{longprop}
If $R\le1$, then
\begin{equation}\label{longbound}
 \|\mathcal P\|_{2\to q}
 \lesssim\mathsf S_l(L_*+J^{-1})^{1/(4D)} .
\end{equation}
\end{proposition}

\begin{proof}[Completion of the proof of \Propref{bandprop}]
For $R>1$, the time support of \eqref{row} lies in an
interval of length $O(L_*)$. Apply \eqref{stoplength} of
\Propref{shortprop}. For $R\le1$, apply \eqref{longbound} of
\Propref{longprop} and use $L_*\le l+R$ by \eqref{returnscale}.
By \eqref{freebound} both cases give
\[
 \|\Theta v_l\|_q\lesssim\mathsf S_l
   \big(l+J^{-1}+\min(R,R^{-1})\big)^{1/(4D)} .
\]
By \eqref{banddilation}, \eqref{units} and \eqref{returnscale} this
is \eqref{bandbound} with $\varepsilon=1/(4D)$.
\end{proof}

\section{Estimates for the kernel of \texorpdfstring{$\mathcal P\mathcal P^*$}{PP*}}\label{kernel}

To prove \Propref{shortprop}, we apply Poisson summation to the kernel
of $\mathcal P\mathcal P^*$ from \eqref{row} and interpolate between
pointwise kernel estimates and $L^2$ operator bounds.

Let $J>J_0$ and $|I|\le C L_*$, with $R,L_*$ as in \eqref{returnscale}.
If $R\le l$, cover $I$ by $O_C(1)$ intervals of length $l$ and
apply \eqref{short}. Otherwise $J>l^{-2}$ by \eqref{returnscale}, so
$\Omega=J/l^3\le J^{5/2}$. Thus \eqref{sizes} and \eqref{scaleconseq}
bound $\Lambda$ by a fixed power of $J$.

\subsection{Time and normal frequency localization}

Fix constants $K\gg C_3\gg1$. Subdivide the time support of \eqref{row} in $I$
into $O_{C,K}(1)$ intervals of length at most $K^{-2}\min(1,R)$.
On each such $I$ use \eqref{short} if $|I|\le Kl$.
We separate positive and negative normal frequencies until
$J|\zeta|^3\lesssim1$ in \eqref{column} or the $O(l)$ correction
to $\varphi_x$ in \eqref{ans} and \eqref{phi} can change its sign.
Thus by \eqref{returnscale} we take
\begin{equation}\label{momwidth}
 w_0=K\max(l,J^{-1/3}),\qquad (|I|/l)w_0\le K^{-1}.
\end{equation}

Use a smooth partition of a fixed large interval in $\nu=D_x/J$
into $|\nu|\lesssim w_0$ and dyadic bands $\pm\nu\approx w\ge w_0$.
Write $\Gamma_w=\chi_{\rm out}(\nu/w)$ for each multiplier, suppressing
the sign and taking $w=w_0$ for the central band. By \eqref{column},
\eqref{ans} and \eqref{phi},
\[
 \varphi_x=F(Z_0)^{1/3}\zeta+O(l).
\]
Thus in \eqref{row} we may insert a wider cutoff $\chi_{\rm in}(\zeta/w)$
to the corresponding band in $\zeta$, using $|\zeta|\lesssim w_0$
for the central band. Denote the resulting operator by $\mathcal P^{(w)}$.
For $\xi$ dual to $x$ with $\xi/J$ in the output band and
$\chi_{\rm in}(\zeta/w)\ne1$, integration by parts in $x$ at scale $w$ gives
\begin{equation}\label{fouriertail}
 |J\varphi_x-\xi|\gtrsim Jw+|\xi|,\qquad
 |\mathcal F_x(e^{iJ\varphi}\mathfrak c)(\xi)|
 \lesssim_N(Jw^2+w|\xi|)^{-N}.
\end{equation}
For $|\xi|\ge CJ$ take $w=1$ and $\chi_{\rm in}=0$.
Since $Jw^2\gtrsim J^{1/3}$, Fourier inversion and Plancherel give
errors $O_N(J^{-N})$ from $L^2$ to $L^2\cap L^\infty$.
Hence $\Gamma_w\mathcal P^{(w)}$ satisfies \eqref{short} by Young's
inequality applied to $\Gamma_w\mathcal P$.

To retain the $L^2$ bound in \eqref{short} near $t=t'$, subdivide
$I^2$ into dyadic squares of side $T$, stopping when the two intervals
are at distance at least $T$ or when $T\le Kl$. On each such square
in $(t,t')$ consider the restriction of
\begin{equation}\label{filteredkernel}
 \mathcal K=\Gamma_w\mathcal P^{(w)}(\mathcal P^{(w)})^*\Gamma_w^* .
\end{equation}
For any piece $U$ with $\|U\|_{2\to2}\lesssim T$, interpolation
between $L^2\to L^2$ and $L^1\to L^\infty$ gives, by \eqref{indices}
and \eqref{units},
\begin{equation}\label{rectcost}
 \mathcal C(U)=\mathsf S_l^{-D}\|U\|_{q'\to q}^{D/2}
 \lesssim \frac{T}{J^2}
 \Big((T/\Lambda)^{k/2}\|U\|_{1\to\infty}\Big)^3
 \Big(\frac{\|U\|_{2\to2}}{T}\Big)^{5/2}.
\end{equation}
Here we used $D/q=(3k+2)/2\ge5/2$. At each scale a time interval
is paired with $O(1)$ others. Thus duality in \eqref{filteredkernel}
and $\ell^{q'}\subset\ell^q$ bound
$\|\mathcal P\|_{2\to q}/\mathsf S_l$ on $I$ by the sum over $T,w$
of the largest $\mathcal C(\mathcal K)^{1/D}$ at each scale, up to
the error in \eqref{fouriertail}. For $T\le Kl$ the total by
\eqref{short} is $O(l^{1/D}\log(2/l))=O(l^{1/(2D)})$.
Otherwise summing the squared $L^2$ bound in \eqref{short} over
$O(T/l)$ intervals gives, with \eqref{momwidth},
\begin{equation}\label{returnsep}
 |t-t'|\approx T,\quad V=T/l>K,\quad Vw_0\le K^{-1},\quad
 \|\mathcal K\|_{2\to2}\lesssim T .
\end{equation}

\subsection{Poisson summation and the phase}

Apply \eqref{poisson} to the sum over $L_j$ in \eqref{filteredkernel}.
The two outer multipliers are bounded on
every $L^p$ by Young's inequality. At fixed $(\theta,L)$ write $\delta$
for the difference of the values at $(t,Y,x,\zeta)$ and
$(t',Y',x',\zeta')$, in that order. Write $Z'_0$ and
$\sigma'_{Y\theta}$ for the values of $Z_0$ and $\sigma_{Y\theta}$
at the second endpoint. By \eqref{row} and \eqref{poisson}
the term indexed by $m\in\Z$ has prefactor $(\Lambda/(2\pi))^kJ^2$.
Normalize its phase by the size of the cubic term in \eqref{column},
\begin{equation}\label{fullphase}
 \omega=Jw^3,\qquad
 \omega f=\Lambda\delta\sigma+J\big(\delta\varphi-2\pi m I_J(L)\big).
\end{equation}
Since $\sigma_\theta$ is the initial position, \eqref{phaseunits}
and \eqref{liftlevel} give
\[
 |(A\partial_\theta)^j\delta\sigma_{\theta\theta}|
 \lesssim_j T+|Y-Y'|\lesssim T+|\delta\sigma_\theta|.
\]
Thus before applying \eqref{poisson} we may insert a cutoff to
$|\delta\sigma_\theta|\le AT/(2K)$ supported where
$|\delta\sigma_\theta|\le AT/K$. Elsewhere the angular gradient
divided by $\Lambda$ is $\delta\sigma_\theta+O(Al^3)$ by \eqref{phi},
so \eqref{nonstat} gives rapid decay in $\Omega T$.

On this support $|Y-Y'|\lesssim T$. Let $H$ be the value of
$m_{0,\eta_Y\eta_Y}$ at the chart center and $\epsilon$ bound the
chart diameter and time length. At $L=0$,
$\sigma_{0,Y\theta\theta}(t_0)=0$ by \eqref{scalarphase}.
Taking a time difference at fixed $Y$, then a spatial difference,
\eqref{rayhessian} and \eqref{liftlevel} give
\[
 \frac{\delta\sigma_{\theta\theta}}{t-t'}
 =H+O\big(\epsilon(1+|Y-Y'|/T)+l^2/T\big).
\]
Thus the angular Hessian stays definite on a sufficiently small chart.
Along a common ray \eqref{levelspeed} gives
$|\delta\partial_L\sigma|\approx Ta^2$. Moving the initial position
by $O(AT/K)$ costs $O(Ta^2/K)$ by \eqref{liftlevel}.
Hence the last term in \eqref{fullphase} can balance the first
in the $L$ derivative only when
\begin{equation}\label{intlist}
 |\delta\partial_L\sigma|/(A^2l^3)\approx V,\qquad |m|\approx V .
\end{equation}
Otherwise $\omega|f_L|\gtrsim J(V+|m|)$ with higher phase derivatives
$O_j(J(V+|m|))$ by \eqref{airmesh} and \eqref{liftlevel}.
Integration in $L$ gives rapid decay in $J(V+|m|)$.

Let $L$ vary by $w^2$ so the variation of $JL\zeta$ is $O(\omega)$.
Choose the angular scale $A\rho$ so that the quadratic term in
$\theta$ also varies by $O(\omega)$,
\begin{equation}\label{turnunits}
 (\zeta,\zeta',L,\theta)=(w\alpha,w\beta,w^2\tau,A\rho z),\qquad
 \Omega T\rho^2=\omega,\quad \rho=lw^{3/2}/\sqrt V .
\end{equation}
In the variables \eqref{turnunits}, differentiating \eqref{fullphase}
and using \eqref{ans}, \eqref{phi} and \eqref{liftlevel} gives
\begin{equation}\label{hess2}
 \begin{aligned}
 f_{zz}&=\delta\sigma_{\theta\theta}/T+O(l^2),\qquad
 \nabla_{\alpha,\tau,\beta}f_z=O(\sqrt{w/V}),\\
 \nabla^2_{\alpha,\tau,\beta}f
 &=\begin{pmatrix}2\alpha&-1&0\\-1&M_*&1\\0&1&-2\beta\end{pmatrix}
      +O(l),\qquad M_*=-2\pi mw I_J''(L).
 \end{aligned}
\end{equation}
The order $l$ term of \eqref{ans} is independent of $\zeta$, so the
normal error is $O(l^2/w+lw)=O(l)$ by \eqref{momwidth}.
By \eqref{airmesh} and \eqref{intlist}, $|M_*|\approx Vw$.
To bound the rescaled $\tau\tau$ entry for large $Vw$, let
\begin{equation}\label{levelunits}
 \gamma=\begin{cases}1,&Vw\le C_3,\\ \sqrt{Vw},&Vw>C_3,\end{cases}
 \qquad P=(z,\alpha,\gamma\tau,\beta),\qquad
 \widehat P=(z,\alpha,\gamma\tau).
\end{equation}
The estimates in \eqref{hess2} include $P$ derivatives. Thus $f_{PP}$
and the amplitude have bounded derivatives. For the angular cutoff
use \eqref{liftlevel} and $w^2l^2/T+\rho\lesssim1$.

\subsection{The pointwise estimate}

Summing the pointwise estimates over $|m|\approx V$ in \eqref{intlist}
would lose a factor $V$. We count the indices $m$ for fixed
$f_{\widehat P}$, the first $k+2$ components of $f_P$ in \eqref{levelunits}.
On each such fiber,
\begin{equation}\label{returncount}
 \operatorname{diam}(z,\tau)\lesssim1,\qquad
 \#\{m\}\lesssim1+Vw^2 .
\end{equation}
Indeed $(f_z,f_\alpha)$ is independent of $m$. By \eqref{hess2}
its Jacobian matrix in $(z,\tau)$ is close to $\diag(f_{zz},-1)$
and remains invertible after averaging along line segments.
Since $\alpha,\beta$ are bounded, this gives the diameter bound.
Compare two points first at the same $m$. Then $f_\tau$
varies by $O(\gamma^2)$. Changing $m$ to $m'$ at the second point
adds $-2\pi(m'-m)I'_J/w$. Since $f_\tau$ agrees on the fiber,
\eqref{airmesh} and \eqref{levelunits} give $O(1+w\gamma^2)$ choices.

For $\gamma>1$, \eqref{returnsep} and \eqref{levelunits} exclude
the central band $|\nu|\lesssim w_0$.
The diagonal blocks of $f_{PP}$ for $z,\alpha,\gamma\tau,\beta$
in \eqref{hess2} remain definite with bounded inverses after averaging
along line segments. The mixed terms are small since
$K\gg C_3\gg1$. Hence we can change to the full gradient without
a further subdivision. Let $U_1=\mathcal K$ in this case.

For $\gamma=1$ we have $w\le C_3/K$. At fixed $\alpha$, the derivative
of $f_{\widehat P}$ in $(z,\tau,\beta)$ is lower triangular up to
$O(\sqrt w)$ with diagonal $f_{zz},-1,1$. Use $(f_{\widehat P},\alpha)$
as coordinates. Let $\mathcal G(\alpha)=f_\beta$ at fixed $f_{\widehat P}$.
Eliminating $z$ in \eqref{hess2} costs $O(w)$ by the mixed bounds.
Primes here denote differentiation in $\alpha$ along the fiber.
The remaining rows give
\begin{equation}\label{exactcurvature}
 \tau'=2\alpha+O(w),\quad
 \beta'=1-2M_*\alpha+O(w),\quad
 \mathcal G'=2\alpha-2\beta(1-2M_*\alpha)+O(w).
\end{equation}
The errors include $P$ derivatives by the inverse bound. The last
Jacobian factor is $\mathcal G'$. Use a smooth dyadic partition in
$|\mathcal G'|$ to decompose \eqref{filteredkernel} into $U_r$,
with $|\mathcal G'|\approx r$ for $\omega^{-1/2}\lesssim r\le1$.
Include $|\mathcal G'|\lesssim\omega^{-1/2}$ at the smallest scale.
Choose $U_1$ so that $|M_*\mathcal G'|\le1/2$ on the support of each
$U_r$ with $r<1$. There \eqref{exactcurvature} gives
\begin{equation}\label{detfactors}
 (1-2M_*\alpha)(1+2M_*\beta)=1-M_*\mathcal G'+O(w)\approx1.
\end{equation}

The exponent $5/2$ in \eqref{rectcost} allows a loss of $r^{-1/6}$
in multiplicity. For fixed $m$ the triangular approximation above
persists after averaging along line segments. Thus on a fiber of
$f_{\widehat P}$,
$|P-P'|\lesssim|\alpha-\alpha'|$. By \eqref{hess2} on the enlarged
patch, the implicit function theorem gives a graph of fixed radius
through each support point with $|\mathcal G^{(7)}|\lesssim1$.
For $r\gg\omega^{-1/2}$, divide the bounded $\alpha$ range into
$O(r^{-1/6})$ intervals of length at most $cr^{1/6}$.
For small $c$ all support points in each interval lie on one such
graph, even across gaps in the support. If seven distinct points
in the interval have the same image, Rolle's theorem gives a zero
of $\mathcal G^{(j)}$ there for each $1\le j\le6$. Successive integration gives
\[
 \sup|\mathcal G'|\le c^6r\sup|\mathcal G^{(7)}|,
\]
contradicting $|\mathcal G'|\gtrsim r$ on the support for small $c$.
Thus changing from $\alpha$ to $\mathcal G$ costs $O(r^{-7/6})$
including the Jacobian. For $r\approx\omega^{-1/2}$ keep $\alpha$
and use its bounded range, at cost $\sqrt\omega\approx r^{-1}$.
Hence on the support of $U_r$, \eqref{returncount} gives for $N>k+3$
\begin{equation}\label{gradvol}
 \sum_m\int\la\sqrt\omega\,f_P\ra^{-N}\,dP
 \lesssim (1+Vw^2)\omega^{-(k+3)/2}r^{-7/6}.
\end{equation}
Apply \eqref{nonstat} at scale $\omega^{-1/2}$ since
$r\gtrsim\omega^{-1/2}$. The absolute Jacobian determinant in \eqref{turnunits}
and \eqref{levelunits} is $(A\rho)^k w^4/\gamma$.
Thus \eqref{fullphase} and \eqref{gradvol} give
\begin{equation}\label{complementpoint}
 (T/\Lambda)^{k/2}\|U_r\|_{1\to\infty}
 \lesssim\frac{J^2 w^4(1+Vw^2)}{\gamma\omega^{3/2}r^{7/6}}
 =\frac{Jw(1+Vw^2)}{\sqrt\omega\,\gamma r^{7/6}}.
\end{equation}

\subsection{The \texorpdfstring{$L^2$}{L2} estimate}

For $r<1$, to compensate for $r^{-7/6}$ in \eqref{complementpoint} we gain
a factor $r$ in $L^2$ by using $\mathcal G'$ as an integration variable in
space and time. More precisely,
\begin{equation}\label{onemass}
 \|U_r\|_{2\to2}\lesssim Twr\quad(r<1),\qquad
 \|U_1\|_{2\to2}\lesssim T .
\end{equation}
The second bound follows from \eqref{returnsep} by subtracting
the pieces with $r<1$ and summing geometrically. For the first,
\eqref{intlist} leaves $O(T/l)$ indices $m$, so it suffices to
prove an $O(lwr)$ bound for each $m$. Write $\mathfrak a_r$ for
the amplitude with the cutoff of $U_r$.
Dilate the spatial variables so the mixed derivatives with $z$
and $\alpha$ have size one. By \eqref{fullphase} and \eqref{turnunits},
the kernel after unitary dilation is, up to a constant,
\begin{equation}\label{masskernel}
 \omega^{k+2}\int e^{i\omega f}\mathfrak a_r\,dP,\qquad
 B=(\tilde Y,X)=\Big(\frac{Y}{AT\rho},\frac{x}{w^2}\Big).
\end{equation}
By \eqref{phi}, \eqref{liftlevel} and \eqref{turnunits},
\begin{equation}\label{massblocks}
 f_{\tilde Y z}=\sigma_{Y\theta}+O(l^3),\qquad
 f_{X\alpha}=F(Z_0)^{1/3}+O(l^2).
\end{equation}
At $B'=(\tilde Y',X')$ reverse signs and use $\beta$. The other Hessian entries
involving $B,B'$ are $O(T+w)$ with spatial and $P$ derivatives,
using $T\rho/(lw)+T\rho/w^2\lesssim w$ for $f_{\tilde Y\tau},f_{\tilde Y\alpha}$.
Thus \eqref{hess2} and \eqref{exactcurvature} give bounded derivatives
of $\mathfrak a_r$ at scale $\omega^{-1/2}$.

For fixed $(B',t')$ the gradients in $(B',P)$ leave one free
variable in $(P,B,t)$. We use $\mathcal G'$ for this last coordinate.
For $r<1$ we claim injectivity and the Jacobian bound
\begin{equation}\label{masschange}
 (P,B,t)\longmapsto(f_{B'},f_P,\mathcal G'),\qquad
 |\det\partial_{P,B,t}(f_{B'},f_P,\mathcal G')|\gtrsim(lw)^{-1}.
\end{equation}
Indeed $(f_{B'},f_\beta)$ determines $(z,\beta,\tau)$ by
\eqref{hess2} and \eqref{massblocks}. Its derivative is triangular
up to $O(\sqrt w)$ with diagonal $-\sigma'_{Y\theta},-F(Z'_0)^{1/3},1$.
Fix $z,\beta,\tau$ and follow the ray in \eqref{levelspeed} using
its initial position and time as coordinates,
\begin{equation}\label{raytime}
 u=\delta\sigma_\theta/(AT\rho),\qquad \tau_0=(t-t')/(lw).
\end{equation}
By \eqref{levelspeed} and \eqref{raytime},
$u_{\tilde Y}=\sigma_{\theta Y}$ and $\partial_{\tau_0}|_u=lw\mathcal V$.
Thus the absolute Jacobian determinant in \eqref{raytime}
is comparable to $(lw)^{-1}$.
By \eqref{fullphase}, \eqref{exactcurvature} and \eqref{massblocks},
the Jacobian matrix of $(f_z,f_\alpha,f_\tau,\mathcal G')$
with respect to $(u,X,\tau_0,\alpha)$
is bounded and upper triangular up to $O(\sqrt w+K^{-1})$ with diagonal
\[
 I,\quad F(Z_0)^{1/3},\quad \partial_Lm_L/a^2,\quad 2(1+2M_*\beta).
\]
Differentiate \eqref{exactcurvature} in $\alpha$ at fixed
$\beta,\tau$ for the last entry. In the other rows $lw\mathcal V$
on the normal phases costs $O(l/w)$ by \eqref{phi} and preserves
the $O(w)$ error by \eqref{rayhessian}, \eqref{liftlevel} and $lw/T\le w$.
By \eqref{phaseunits} and \eqref{levelspeed} the first three
diagonal blocks of the second matrix remain invertible after averaging
along line segments in the enlarged patch, where $|u|\le1/(K\rho)$.
The last entry has fixed $M_*,\beta$. Reversing endpoints gives
$-2(1-2M_*\alpha)$ with $M_*,\alpha$ fixed. Both entries stay
away from zero by \eqref{detfactors} since each factor is bounded.
This proves \eqref{masschange} in both directions.

Apply \eqref{windowiso} with compactly supported windows in $B,B'$
to \eqref{masskernel} and use \eqref{nonstat} at scale $\omega^{-1/2}$
in $B,B',P$. In Schur's test, integration in the output window
center and covector $\eta$ gives $\omega^{-(k+1)/2}$ each by
support and decay in $\sqrt\omega(\eta-f_B)$. This cancels the
measure in \eqref{windowiso}. The $B'$ support cancels the
window normalizations. For fixed input covector $\eta'$ and time
$t'$ it remains to bound
\[
 C_N\omega^{k+2}\sup_{B'}\!
 \int_{\supp\mathfrak a_r}
 \Big\la\sqrt\omega\,(f_{B'}+\eta',f_P)\Big\ra^{-N}\,dP\,dB\,dt
 \lesssim lw r .
\]
Indeed \eqref{masschange} costs $O(lw)$, the $2k+4$ gradient
coordinates give $O(\omega^{-k-2})$, and $|\mathcal G'|\lesssim r$.
Reversing the endpoints proves \eqref{onemass}.

\subsection{Proof of \Propref{shortprop}}

Insert \eqref{complementpoint} and \eqref{onemass} in \eqref{rectcost}.
For $r<1$ we have $Vw\le C_3$ by \eqref{levelunits}.
For $r=1$ use $V^3/J=T^3/R$ by \eqref{returnscale} and \eqref{returnsep}.
Since $\omega=Jw^3$ by \eqref{fullphase},
\begin{equation}\label{signedcost}
 \begin{aligned}
 \mathcal C(U_r)&\lesssim T\,\frac{(wr)^{5/2}}{\sqrt\omega\,r^{7/2}}
 =T\,\frac{w^{5/2}}{\sqrt\omega\,r} &&(r<1),\\
 \mathcal C(U_1)&\lesssim T\,\frac{(1+Vw^2)^3}{\gamma^3\sqrt\omega}
 \lesssim T\big(\omega^{-1/2}+w^3 T^{3/2}R^{-1/2}\big).
 \end{aligned}
\end{equation}
Sum the $D$th roots in \eqref{signedcost} geometrically.
For $r<1$, use $r\gtrsim\omega^{-1/2}$, then $w^{5/2}\lesssim w^2$
and $w\lesssim l/T$ by \eqref{levelunits} and \eqref{returnsep}.
This gives $(l^2/T)^{1/D}$ at scale $T$, hence $O(l^{1/D})$ in all.
For $r=1$ use $Jw_0^3=K^3\max(1,R)$ by \eqref{momwidth} and
$|I|\le\min(1,R)$. The sum over $w,T$ is bounded by a constant times
\[
 \big(|I|\min(1,R^{-1/2})+|I|^{5/2}R^{-1/2}\big)^{1/D}
 \lesssim \min(R,R^{-1})^{1/(2D)} .
\]
Adding the contribution of the squares with $T\le Kl$ estimated
after \eqref{rectcost} proves \eqref{stoplength}.\qed

\section{Bilinear estimates for separated directions}\label{tree}

We prove \Propref{longprop} by combining \eqref{stoplength} on short
intervals with bilinear estimates for waves with separated tangential
directions on longer intervals.

Assume $J>J_0$ and $R\le1$. Summing \eqref{stoplength} over intervals
of length $L_*$ would cost $L_*^{-1/q}$. Restrict the data of
$\mathcal P$ in \eqref{row} to a small closed convex patch in $\theta$
inside a larger chart.

\subsection{Angular decomposition and rescaling}

At angular scale $AB$, the quadratic part of $\Lambda\sigma$ over
time $l$ has size $\Lambda(AB)^2l$ by \eqref{rayhessian}. We require
this to be large and the shift $O(Al^2)$ in \eqref{liftlevel} to be
small compared with $AB$. Fix $M=9^{D(k+1)}$ for the subdivision
below, then choose $\eta_*$ small depending on $M$,
$0<c_*\ll\eta_*$ and $C_1\ge M$ sufficiently large depending on $c_*$.
By \eqref{units} and \eqref{returnscale}, let
\begin{equation}\label{angularunits}
 \begin{gathered}
 B\ge B_{\min}=C_1\max(l/\sqrt J,l^2),\qquad
 \Omega_B=\Lambda(AB)^2=\Omega B^2,\qquad r_*=\Omega_B L_*,\\
 l^2/B\le C_1^{-1},\qquad r_*\ge\Omega_B l\ge C_1^2 .
 \end{gathered}
\end{equation}
Take $l$ small enough that $B_{\min}<1$. Let
\begin{equation}\label{coneoperator}
 P'=\frac{\mathcal P}{\mathsf S_l(L_*+J^{-1})^{1/(4D)}} .
\end{equation}
For balls centered in the patch, use one ball of radius $AB_{\min}$
or two balls of radius $c_*AB$ with centers $AB$ apart. For data on
these balls we claim, respectively,
\begin{equation}\label{dirglobalpair}
 \|P'f\|_q\lesssim\|f\|_2,\qquad
 \|P'f\,P'g\|_{q/2}\lesssim\|f\|_2\|g\|_2 .
\end{equation}
We deduce \eqref{longbound} from \eqref{dirglobalpair} at the end
of this section. Allow doubled radii in the local estimates.

For a single ball take $B=B_{\min}$. Let $\theta_c$ be the center of the single ball or of the second
ball. Use the initial position in \eqref{levelspeed} as a coordinate,
\begin{equation}\label{movingcoords}
 \partial_\theta\sigma_0(t,Y,\theta_c)=Y_{\rm in}+ABz,\qquad
 \theta=\theta_c+ABv,\qquad Y_{\rm in}\in AB\Z^k .
\end{equation}
By \eqref{phaseunits} the patches $|z|\lesssim1$ cover the output
with bounded overlap. In the two-ball case the centers are $v_*,0$
with $|v_*|=1$.

On the ray $Y_c(t)$ given by $z=0$, choose time $u$ so that
$\partial_L\sigma$ at $L=0$ is linear in $u$. Let
\begin{equation}\label{clockscale}
 \begin{gathered}
  u(t)=-\frac{\partial_L\sigma(t,Y_c(t),\theta_c,0)}{A^2l^2},\\
  y=(u,z),\qquad w=(t_1,z')=\Omega_B y,\qquad
  \varpi=l^2/B^2 .
 \end{gathered}
\end{equation}
Along this ray \eqref{sheetfactor}, \eqref{levelspeed} and
\eqref{rayhessian} give
\begin{equation}\label{dircurvature}
 u'=\frac{F^{2/3}}{\partial_{\eta_t}p_0},\quad |u'|\approx1,\qquad
 A_0=\left.\frac{d}{du}\sigma_{0,\theta\theta}(t,Y_c(t),\theta_c)
                \right|_{t=t_0}\ \text{definite},
\end{equation}
where $t_0$ is the initial time in \eqref{scalarphase} and the
quotient is evaluated at $Z_0(t,Y_c(t),\theta_c)$. Its derivatives
are bounded by \eqref{retainwords}.
Since $Jl=\Omega_B\varpi l^2$ by \eqref{units} and \eqref{angularunits},
include the boundary phase shift from \eqref{arcphase} in the angular phase.
Extend $b_\partial$ smoothly to vanish near $L=0$ and let
\begin{equation}\label{narrowvar}
 \phi_L=\frac{\sigma(t,Y,\theta,L)-\sigma_0(t,Y,\theta_c)-ABY_{\rm in}\cdot v}{(AB)^2}
        +\varpi\big(Lu+l^2 b_\partial(Z_0,L)\big) .
\end{equation}

Let $B_+=\max(1,B)$ and $B_-=\min(1,B)$.
By \eqref{movingcoords} and \eqref{liftlevel}, the velocity at
fixed $z$ differs from that in \eqref{airflow} by $O(A(B+l^2))$.
Applying $(A\partial_\theta)^\gamma$, $|\gamma|\ge1$, to this
difference gives $O_\gamma(A)$. Thus on symbols evaluated at $Z_L$
in \eqref{airflow}, $\partial_u$ costs $O(B_+)$ and $\partial_{z,v}$
costs $O(B)$. Taylor expansion of \eqref{narrowvar} gives
\begin{align}
 \phi_0&=z\cdot v+\int_0^1(1-s)
 \sigma_{0,\theta\theta}(t,Y,\theta_c+sABv)[v,v]\,ds,\label{dirzero}\\
 |\partial_{y,v}^i\partial_L\phi_L|&\lesssim_i(l^2/B) B_+^{i-1}
 \qquad(i\ge1).\label{levelphasecorrection}
\end{align}
Indeed by \eqref{ans} and \eqref{liftlevel}, with derivatives at scale $B_+^{-1}$,
\[
 \varpi^{-1}\partial_L\phi_L
 =u+\frac{\partial_L\sigma(t,Y,\theta,0)}{A^2l^2}+O(l^2)=O(B_-).
\]
For $B\le1$ use cancellation at $z=v=0$ by \eqref{clockscale},
the factor $B$ from each $z,v$ derivative and $l^2\lesssim B$.
For $B>1$ use $B_-=1$.

At $L=0$ the unperturbed root $m_0$ has bounded ordinary derivatives
on the fixed chart. The variational equations for \eqref{scalarphase}
give the same bounds for $\sigma_0$ without losses in $A$.
In \eqref{dirzero} each $z,v$ derivative on the Hessian gains $AB$
by \eqref{movingcoords}. By \eqref{dircurvature} the inverse
$t=t(u)$ in \eqref{clockscale} has bounded derivatives.
Taking the chart and $AB$ small compared
with $\eta_*$ and integrating \eqref{levelphasecorrection} gives
\begin{equation}\label{dirphase}
 \begin{gathered}
 \phi_{L,zv}=I+O(\eta_*),\qquad \phi_{L,uv}=A_0v+O(\eta_*),\\
 |\nabla_{y,v}\phi_L|\lesssim1,\qquad
 |\partial_{y,v}^i\phi_L|\lesssim_i B_+^{i-2}\quad(i\ge2).
 \end{gathered}
\end{equation}

To normalize the Airy term as in \eqref{airydilate}, let
$Z_c=Z_0(t,Y,\theta_c)$ and evaluate \eqref{row} at the normal
coordinate $x'=x/c(Z_c)$. Removing $JlS_1(Z_c,x')$
from \eqref{row} and transferring $Jl b_\partial$ to \eqref{narrowvar}
leaves the columns
\begin{equation}\label{dircol}
 \begin{aligned}
 \psi_L-L\zeta
 &=\varphi(t,Y,\theta,x',\zeta,L)-l\big(S_1(Z_c,x')+b_\partial(Z_0,L)\big),\\
 C_j(y,v,x)&=\sqrt J\int
 [e^{iJ(\psi_L-L\zeta)}\mathfrak c(t,Y,\theta,x',\zeta,L)]_{L=L_j}\,d\zeta .
 \end{aligned}
\end{equation}
By \eqref{ans}, \eqref{phi} and \eqref{dircol},
\begin{equation}\label{dircoeff}
 \psi_L=x\zeta+\zeta^3/3+O(B_-),\qquad
 \partial_L\psi_L=O(l^2),\qquad \psi_{L,x\zeta}\approx1 .
\end{equation}
Indeed $c(Z_0)/c(Z_c)=1+O(B_-)$ is bounded below and the
$S_1$ terms differ by $O(B_-)$ as in \eqref{levelphasecorrection}.
These bounds include normal derivatives and $B_+^{-1}\partial_{y,v}$.
Each $y,v$ derivative in \eqref{dircol} costs
$O(B_++JB)\lesssim\sqrt{r_*}$ since $B_-B_+=B$ and
\eqref{units}, \eqref{returnscale} and \eqref{angularunits} give
\begin{equation}\label{dirscale}
 B_+^2+J^2B^2\lesssim1+\Omega_B R\lesssim r_*\le\Omega_B .
\end{equation}

Combining \eqref{narrowvar} and \eqref{dircol} on the doubled balls
with smooth angular cutoffs gives
\begin{equation}\label{angular}
 Tg(w,x)=\sum_j\int e^{i\Omega_B\phi_{L_j}(w/\Omega_B,v)-it_1\varpi L_j}
              C_j(w/\Omega_B,v,x)g_j(v)\,dv .
\end{equation}
In $w$ take a rectangle $E$ of diameter $O(\Omega_B)$ with integer
time endpoints. Index the patches at $\theta_c$ by $\iota=Y_{\rm in}$.
The modulation below cancels the linear phase in \eqref{narrowvar}.
By \eqref{movingcoords} and \eqref{clockscale},
\begin{align}
 (I_\iota g)_j(\theta)&=(AB)^{-k/2}e^{-i\Lambda ABY_{\rm in}\cdot v}g_j(v),\label{inputmod}\\
 |\mathcal P I_\iota g|&=\Big(\frac{\Lambda AB}{2\pi}\Big)^{k/2}|Tg|,\qquad
 dt\,dY\approx (AB)^k\Omega_B^{-k-1}\,dw .\label{dirchange}
\end{align}
Here the data include the cutoffs and $dx'=dx/c(Z_c)$ at fixed $w$.
For $E'\subset E$, normalize products using \eqref{indices},
\eqref{units} and \eqref{dirchange},
\begin{equation}\label{dirconversion}
 \begin{aligned}
 \mathcal B(E';g_1,g_2)
 &=(\Omega_B J^2)^{-2/D}\|Tg_1\,Tg_2\|_{L^{q/2}(E'\times\R_x)}\\
 &\approx\mathsf S_l^{-2}\|\mathcal P I_\iota g_1\,\mathcal P I_\iota g_2\|_{q/2} ,
 \end{aligned}
\end{equation}
with the last norm over the preimage of $E'$. The time scale $r_*$
corresponds to $L_*$ by \eqref{clockscale}. Hence H\"older and
\eqref{stoplength} give
\begin{equation}\label{stopcart}
 \mathcal B(E';g_1,g_2)\lesssim_C L_*^{1/D}\|g_1\|_2\|g_2\|_2
 \qquad(\operatorname{diam}_{t_1}E'\le Cr_*).
\end{equation}

\subsection{Almost orthogonality and the Airy evolution}

We use the Airy evolution to cancel the temporal frequency
$\varpi L_j$ in \eqref{angular} when $\varpi\ge1$.
With $\nu$ from \eqref{units} let
\begin{equation}\label{dirpair}
 \begin{gathered}
 \LL=\nu^2+x,\qquad \varpi_+=\max(1,\varpi),\qquad
 \HH=L^2(\R_x)\oplus L^2(\R_x),\\
 \mathbf T g=(Tg,(\partial_{t_1}+i\varpi_+\LL)Tg).
 \end{gathered}
\end{equation}
For a multi-index $\alpha$, let $\mathbf C_j^\alpha$ denote the
$j$th column of $\mathbf T$ after removing the scalar exponential
in \eqref{angular} and applying $(r_*^{-1/2}\partial_{y,v})^\alpha$.
The columns have the form \eqref{dircol}
with bounded amplitudes including normal derivatives. Indeed
for $L=L_j$ the second component before differentiation is
\[
 i(\phi_{L,u}+(\varpi_+-\varpi)L) C_j
 +\Omega_B^{-1}\partial_u C_j+i\varpi_+(\LL-L)C_j .
\]
Integrating by parts in $\zeta$ replaces the amplitude of
$(\LL-L)C_j$ by
\[
 (\psi_{L,x}^2+x-\psi_{L,\zeta})\mathfrak c+O(J^{-1})=O(B_-+J^{-1})
\]
by \eqref{dircoeff}, including the indicated derivatives.
Now apply \eqref{dirphase}, \eqref{dirscale} and \eqref{angularunits},
\[
 \sqrt{r_*}/\Omega_B\le1,\qquad
 \varpi_+(B_-+J^{-1})\lesssim 1+l^2/B+l^2/(JB^2)\lesssim1 .
\]

At fixed $y$ choose $v_j,v_{j'}$ in the respective column supports. Let $\Delta v=v_j-v_{j'}$ and $\Delta L=L_j-L_{j'}$.
We claim
\begin{equation}\label{dirgramdecay}
 |\la\mathbf C_j^\alpha(v_j),\mathbf C_{j'}^\beta(v_{j'})\ra|
 \lesssim_{\alpha,\beta}(1+J|\Delta L|)^{-3}
 \quad\text{if } B|\Delta v|\le\eta_*|\Delta L|.
\end{equation}
Write $\Delta\psi$ for the difference of the phases $\psi_L-L\zeta$
in \eqref{dircol} at fixed $b=\zeta-\zeta'$. Under this condition,
\eqref{dircoeff} and $B_-B_+=B$ give
\[
 \begin{aligned}
 (\Delta\psi)_x&=\bar c b+O((\eta_*+l^2)|\Delta L|),\qquad \bar c\approx1,\\
 (\Delta\psi)_\zeta&=-\Delta L+O(|b|+(\eta_*+l^2)|\Delta L|).
 \end{aligned}
\]
Here $\bar c$ averages $\psi_{L_j,x\zeta}$ along the segment.
Thus for $|\gamma|\ge1$,
\[
 |\nabla_{x,\zeta}\Delta\psi|\gtrsim |b|+|\Delta L|,\qquad
 |\partial_{x,\zeta}^{\gamma}\Delta\psi|\lesssim_\gamma |b|+|\Delta L|.
\]
Four integrations by parts as in \eqref{nonstat} and integration
in $b$ give \eqref{dirgramdecay}.

If the condition in \eqref{dirgramdecay} holds for each pair,
Schur's test and \eqref{airmesh} give
\begin{equation}\label{dirrow}
 \|(\mathbf C_j^\alpha(v_j))_j\|_{\ell^2\to\HH}\lesssim_\alpha1 .
\end{equation}
For tensor products of two columns, the analogous bound from
$\ell^2$ to $\HH\otimes\HH$ holds if each pair satisfies
\[
 B\big(|\Delta v_1|^2+|\Delta v_2|^2\big)^{1/2}
 \le\eta_*\big(|\Delta L_1|^2+|\Delta L_2|^2\big)^{1/2}.
\]
Use \eqref{dirgramdecay} with $\sqrt2\eta_*$
on the larger level gap and Cauchy--Schwarz on the other factor.
The resulting cubic decay is summable on $\Z^2$.

We claim a bound at fixed time for one ball and a space-time
bound for $g_1,g_2$ on the two separated balls in \eqref{movingcoords},
\begin{align}
 \|\mathbf T g(t_1,\cdot)\|_{L^2_{z'}\HH}&\lesssim\|g\|_2,\label{dirslice}\\
 \left\|\prod_{i=1}^2\|\mathbf T g_i(w)\|_{\HH}\right\|_{L^{q/2}_w}
       &\lesssim\|g_1\|_2\|g_2\|_2\qquad(k=1).\label{dirjoint}
\end{align}
It suffices to prove both in $L^2$, since for $k=1$ we have $q/2=11/5$
by \eqref{indices} and \eqref{dirrow} gives the pointwise bound. In
$\mathbf T\mathbf T^*$ change $v$ at each level to the average
$z'$ gradient along the segment between the endpoints.
For $k=1$ do the same for the tensor product on independent data,
using the $w$ gradient of the summed phase. By \eqref{angular},
\eqref{dirphase} and \eqref{movingcoords} the Jacobian matrices are
\[
 I+O(\eta_*),\qquad
 \begin{pmatrix} A_0v_*&0\\1&1\end{pmatrix}+O(\eta_*).
\]
By \eqref{dircurvature} their averages along line segments remain invertible.
For equal averaged gradients, \eqref{levelphasecorrection} and \eqref{angularunits}
give the condition in \eqref{dirgramdecay},
\[
 B|\Delta v|\lesssim(l^2+B\varpi)|\Delta L|
             \le (l^2+C_1^{-1})|\Delta L| .
\]
The angular cutoffs allow each column to be extended smoothly by
zero. By \eqref{dirphase}, derivatives of order $i\ge1$ of each
inverse map and its Jacobian determinant are $O_i(B_+^{i-1})$ and
$O_i(B_+^i)$, respectively. Since $B_+\lesssim\sqrt{r_*}$ by
\eqref{dirscale}, each amplitude derivative at scale $r_*^{-1/2}$
is a finite sum of products of a row in \eqref{dirrow}, bounded
diagonal weights and the adjoint of another such row.
Dilate by \eqref{clockscale} and apply
\eqref{ampnorm} with $\omega=\Omega_B$ and $\delta=r_*^{-1/2}$
to get \eqref{dirslice}--\eqref{dirjoint}.

For $U(t)=e^{-it\varpi_+\LL}$ on $\R_x$ and $s=\varpi_+t$,
direct differentiation gives
\[
 U(t)f(x)=e^{-i(sx+s^3/(3J^2))}
               (e^{-isD_x^2/J^2}f)(x+s^2/J^2).
\]
On a unit interval $I$, interpolate the free kernel bound with
unitarity and apply \eqref{blockgram}. Since $3q/(2D)<1$
by \eqref{indices},
\begin{equation}\label{normalfree}
 \|U(t)\|_{q'\to q}\lesssim\Big(\frac{J^2}{\varpi_+|t|}\Big)^{3/D},\qquad
 \|U(\cdot)f\|_{L^q(I\times\R_x)}\lesssim(J^2/\varpi_+)^{3/(2D)}\|f\|_2.
\end{equation}

At fixed $z'$ and $t=t_1\in I$ apply \eqref{timeaverage} to
$\prod_{i=1}^m U(t-b)Tg_i(b,z')$ for $m=1,2$. Each $b$ derivative
replaces one input to $U$ by the second component in \eqref{dirpair}.
Minkowski, H\"older and \eqref{normalfree} give
\[
 \left\|\prod_{i=1}^m Tg_i\right\|_{L^{q/m}(I\times\R_x)}
 \lesssim (J^2/\varpi_+)^{3m/(2D)}
 \left\|\prod_{i=1}^m\|\mathbf T g_i\|_{\HH}\right\|_{L^{q/m}(I)} .
\]
For $m=1$ the linear map $D_I$ defined by this averaging satisfies
\begin{equation}\label{weightwidth}
 Tg=D_I\mathbf T g,\qquad
 \|D_I\|_{L^q_{t,z'}(I;\HH)\to L^q_{t,z',x}(I)}
 \lesssim (J^2/\varpi_+)^{3/(2D)}.
\end{equation}
For $m=2$ assume that for each $z'$ the set
$\{t_1:(t_1,z')\in E'\}$ is a union of unit intervals with integer
endpoints. Sum over these intervals and use
\eqref{dirconversion} and \eqref{indices} to obtain
\begin{align}
 \bb&=\frac{J^2}{\varpi_+^3\Omega_B^2}=\frac{B^2}{\max(1,B/l)^6}\le l^2,\label{dirweight}\\
 \mathcal B(E';g_1,g_2)&\lesssim
 \bb^{1/D}\left\|\prod_{i=1}^2\|\mathbf T g_i\|_{\HH}\right\|_{L^{q/2}_w(E')}.
 \label{dirrecover}
\end{align}

\subsection{The smallest angular scale}

For all $B$ in \eqref{angularunits}, subtract the phase at a point
$w_c$ of a cube of side $r$. Let
\begin{equation}\label{dirincrement}
 \begin{gathered}
 w=w_c+rW,\qquad |W|\lesssim1,\qquad r_*\le r\lesssim\Omega_B,\\
 \Psi_L(W,v)=\frac{\Omega_B}{r}
 \big(\phi_L(w/\Omega_B,v)-\phi_L(w_c/\Omega_B,v)\big).
 \end{gathered}
\end{equation}
Apply \eqref{levelphasecorrection} along the segment and at its endpoints,
\[
 |\partial_{W,v}^i\partial_L\Psi_L|
 \lesssim_i B_+^{i-1}(l^2/B)\min(B_+,\Omega_B/r)\qquad(i\ge1).
\]
Take the geometric mean for $i=1$. For $i\ge2$ use $B_+$ if
$B\le1$ and $\Omega_B/r\le l^{-1}$ otherwise.
At $L=0$ apply the mean value formula to \eqref{dirzero}
using the ordinary derivative bounds above. With $W_1$ the time
coordinate, \eqref{dircurvature} and \eqref{angularunits} give
\begin{equation}\label{dirincbounds}
 \begin{aligned}
 \Psi_{L,vv}&=W_1A_0+O(\eta_*),\qquad
 |\partial_{W,v}^i\Psi_L|\lesssim_i B_+^{i-2}\quad(i\ge2),\\
 \sqrt r\,|\partial_L\nabla_{W,v}\Psi_L|
 &\lesssim\sqrt{\Omega_B B_+}\,l^2/B=\sqrt{B_+Jl}.
 \end{aligned}
\end{equation}

At $B=B_{\min}<1$ we need the kernel bound
\begin{equation}\label{dirterminalgram}
 \|(\mathbf T\mathbf T^*)(w,\widetilde w)\|_{\HH\to\HH}
 \lesssim \rho^{-k/2},\qquad \rho=|w-\widetilde w|\ge r_* .
\end{equation}
Take $r=\rho$, $w_c=\widetilde w$ in \eqref{dirincrement}. Then
$|W|=1$ and the phase is $\rho\Psi_L$ up to a constant in $v$.
Integrate by parts in $v$ at scale $\rho^{-1/2}$. By
\eqref{nonstat}, \eqref{dirincbounds} and \eqref{dirscale}, each
integrand pairs the rows in \eqref{dirrow} with diagonal weights
bounded by
\[
 C_N\la\xi_L\ra^{-N},\qquad \xi_L=\sqrt\rho\,\nabla_v\Psi_L.
\]
For $|W_1|\le c'$ small, \eqref{dirphase} gives
$|\xi_L|\gtrsim\sqrt\rho$, so apply \eqref{dirrow} at fixed $v$.
Otherwise the averages of $\Psi_{L,vv}$ along line segments remain
definite by \eqref{dirincbounds} for $\eta_*\ll c'$. Change to $\xi=\xi_L(v)$
at each level. At common $\xi$, \eqref{dirincbounds} with $B_+=1$
and \eqref{angularunits} give
\[
 |\det(\partial v/\partial\xi)|\lesssim\rho^{-k/2},\qquad
 B|\Delta v|\lesssim(l^2/\sqrt{L_*})|\Delta L|\le l^{3/2}|\Delta L|.
\]
Apply \eqref{dirrow} and integrate in $\xi$ to obtain \eqref{dirterminalgram}.

On blocks of $\lceil r_*\rceil$ unit intervals apply \eqref{blockgram}
to $\mathbf T$ with $D'=\bigoplus_I D_I$ from \eqref{weightwidth}.
Use \eqref{stopcart} on each block. Between nonadjacent blocks
interpolate \eqref{dirterminalgram} with \eqref{dirslice}.
By \eqref{dirweight} and \eqref{indices},
\begin{equation}\label{termball}
 \begin{aligned}
 (\Omega_B J^2)^{-2/D}\|T\|_{2\to q}^2
 &\lesssim L_*^{1/D}+\bb^{1/D}\|t^{-3k/D}\|_{L^{q/2}(0,C\Omega_B)}\\
 &\lesssim L_*^{1/D}+(J^2/\varpi_+^3)^{1/D}
 \lesssim_{C_1} (L_*+J^{-1})^{1/D}.
 \end{aligned}
\end{equation}
Here $2/q-3k/D=2/D$, and \eqref{angularunits} and \eqref{returnscale} give
\[
 J^2/\varpi_+^3\le J^2(B_{\min}/l)^6\lesssim_{C_1} J^{-1}+R^2.
\]

\subsection{Induction on scales}

For inputs on balls centered at $v_*,0$ of radius $3c_*/2$
as in \eqref{movingcoords} we claim
\begin{equation}\label{directsep}
 \mathcal B(E;g_1,g_2)\lesssim L_*^{1/(2D)}\|g_1\|_2\|g_2\|_2 .
\end{equation}
For $n=3$, \eqref{dirjoint} and \eqref{dirweight}--\eqref{dirrecover}
give the stronger factor $l^{2/D}$. For $n\ge4$, we have $k\ge2$
and $1<q/2<2$ by \eqref{indices}. We adapt the induction on scales
of Wolff \cite{Wolff} and Tao \cite{Tao}. Subdivide until \eqref{stopcart}
applies and bound discarded products by interpolation between
$L^1$ and $L^2$ at each step.

On a cube of side $r$, \eqref{dirincbounds} bounds the quadratic
remainder of $r\Psi_L$ on angular balls of radius $r^{-1/2}$.
Choose level intervals of length $B_-\delta$ so that
$\sqrt r\,\nabla_{W,v}\Psi_L$ varies by $O(1)$ on each. With the term
$-t_1\varpi L$ in \eqref{angular}, the scaled temporal frequency
$\sqrt r\,(\partial_{W_1}\Psi_L-\varpi L)$ varies by $O(\Gamma)$, where
\begin{equation}\label{dirgrid}
 \delta^{-1}=1+B_-\sqrt{B_+Jl},\qquad
 \Gamma=1+\sqrt{\Omega_B}\,\varpi B_-\delta
       =1+\sqrt{Jl}\,\delta/B_+ .
\end{equation}
Number the nonempty half-open intervals $I_a$ in increasing order.
Restrict the row \eqref{dirrow} to $L_j\in I_a$ at a common angle,
writing $\mathbf C_{I_a}^\alpha$ for the result. Then
\begin{equation}\label{dirweightedsum}
 \|\mathbf C_{I_a}^\alpha(y,v)^*\mathbf C_{I_b}^\beta(y,v')\|_{2\to2}
 \lesssim_{\alpha,\beta}\la (a-b)\delta\ra^{-2}.
\end{equation}
Indeed \eqref{dirrow} suffices for $|a-b|\delta\le C$. Otherwise
the level gap exceeds $CB_-/2$. For large $C$ this forces $B<1$
and the condition in \eqref{dirgramdecay} at all angles.
By \eqref{airmesh}, $J|\Delta L|\gtrsim|j-j'|\ge|a-b|$.
Schur's test now gives \eqref{dirweightedsum}.

Enclose $E$ in a cube with integer vertices and side
$\approx\Omega_B$, a power of nine.
For a parent cube of side $r\ge Mr_*$ use children $D'$ of side $r/M$
and cells $Q$ of side $\sqrt r$. These grids align by \eqref{angularunits}.
A multiple of a cube denotes the concentric dilate.
Retain all cells meeting $E$, so $2Q$ lies in the enlarged patch.
On each child take norms over $D'\cap E$. For fixed $z'$ the interval
in $t_1$, if nonempty, has integer endpoints as required in \eqref{dirrecover}.

For each parent choose $w_c$ in its intersection with $E$, remove
the phase at $w_c$ as in \eqref{dirincrement}
and expand both inputs in Fourier series. Use a real smooth partition
$\sum_\upsilon\chi_\upsilon^2=1$ subordinate to cubes of side
$2\pi/\sqrt r$ centered at $\upsilon\in r^{-1/2}\Z^k$, with derivatives
bounded at scale $r^{-1/2}$. For $P=(v_P,n_P,Z_P)$ indexing a center,
a level interval and $Z_P\in\sqrt r\,\Z^k$, let $g_P=(g_{P,j})_j$ with
\begin{equation}\label{dirseries}
 \begin{aligned}
 u_{P,j}(v)&=\one_{I_{n_P}}(L_j)\Big(\frac{\sqrt r}{2\pi}\Big)^{k/2}
 \chi_{v_P}(v)e^{-iZ_P\cdot v-i\Omega_B\phi_{L_j}(w_c/\Omega_B,v)},\\
 g_{P,j}&=\la g_j,u_{P,j}\ra u_{P,j},\qquad
 a_P^2=\sum_j|\la g_j,u_{P,j}\ra|^2.
 \end{aligned}
\end{equation}
Retain windows meeting the input support. Since the scales are
geometric, the total increase in radius along a chain is
$O_k(r_*^{-1/2})<c_*/2$ by \eqref{angularunits}. For any subset $\mathcal A$,
Parseval and duality give
\begin{equation}\label{analysis}
 g=\sum_Pg_P,\qquad \sum_P a_P^2=\|g\|_2^2,\qquad
 \Big\|\sum_{P\in\mathcal A}g_P\Big\|_2^2\le\sum_{P\in\mathcal A}a_P^2 .
\end{equation}
Use $U,b_U$ for the second family. By \eqref{angular},
\eqref{dirincrement} and \eqref{dirseries}, the phase for $P$ is
\begin{equation}\label{cellphase}
 r\Psi_L(W,v)-Z_P\cdot v-\varpi Lt_1 .
\end{equation}
Use the first level $L_P$ of $I_{n_P}$ and the center $w_c+rW_Q$
of $Q$. At scale $r^{-1/2}$ in $(W,v)$ the $v$ gradient controls
decay and the $W$ gradient controls oscillation. For $N_1=3k+2$ let
\begin{equation}\label{cellweight}
 \begin{aligned}
 e(P,Q)&=\sqrt r\,\Psi_{L_P,v}(W_Q,v_P)-Z_P/\sqrt r,\qquad
 \kappa(P,Q)=\la e(P,Q)\ra^{-N_1},\\
 \Xi(P,Q)&=\sqrt r\big(\nabla_W\Psi_{L_P}(W_Q,v_P)-(\varpi L_P,0)\big).
 \end{aligned}
\end{equation}
For each $P$ maximize over the children $D'$ the overlap
\begin{equation}\label{dirmass}
 m_{D'}(P)=\sum_{Q\subset D',U}\kappa(P,Q)\kappa(U,Q)b_U^2 .
\end{equation}
Retain $g_P$ on one maximizing child and all its neighbors, and
interchange the families for the second input. For a discarded $P$
the maximizing child is outside $3D'$. Each index is retained on
at most $3^{k+1}$ children. Thus the retained sums $g_{i,D'}^+$
satisfy by \eqref{analysis} and Cauchy--Schwarz
\begin{equation}\label{avg}
 \sum_{D'}\|g_{1,D'}^+\|_2\|g_{2,D'}^+\|_2
 \le 3^{k+1}\|g_1\|_2\|g_2\|_2.
\end{equation}

Let $g_i^+=g_{i,D'}^+$, $g_i^-=g_i-g_i^+$ and let $\widetilde g_2$
be any partial sum in family two. In either ordering we claim
\begin{equation}\label{remote}
 \int_{D'}\|\mathbf T g_1^-\|_{\HH}^2\|\mathbf T\widetilde g_2\|_{\HH}^2\,dw
 \lesssim_M r^{-(k-1)/2}(\Gamma/\delta^2)\|g_1\|_2^2\|g_2\|_2^2 .
\end{equation}
Majorize each cell indicator by a smooth cutoff on $2Q$ and expand.
Label the discarded indices by $1,3$ and the others by $2,4$.
With $n_i$ as in \eqref{dirseries} and $\Xi_i=\Xi(i,Q)$ in
\eqref{cellweight}, let
\begin{equation}\label{dirmismatch}
 \begin{gathered}
 (\tau,\xi)=\Xi_1+\Xi_2-\Xi_3-\Xi_4,\\
 \mathfrak r=\la(\tau/\Gamma,\xi)\ra^{-N_1}
 \la (n_1-n_3)\delta\ra^{-2}\la(n_2-n_4)\delta\ra^{-2}.
 \end{gathered}
\end{equation}
Each term is bounded by
\begin{equation}\label{dirfour}
 C r^{-(k-1)/2}a_1b_2a_3b_4\,\mathfrak r\prod_{i=1}^4 \kappa(i,Q).
\end{equation}
Indeed subtract the linear part of \eqref{cellphase} given by
\eqref{cellweight} and use the scale $\sqrt r/\Gamma$ in $t_1$.
For $L_j\in I_{n_P}$ all derivatives of the rescaled remainder
of order at least one are bounded by \eqref{dirincbounds} and \eqref{dirgrid} since
\[
 B_+\lesssim\sqrt r,\qquad B_-\delta\sqrt{B_+Jl}\le1,\qquad
 \sqrt r\,\varpi B_-\delta\lesssim\Gamma .
\]
The remaining exponentials act diagonally, so \eqref{dirweightedsum}
and \eqref{dirscale} apply to each differentiated pairing.
Integrating by parts in the four angles and the common output
gives the five weights by \eqref{nonstat}. The cell volume
$r^{(k+1)/2}$ times four angular factors $r^{-k/4}$ from
\eqref{dirseries} gives the power in \eqref{dirfour}.

\subsection{Counting separated interactions}

Assume $g_2\ne0$. Then $m_{D'}(P)>0$ by \eqref{dirmass} whenever
$D'$ contains a retained cell.
By symmetry under $(1,4)\leftrightarrow(3,2)$, weighted
Cauchy--Schwarz in \eqref{dirfour} replaces $a_1b_2a_3b_4$ by
\[
 a_1^2b_4^2\,\frac{m_{D'}(3)}{m_{D'}(1)},\qquad
 m_{D'}(3)\le\sum_{Q'\not\subset3D',U}\kappa(3,Q')\kappa(U,Q')b_U^2 .
\]
The inequality holds because $3$ was discarded. Fix $Q\subset D'$
and $1,4,U$. As in the counting argument of
\cite[Section~8, Lemma~8.1]{Tao}, it suffices to show within the parent
\begin{equation}\label{meetnew}
 \sum_{2,3}\sum_{Q'\not\subset 3D'}
 \mathfrak r\,\kappa(2,Q)\kappa(3,Q)\kappa(3,Q')\kappa(U,Q')
 \lesssim_M\Gamma/\delta^2 .
\end{equation}
Indeed the sum in $4,Q$ then costs at most $m_{D'}(1)$ by
\eqref{dirmass}, cancelling the denominator. Sum in $1,U$ by
\eqref{analysis} to get \eqref{remote}, first for finite sums with
the weights $m_{D'}(P)$ in \eqref{dirmass} fixed, then by Fatou's lemma.

First fix the level intervals $n_2,n_3$ in \eqref{meetnew}.
Sum in $Z_2,Z_3$ by \eqref{cellweight}. The first sum is bounded
and the second is a convolution on $\Z^k$ bounded by
$C\la e(3,Q')-e(3,Q)\ra^{-N_1}$, independent of $Z_3$.
Thus for $(t,z)=W_{Q'}-W_Q$ we need only count the values of
\begin{equation}\label{dirvisit}
 (v_2,v_3,t,z)\longmapsto
 \big(\xi,\tau,e(3,Q')-e(3,Q),e(U,Q')\big).
\end{equation}
If $|t|\le c'/M$ for small $c'$, then $|z|\gtrsim1/M$.
By \eqref{dirphase} the third component has size $\gtrsim_M\sqrt r$,
so its weight covers all $O(r^{(3k+1)/2})$ grid points.

Otherwise fix the sign of $t$. Write $v_+,v_-$ for the two
centers in \eqref{movingcoords}, in the current order.
By \eqref{dirphase}, \eqref{dirincbounds} and \eqref{dirmismatch},
the derivative of \eqref{dirvisit} divided by $\sqrt r$ is
\[
 \begin{pmatrix}
 I&-I&0&0\\
 v_-^\top A_0&-v_+^\top A_0&0&0\\
 0&tA_0&A_0v_+&I\\
 0&0&A_0v_-&I
 \end{pmatrix}+O(\eta_*).
\]
Averaging along a segment replaces $t$ by its mean, still bounded
away from zero. In the kernel of the displayed matrix the first
two unknowns coincide. Their common value is parallel to
$v_+-v_-$ by the last two rows and orthogonal to $A_0(v_+-v_-)$
by the second. Definiteness in \eqref{dircurvature} forces it,
and hence all unknowns, to vanish. Since $|v_+-v_-|=1$, the inverse
is bounded in terms of $M$, even with the $O(\eta_*)$ perturbation.
Thus the $r^{-1/2}$ grid maps to separated points. Summing the
weights in \eqref{dirvisit} costs $O_M(\Gamma)$ by \eqref{cellweight}
and \eqref{dirmismatch}, and the two level sums cost $O(\delta^{-2})$.
This proves \eqref{meetnew}.

The product of the $\HH$ norms in \eqref{remote} has $L^1(D')$
norm at most $Cr\|g_1\|_2\|g_2\|_2$ by \eqref{dirslice} and
\eqref{analysis}. By \eqref{indices}, interpolation to $L^{q/2}$
uses weight $12/D$ on $L^2$, giving $r^{1-12/D-3(k-1)/D}=r^{-1/D}$.
To absorb the counting loss,
\eqref{dirgrid}, $B_-^2B_+\le B$ and $l\sqrt{Jl}=\sqrt R\le1$ give
\[
 \Gamma/\delta^2\lesssim 1+\sqrt{Jl}+BJl
 \lesssim(1+\sqrt{Jl})\max(1,B/l).
\]
Thus \eqref{angularunits}, \eqref{dirweight}, \eqref{units}
and \eqref{returnscale} give
\begin{equation}\label{dirbalance}
 \frac{\bb}{r_*}(\Gamma/\delta^2)^6
 \lesssim\frac{B^2}{r_*}\big(1+(Jl)^3\big)
 =\frac{\Omega^{-1}+R^2}{L_*}\lesssim L_* .
\end{equation}
Consequently \eqref{dirrecover} and \eqref{dirbalance} yield
\[
 \mathcal B(D';g_1^-,\widetilde g_2)
 \lesssim_M\Big(\frac{\bb}{r}(\Gamma/\delta^2)^6\Big)^{1/D}
 \|g_1\|_2\|g_2\|_2
 \lesssim_M L_*^{1/D}\|g_1\|_2\|g_2\|_2 .
\]
On each child apply this to
$Tg_1^-\,Tg_2$ and $Tg_1^+\,Tg_2^-$. Subdivide the retained
product until $r<Mr_*$ and use \eqref{stopcart}.
After $m$ subdivisions, $M^m\lesssim L_*^{-1}$ by \eqref{angularunits}.
Since $3^{k+1}=M^{1/(2D)}$, \eqref{avg} gives \eqref{directsep} by
\[
 L_*^{1/D}\sum_{j=0}^m 3^{(k+1)j}\lesssim_M L_*^{1/(2D)} .
\]

\subsection{Proof of \Propref{longprop}}

We now prove \eqref{dirglobalpair} in all dimensions $n\ge3$.
By \eqref{dirphase}, only frequencies $O(\Omega_B)$ in $v$ contribute
to \eqref{angular} up to rapid decay. For each patch in
\eqref{movingcoords}, choose $\chi$ equal to one near the ball in $v$
and supported in its concentric dilate by $3/2$. The modulation spacing in \eqref{inputmod}
is $\Omega_B$, so Plancherel gives
\begin{equation}\label{dirproject}
 g_\iota=\chi\,\one_{\{|D_v|\le C\Omega_B\}} I_\iota^{-1}f,\qquad
 \sum_\iota\|g_\iota\|_2^2\lesssim\|f\|_2^2 .
\end{equation}
Apply \eqref{termball} or \eqref{directsep} to \eqref{dirproject}
and sum in \eqref{dirconversion} by $\ell^2\subset\ell^q$ or
Cauchy--Schwarz. For $\xi$ dual to $v$ with $|\xi|>C\Omega_B$, \eqref{dirphase},
\eqref{dirscale} and \eqref{nonstat} at scale $\Omega_B^{-1/2}$ give
\[
 \|T(\chi e^{iv\cdot\xi}\mathbf e_j)\|_\infty
 \lesssim_i \sqrt J(\sqrt{\Omega_B}/|\xi|)^i .
\]
By \eqref{units}, \eqref{returnscale} and \eqref{angularunits},
$R\le1$ implies $\Omega\le l^{-6}\lesssim\Omega_B^6$.
Cauchy--Schwarz in $(j,\xi)$ and \eqref{scaleconseq} bound the $L^q$ tail by
$O_N(\Omega_B^{-N})\|f\|_2$ even after summation over the
$O((AB)^{-k})$ patches. This proves \eqref{dirglobalpair}.

In \eqref{coneoperator} we may assume $C_P=\|P'\|_{2\to q}\ge1$.
Fix $K\ge2/c_*$, then take $\beta>0$ sufficiently small depending
on $K$. Choose $\|f\|_2=1$ with
$\|P'f\|_q^q\ge(1-\beta/2)C_P^q$. The mass of a ball is continuous in its center and radius.
By compactness choose a ball $B_r$ of least radius centered in
the patch with $\|\one_{B_r}f\|_2^2=\beta$. Let
\[
 F=P'(\one_{B_r}f),\qquad G=P'(\one_{(KB_r)^c}f).
\]
Cover $KB_r$ in the patch by $O_K(1)$ balls of radius $r/2$.
Minimality of $r$ gives
\[
 \|F\|_q+\|P'f-G\|_q\lesssim_K\sqrt\beta\,C_P,\qquad
 \|P'f-F\|_q^q\le(1-\beta)^{q/2}C_P^q .
\]
By the mean value theorem and H\"older's inequality,
\[
 \begin{aligned}
 \big||P'f|^q-|P'f-F|^q\big|
 &\lesssim |FG|\,|G|^{q-2}+|F|^q+|P'f-G|^q,\\
 \tfrac12\beta C_P^q\le\|P'f\|_q^q-\|P'f-F\|_q^q
 &\lesssim \|FG\|_{q/2}C_P^{q-2}+C_K\beta^{q/2}C_P^q .
 \end{aligned}
\]
Since $q>2$, absorption gives
\begin{equation}\label{dirfarannuli}
 \beta C_P^2\lesssim\|FG\|_{q/2}.
\end{equation}
If $r\le AB_{\min}$, \eqref{dirglobalpair} gives $\|F\|_q\lesssim1$,
hence $C_P\lesssim\beta^{-1}$.

Otherwise restrict $f$ to the concentric annuli of radii $R_j=2^jKr$
and $2R_j$, $j\ge0$, obtaining $f^{(j)}$. Cover each annulus in the
patch by $O_{c_*}(1)$ balls of radius $c_*R_j/4$ centered in the
intersection. For each ball let $AB$ be the distance between its
center and that of $B_r$. Then $R_j\le AB\le2R_j$ and $r\le c_*AB/2$.
Apply \eqref{dirglobalpair} to a disjoint partition subordinate
to the cover to obtain
\begin{equation}\label{shiftedannuli}
 G_j=P'f^{(j)},\qquad\|F\overline{G_j}\|_{q/2}\lesssim\|f^{(j)}\|_2.
\end{equation}

Conjugate $G_j$ to separate the annuli in $Y$ frequency.
For angles $\theta_1,\theta_2$ the phase difference $\Lambda\Psi$
in $F\overline{G_j}$ satisfies by \eqref{row}, \eqref{phaseunits},
\eqref{phi} and \eqref{liftlevel}
\[
 \nabla_Y\Psi=(I+O(\eta_*))(\theta_1-\theta_2)+O(Al^2),
 \qquad |\nabla_Y\Psi|\approx R_j ,
\]
with upper bounds for derivatives at scale $A$. For $\xi$ dual to $Y$, off $|\xi|\approx\Lambda R_j$,
integrate by parts in $Y$ as in \eqref{fouriertail}.
Since $R_j\ge AB_{\min}$, \eqref{units} and \eqref{angularunits} give
\[
 (\Lambda AR_j)^{-1}\le(\Omega B_{\min})^{-1}
 \lesssim l/J\lesssim\Omega^{-1/3}.
\]
Let $Q_j$ be smooth Fourier cutoffs in $Y$ equal to one on these
annuli and supported on slightly wider annuli. By \eqref{scaleconseq}
the gain $O_N((\Lambda AR_j+A|\xi|)^{-N})$ absorbs the $\xi$ integral
and the sums over levels and annuli. Fourier inversion therefore gives
\[
 \sum_j\|(1-Q_j)(F\overline{G_j})\|_\infty\lesssim_N\Omega^{-N}.
\]
Use this bound only on the fixed compact output support. For
$\sum_j Q_j(F\overline{G_j})$ on all of $\R^k_Y$,
the Littlewood--Paley square function estimate
\cite[Chapter~VI, Section~7.14, p.~267]{SteinHA} and duality give
\[
 \begin{aligned}
 \|FG\|_{q/2}
 &\lesssim 1+\Big\|\Big(\sum_j|F\overline{G_j}|^2\Big)^{1/2}\Big\|_{q/2}\\
 &\le 1+\|F\|_q^{1-3/D}
       \Big(\sum_j\|FG_j\|_{q/2}^{6/D}\|G_j\|_q^{2-6/D}\Big)^{1/2}
 \lesssim C_P^{2-6/D}.
 \end{aligned}
\]
Factor out $|F|^{1-3/D}$ and apply H\"older, then Minkowski since
$(1+3/D)/q<1/2$ by \eqref{indices}. Use \eqref{shiftedannuli}
and $\sum_j\|f^{(j)}\|_2^2\le1$. Now \eqref{dirfarannuli} gives
$C_P^{6/D}\lesssim\beta^{-1}$.

Summing \eqref{coneoperator} over the finitely many angular patches
proves \eqref{longbound}.\qed

\bigskip
\noindent\textbf{Conflicts of Interest}\space The authors declare that there are no conflicts of interest.

\medskip

\noindent\textbf{AI disclosure.}
During the preparation of this manuscript, the authors used a large
language model (LLM) to support extensive exploration of proof
strategies, comparison of alternative approaches, and examination
of candidate arguments in simplified models and special cases.
These investigations included exact locally warped boundary
geometries. Such special cases served as testing grounds during the development
of the proof and are not additional hypotheses of the final result.
The final argument resolves the Sogge--Smith conjecture without
assumptions beyond those in its original formulation.
The LLM also assisted with drafting and checking portions of the
mathematical arguments, organizing references, and improving the
clarity and readability of the exposition.
The authors retain full responsibility for the mathematical
correctness of the arguments, the accuracy of the references,
and the entire content of the manuscript.

\end{document}